\documentclass[11pt,a4paper]{amsart}

\usepackage[T1]{fontenc}
\usepackage{lmodern}
\usepackage{amssymb,mathtools}
\usepackage{mathrsfs}
\usepackage{tikz-cd}

\usepackage[top=26mm,bottom=27mm,left=28mm,right=28mm]{geometry}
\usepackage{microtype}
\usepackage{needspace}
\usepackage{booktabs}

\usepackage{xcolor}
\usepackage[hidelinks,bookmarksdepth=2,hypertexnames=false]{hyperref}
\usepackage{verbatim}
\hypersetup{
	pdftitle={Arcs of size q+1 in characteristic two},
	pdfauthor={Dongchun Han and Lian Duan},
	pdfsubject={Arcs over finite fields and the Ball--Lavrauw conjecture}
}

\theoremstyle{plain}
\newtheorem{theorem}{Theorem}[section]
\newtheorem{lemma}[theorem]{Lemma}
\newtheorem{proposition}[theorem]{Proposition}
\newtheorem{corollary}[theorem]{Corollary}

\theoremstyle{definition}

\theoremstyle{remark}

\newcommand{\F}{\mathbb{F}}
\newcommand{\PP}{\mathbb{P}}
\newcommand{\OO}{\mathcal{O}}

\DeclareMathOperator{\rk}{rank}

\DeclareMathOperator{\spn}{span}
\DeclareMathOperator{\ord}{ord}

\numberwithin{equation}{section}
\allowdisplaybreaks[1]

\begin{document}
\begingroup\setbox0=\hbox{\textsuperscript{1}}\endgroup

\title[Arcs of size $q+1$ in characteristic two]{Arcs of size $q+1$ in characteristic two}
\author{Dongchun Han}
\address[Dongchun Han]{School of Mathematics, Southwest Jiaotong University,
\newline\hspace*{\parindent}Chengdu 610000, P.R. China}
\email{handongchun@swjtu.edu.cn}
\author{Lian Duan}
\address[Lian Duan]{Institute of Mathematical Sciences, ShanghaiTech University,
\newline\hspace*{\parindent}Shanghai 201210, P.R. China}
\email{duanlian@shanghaitech.edu.cn}
\date{}

\begin{abstract}
An \emph{arc} in $\PP^{k-1}(\F_q)$ is a set of at least $k$ points,
no $k$ of which lie in a common hyperplane. We prove that for even
$q\ge 2^{15}$ and $5\le k\le q-4$ every arc of size $q+1$ in this
space is a normal rational curve.
\end{abstract}

\maketitle

\section{Introduction}\label{Sect: intro}

How many vectors can we choose in $\F_q^k$ so that any $k$ of them
form a basis? For $2\le k\le q$ the Vandermonde construction gives
$q+1$ such vectors,
\begin{equation}\label{eq:vandermonde}
 (1,t,\ldots,t^{k-1})^{\mathsf T}\quad(t\in\F_q),
 \qquad (0,\ldots,0,1)^{\mathsf T}.
\end{equation}
Can we choose more?

In dimension three we can. Write $q=2^m$ and put $\sigma=2^h$,
where $1\le h<m$ and $\gcd(h,m)=1$. Take the $q+1$ vectors
\[
 (1,t,t^\sigma)^{\mathsf T}\quad(t\in\F_q),\qquad (0,0,1)^{\mathsf T}.
\]
We may add $(0,1,0)^{\mathsf T}$. Any three of the resulting
$q+2$ vectors form a basis \cite{Segre57}, \cite[Example~9]{BL19}.

In dimension four the same Frobenius automorphism gives
\[
 (1,t,t^\sigma,t^{\sigma+1})^{\mathsf T}\quad(t\in\F_q),
 \qquad (0,0,0,1)^{\mathsf T}.
\]
Any four form a basis \cite{Galois}, \cite[Example~1.6]{Ball}.
Here $q+1$ is best possible \cite[Theorem~3.2]{Casse}.
Is the construction unique?

We call two sets of vectors \emph{equivalent} if one can be
obtained from the other by a change of basis and multiplication
of the individual vectors by nonzero scalars. For $h=1$ both
sets of $q+1$ vectors above are precisely \eqref{eq:vandermonde}.
For $1<h<m-1$ neither is equivalent to \eqref{eq:vandermonde}
in its dimension \cite[p.~12]{BrownThas}, \cite[p.~9]{KLS}.
Thus even when the maximum is $q+1$, it need not be attained
in just one way.

Passing to projective space takes care of the scalars. A set of
at least $k$ points in $\PP^{k-1}(\F_q)$, no $k$ in a hyperplane,
is an \emph{arc} of rank $k$. A \emph{normal rational curve} is
the set of $q+1$ points represented by \eqref{eq:vandermonde}
in some projective coordinate system.

For shorter arcs one can still ask whether they lie on such a
curve. This brings us to Segre's three problems
\cite[pp.~358--359]{Segre}, originally posed for odd $q$.
We follow Bruen, Thas and Blokhuis \cite[p.~442]{BTB}, with $q>k$
in (II) and (III).
\begin{enumerate}
\renewcommand{\labelenumi}{\textup{(\Roman{enumi})}}
\setlength{\itemsep}{2pt}
\item For given $k$ and $q$, how large can an arc of rank $k$ be?
\item For which $k$ and $q$ is every arc of rank $k$ and size $q+1$
      a normal rational curve?
\item For given $k$ and $q$, for which $n$ is every arc of rank $k$
      and size $n$ contained in a normal rational curve?
\end{enumerate}
\noindent
For $3\le k\le q-2$, an affirmative answer to (II) in rank $k$
gives $q+1$ as the answer to (I) in rank $k+1$
\cite[Theorem~4]{KM}, \cite[Corollary~26]{BL19}.

For even $q$ the answer to (I) is now known. In ranks $2\le k\le q$
the maximum is $q+1$, except in ranks $3$ and $q-1$, where it is
$q+2$. This is the linear MDS conjecture in characteristic two.
It was proved independently by Kumar \cite[Theorem~1.1]{Kumar}
and by Chen and Huang \cite[v1, Theorem~1.1]{ch}.
Chen, Huang and Zhang \cite[v2, Theorem~1.2]{ch} gave another proof.

\Needspace{7\baselineskip}
We turn to (II). For odd $q$, Segre \cite{Ovals} proved that
every plane arc of size $q+1$ is a conic. In characteristic two
the examples above show how different the answer can be. For even
$q\ge8$, Casse and Glynn \cite{CG3} proved that the family in
rank four exhausts the arcs of size $q+1$ up to projectivity.
In rank five they proved uniqueness \cite{CG4}. Maruta and
Kaneta \cite{MK} proved uniqueness in rank six for even $q\ge16$.

For even $q$ and $k\ge5$, Bruen, Thas and Blokhuis
\cite[Theorem~5.1 and Corollary~5.2]{BTB} answered (III) for
long arcs. At size $q+1$ their result gives uniqueness for
$q\ge(k-2)^3$. Storme and Thas \cite[Theorems~C and~D]{ST}
replaced this cubic bound by a quadratic one. In a different
direction, Ball's argument \cite[Section~7]{Ball}, in the form
given in \cite[Theorem~36]{BL19}, gives uniqueness for $k\le p$
and $2k\ne q+1$, where $p$ is the characteristic.

Ball and Lavrauw \cite[Conjecture~22]{BL19} conjectured uniqueness
for $6\le k\le q-5$ over every finite field. Glynn's ten-point arc
in $\PP^4(\F_9)$ \cite{glynn} shows why one cannot include rank
five over all fields. In characteristic two we prove the following.

\begin{theorem}\label{thm:main}
Let $q=2^m$, where $m\ge15$, and let $5\le k\le q-4$.
Then every arc of size $q+1$ in $\PP^{k-1}(\F_q)$ is a normal
rational curve.
\end{theorem}

This answers Segre's second question in full for even $q\ge2^{15}$.
\emph{Among the ranks $2\le k\le q-1$, uniqueness fails precisely
in ranks $3,4,q-3$ and $q-2$.} Indeed, in rank two the arc is the
whole line. Since $m\ge15$, we have $\varphi(m)>2$, so we can
choose $h$ prime to $m$ with $1<h<m-1$. Our two examples then
give the exceptions in ranks three and four. Duality interchanges
ranks $k$ and $q+1-k$ and preserves normal rational curves
\cite{Thasdual}, \cite[Lemma~18 and Theorem~20]{BL19}.

The two end cases $k=5$ and $k=q-4$ were already known by
Casse and Glynn \cite{CG4} and duality. Put $r=\min\{k,q+1-k\}$.
For $5\le r\le83$ we can apply Storme and Thas
\cite[Theorem~D]{ST}, \cite[Theorem~16(b)]{Thas92}, since
$(2r-11/2)^2\le(321/2)^2<2^{15}\le q$. By duality it remains to
consider $84\le k\le q/2$.

How can one recognize a normal rational curve? Project it from
the span of any $k-3$ of its points onto a plane. The binary
forms of degree $k-1$ vanishing at these points have a common
factor of degree $k-3$. Cancelling it leaves all binary quadratics.
Thus the projected points lie on a conic. Conversely, if this
happens for every such projection of our arc, we are done by the
projection theorem \cite{thas-curves}, \cite[Theorem~3]{KM},
\cite[Corollary~25]{BL19}.

There is a difficulty. The plane arc has only $q-k+4$ points,
little more than half the original number when $k$ is near $q/2$.
What else do we know about these points? Consider a linear
combination of the surviving columns. It vanishes after projection
if its value lies in the span of the omitted columns. We know
which of these combinations vanished \emph{before} projection.

In Section~\ref{sec:interp} we take square roots of the coefficients
of the original relations. The interpolation we use is closely
related to that of Kumar \cite[Theorems~3.3 and~4.4]{Kumar} and
Chen and Huang \cite[v1, Sections~3--5]{ch} in the length problem.
Here we need to know what happens when we multiply the resulting
vectors coordinatewise by the three coordinate rows of the plane
projection. We show that the dimension of the product space
exceeds that of the original space by at most four.

Suppose first that $k<q/2$. On any $k+6$ of the remaining columns
there are six independent original relations. The eighteen products
therefore span at most ten dimensions. In Section~\ref{sec:plane}
we use the resulting dependencies, varying the columns and the
center of projection, to find a plane quartic containing all but
at most $21$ points of the projected arc. Could this quartic
be geometrically integral? If so, the same dependencies would
limit the growth of our spaces under multiplication by forms
of higher degree. In Section~\ref{sec:quartic} we show that this
bound is incompatible with the interpolation formulas.

Even a union of two conics would leave us far from our goal.
We therefore restore one coordinate and look at the arc in
three-dimensional projective space. In Section~\ref{sec:space}
we find many of its points on a twisted cubic or on a smooth
elliptic normal quartic. Projecting the latter from one of these
points gives a plane cubic. So does projecting the twisted cubic
from a point of the arc \emph{off} the curve. In either case we
obtain a geometrically integral cubic component of a plane quartic.

Section~\ref{sec:cubic} rules out such a component by comparing
two ways of restoring a coordinate to the same plane projection.
In the singular case five independent functions would belong to
a space of dimension four. In the smooth case we recover the
original arc from a linear series on an elliptic curve, contrary
to the bound of Han and Ren \cite[Theorem~1.2(4)]{HR}. Thus the
whole spatial arc lies on a twisted cubic. Projecting from one
of its points gives the desired conic.

At $k=q/2$ there are only four original relations even if we use
all the remaining columns. We can no longer choose six. The key here is that
interchanging two points leaves their interpolation weight
unchanged. This symmetry gives a $4\times4$ alternating matrix
of linear forms which is singular at every projected point.
Its Pfaffian is a quadratic form. In Section~\ref{sec:central}
we show that it is nonzero and so obtain the conic directly.

\section{Arcs and linear codes}\label{Sect: background}

Arrange representatives of the points of an arc as the columns of
a matrix $M$. A change of basis leaves its row space unchanged.

Write $\F$ for an arbitrary field and $\overline{\F}_q$ for an algebraic
closure of $\F_q$. For a vector space $V$ with dual $V^\vee$, write
$[v]\in\PP(V)$ for the point represented by $v\ne0$. A point
$[\lambda]\in\PP(V^\vee)$ represents the hyperplane $\PP(\ker\lambda)$.

\subsection{MDS codes and arcs}\label{Sect: MDS_shorten_puncture}

An $[n,k]_q$ \emph{linear code} $C$ is a $k$-dimensional subspace of
$\F_q^n$. A \emph{generator matrix} $M=(g_1,\ldots,g_n)$ has
a basis of $C$ as its rows. The dual $C^\perp$ is the orthogonal
complement for the usual dot product.

Two codes are \emph{monomially equivalent} if one is obtained from
the other by permuting and independently rescaling the coordinates
by nonzero scalars \cite[\S~1.7]{HP03}. Equivalently, their generator
matrices satisfy $M'=AMPD$, where $A$ is invertible, $P$ is a
permutation matrix and $D$ is an invertible diagonal matrix.

The weight of a word is the number of its nonzero coordinates.
We write $[n,k,d]_q$ if the least weight of a nonzero word is $d$.
Any $n-d+1$ coordinates determine a word, so $k+d\le n+1$ (the
Singleton bound \cite[Chapter~11]{MS77}). A code attaining equality
is called \emph{maximum distance separable} (MDS).

\begin{proposition}\label{prop:mds-characterization}\label{Lem: dual_MDS}
An $[n,k]_q$ code is MDS precisely when any $k$ columns of a generator
matrix are independent. For $1\le k<n$, duality preserves this property
\cite[Theorem~2.1]{MP16}.
\end{proposition}

Thus for $k\ge2$ arcs of rank $k$ up to projective equivalence
correspond to $k$-dimensional MDS codes up to monomial equivalence.
For $2\le k\le n-2$, the dual code gives the dual arc of rank $n-k$.

Write $\mathbf c|_S$ and $M|_S$ for restriction to a set $S$ of
coordinates. The \emph{puncturing} $C|_S$ consists of the restrictions
of all words of $C$. For the \emph{shortening} $C_S$ we restrict
only those words that vanish outside $S$. In particular,
$(C_S)^\perp=(C^\perp)|_S$ \cite[Theorem~1.5.7]{HP03}.

\begin{lemma}\label{Lem: MDS_puncturing_shortening}
Let $C$ be an $[n,k]_q$ MDS code and $|S|=n-m$.
If $n-m\ge k$, then $C|_S$ is an $[n-m,k,n-m-k+1]_q$ MDS code.
If $m<k$, then $C_S$ is an $[n-m,k-m,n-k+1]_q$ MDS code.
\end{lemma}

\begin{proof}
In the first case, any $k$ of the retained columns remain independent.
In the second, the $m$ prescribed zeros impose independent conditions,
and any $k-m$ further coordinates determine the word. See also
\cite[Section~5]{MP16}.
\end{proof}

\subsection{Projective generalized Reed--Solomon codes}\label{sec:grs}

Let $1\le k\le n\le q+1$ and write $f(\infty)$ for the coefficient
of $X^{k-1}$ in $f$. For $n$ distinct points $\alpha_i\in\PP^1(\F_q)$
and multipliers $\beta_i\in\F_q^\times$, define the \emph{projective
generalized Reed--Solomon code} (GRS code) by
\[
 \operatorname{GRS}_k(\boldsymbol\alpha,\boldsymbol\beta)
 =\{(\beta_i f(\alpha_i))_{i=1}^n:f\in\F_q[X],\ \deg f<k\}.
\]
This is the projective form of the Reed--Solomon construction
\cite{Reed}, \cite[Section~3]{MP16}. Homogenizing to degree $k-1$
turns these polynomials into binary forms.\footnote{These are sections
of $\OO_{\PP^1}(k-1)$ \cite[Tag~01XS]{stacks-project}. On a smooth
projective curve, as in Section~\ref{sec:elliptic_reconstruction},
changing a fiber basis rescales the corresponding column. By weak
approximation \cite[Theorem~1.3.1]{Stichtenoth}, we can multiply
a nonzero rational section by a function of opposite order at each
evaluation point. The resulting divisor avoids these points.}
Each nonzero form has at most $k-1$ distinct zeros on $\PP^1$,
so every GRS code is MDS.

For $k\ge2$ the monomial basis gives the columns of
\eqref{eq:vandermonde} indexed by the $\alpha_i$, scaled by the
$\beta_i$. Conversely, in coordinates as in \eqref{eq:vandermonde},
the parameters of the points of an arc on a normal rational curve
give the $\alpha_i$, and their representatives determine the $\beta_i$.
We also use \emph{normal rational curve} for the algebraic curve
itself \cite[Example~1.14]{Harris}. For a matrix characterization of
GRS codes see Roth and Seroussi \cite{rs}. At length $q+1$ all
points of $\PP^1(\F_q)$ occur, giving the following equivalent formulation.

\medskip
\noindent\textbf{Theorem~\ref{thm:main} in terms of codes.}
\emph{Let $q=2^m$, where $m\ge15$, and let $5\le k\le q-4$.
Every linear $[q+1,k]_q$ MDS code is monomially equivalent to a
projective generalized Reed--Solomon code.}
\medskip

\begin{lemma}\label{Lem: dual_GRS}
If $C=\operatorname{GRS}_k(\boldsymbol\alpha,\boldsymbol\beta)$
and $1\le k<n$, then $C^\perp$ is a projective GRS code of dimension
$n-k$ with the same evaluation points \cite[Lemma~2.3]{BGHK}.
\end{lemma}

\subsection{Schur products and square roots}\label{Sect: Schur_prod}

The \emph{Schur product} of two vectors is their coordinatewise
product $\mathbf c\star\mathbf d=(c_id_i)_i$. For codes $C,D$
on the same set of coordinates, $C\star D$ is the span of all
such products with $\mathbf c\in C$ and $\mathbf d\in D$
\cite{Pellikaan}, \cite[Section~1]{MZ15}. We write
$\mathbf v\star C=\{\mathbf v\star\mathbf c:\mathbf c\in C\}$.

For even $q$, the inverse of squaring on $\F_q$ is $x\mapsto x^{q/2}$.
Write $\mathbf c^{[q/2]}=(c_i^{q/2})_i$ and
$C^{[q/2]}=\{\mathbf c^{[q/2]}:\mathbf c\in C\}$.
This field automorphism preserves the parameters of a code and
commutes with duality, so $(C^\perp)^{[q/2]}=(C^{[q/2]})^\perp$.

\subsection{Projection and shortening}\label{Sect: projection}

Let $M=(g_1,\ldots,g_n)$ generate an $[n,k]_q$ MDS code $C$.
Let $I$ be a set of $k-h$ column labels, $2\le h\le k$, and $B$
its complement. Put $W_I=\spn_{\F_q}\{g_i:i\in I\}$ and let
$\pi_I:\F_q^k\to\F_q^k/W_I$ be the quotient map.

\begin{lemma}\label{lem:projection}
In any basis of $\F_q^k/W_I$, the projected columns
$(\pi_I(g_i))_{i\in B}$
\begin{enumerate}
\item form a generator matrix of the shortened code $C_B$ and
\item represent an arc of size $n-k+h$ in $\PP(\F_q^k/W_I)\cong\PP^{h-1}$.
\end{enumerate}
\end{lemma}

\begin{proof}
A codeword $(\lambda(g_i))_{i=1}^n$ vanishes on $I$ precisely when
the linear form $\lambda$ vanishes on $W_I$, that is, when it factors
through $\pi_I$. Thus $C_B$ consists of the evaluations of all
linear forms on the quotient at the projected columns. This proves
(1), and (2) follows since $C_B$ is MDS of dimension $h$ by
Lemma~\ref{Lem: MDS_puncturing_shortening}.
\end{proof}

We call this arc the \emph{projection} from $W_I$. For $h=2,3,4$
we speak of \emph{line}, \emph{plane} and \emph{spatial projections},
respectively. Taking the columns indexed by $I$ as the last $k-h$
basis vectors makes $\pi_I$ the projection onto the first $h$
coordinates.

For $I\subseteq J$ with $|J|\le k-2$, we may project first from
$W_I$ and then from the span of the images of the columns in
$J\setminus I$. This gives the projection from $W_J$, since
\begin{equation}\label{Eqn: two_proj}
 (\F_q^k/W_I)/(W_J/W_I)\cong\F_q^k/W_J.
\end{equation}
A theorem of Ball and Lavrauw now reduces our problem to plane projections.

\begin{proposition}\label{Prop: reconstruct}
	Let $4\le k\le q-1$, and let $C$ be an $[q+1,k]_q$ MDS code. If every plane projection of the arc associated with $C$ is contained in a nonsingular conic, then $C$ is monomially equivalent to a projective GRS code.
\end{proposition}

\begin{proof}
	By \cite[Corollary~25]{BL19}, the arc associated with $C$ is contained in a normal rational curve defined over $\F_q$. Since both the arc and the set of $\F_q$-rational points of this curve have cardinality $q+1$, they coincide. The assertion follows from the geometric characterization of projective GRS codes in Section~\ref{sec:grs}.
\end{proof}

\section{Square-root interpolation and the Schur product bound}\label{sec:interp}

Since the dual of an MDS code is MDS and the dual of a projective GRS code is again a projective GRS code, it suffices in Theorem~\ref{thm:main} to consider $5\le k\le q/2$. Storme and Thas \cite[Theorem~D]{ST} cover $5\le k\le83$, so we shall need the bound of this section only for $k\ge84$.

Fix a plane projection of the arc associated with an MDS code. Every linear relation among the surviving columns of the original generator matrix induces a relation among their projections. We show that, for codes of length $q+1$ in characteristic two, the coordinatewise square roots of the coefficients of the original relations satisfy a further constraint. The span of their Schur products with the three coordinate rows of the projection has dimension at most four greater than the dimension of the original relation space. In Section~\ref{sec:plane} we use this bound to construct a quartic containing almost all the points of the projected arc in the noncentral case.

To state the main result of this section, let $q$ be a power of $2$, and let $C$ be a $[q+1,k]_q$ MDS code with $6\le k\le q/2$. Fix a generator matrix $M=(g_1,\ldots,g_{q+1})$ of $C$. Let $I$ be a set of $k-3$ column labels, and put
$
B:=\{1,\ldots,q+1\}\setminus I$ and $N:=|B|=q-k+4.
$
Since the columns indexed by $I$ are linearly independent, we may permute the columns and apply invertible row operations to put the generator matrix in the form
\begin{equation}\label{Eqn: M}
	M=\left(
	\begin{array}{c|c}
		\mathbf a_1&0\\
		\mathbf a_2&0\\
		\mathbf a_3&0\\ \hline
		W&I_{k-3}
	\end{array}
	\right).
\end{equation}
Under the resulting identification $\F_q^k/W_I\cong\F_q^3$, the projection $\pi_I$ amounts to retaining the first three coordinates. In particular, writing $\mathbf a_r=(a_{r,i})_{i\in B}$ for $1\le r\le3$, we have
\begin{equation}\label{Eqn: a_i}
	a_i:=\pi_I(g_i)=(a_{1,i},a_{2,i},a_{3,i})^{\mathsf T},\qquad i\in B.
\end{equation}
By Lemma~\ref{lem:projection}(1), the restrictions of the first three rows to $B$ generate the shortened code $C_B$. Put
\[
U:=C_B=\spn_{\F_q}\{\mathbf a_1,\mathbf a_2,\mathbf a_3\}\subseteq C|_B,\qquad T:=\bigl((C|_B)^\perp\bigr)^{[q/2]}.
\]
By Lemma~\ref{Lem: MDS_puncturing_shortening}, $U$ has dimension three and $C|_B$ has dimension $k$.
By the discussion in Section~\ref{Sect: Schur_prod}, $T$ is an MDS code of dimension $N-k=q-2k+4$. Since Frobenius powers commute with duality,
\begin{equation}\label{eq:root-dual}
	T^\perp=(C|_B)^{[q/2]}.
\end{equation}
In particular, $T^\perp$ is an $[N,k,N-k+1]_q$ MDS code. For any $S\subseteq B$, the corresponding shortening of $T$ satisfies
\begin{equation}\label{eq:root-shortening}
	T_S=\bigl((T^\perp)|_S\bigr)^\perp=\bigl((C|_S)^\perp\bigr)^{[q/2]}.
\end{equation}
Hence, if $|S|=k+j$ with $j\ge1$, then $T_S$ is a $[k+j,j,k+1]_q$ MDS code.

\begin{theorem}\label{Thm: product}
	For every subset $S\subseteq B$ of cardinality $k+j$, where $1\le j\le q-2k+4$, we have
	\begin{equation}\label{eq:product}
		\dim\bigl((U|_S)\star T_S\bigr)\le j+4.
	\end{equation}
\end{theorem}

When $k<q/2$, we may take $j=6$. The theorem then gives at least $18-10=8$ independent relations among the products of basis vectors of $U|_S$ and $T_S$. These are the relations used in Section~\ref{sec:plane}.

\subsection{Schur products and multipliers}\label{Sect: multipliers}

Let $\F$ be an arbitrary field and let $C_1,C_2\subseteq\F^B$ be two linear codes indexed by a finite set $B$. We define the space of \emph{multipliers} from $C_1$ to $C_2$ by
\[
\mathcal M(C_1,C_2):=\{\boldsymbol\rho\in\F^B:\boldsymbol\rho\star C_1\subseteq C_2\}.
\]
For the standard bilinear pairing on $\F^B$, we have $\langle\boldsymbol\rho,\mathbf u\star\mathbf v\rangle=\langle\boldsymbol\rho\star\mathbf u,\mathbf v\rangle$. Thus
\begin{equation}\label{Eqn: multiplier_duality}
	\mathcal M(C_1,C_2^\perp)=(C_1\star C_2)^\perp.
\end{equation}

\begin{lemma}\label{Lem: multiplier_bound}
	Let $U,T\subseteq\F^B$ be linear codes. Suppose that $U$ has full support, i.e., for every $i\in B$ there exists $\mathbf u\in U$ with $u_i\ne0$, and that $T^\perp$ is a $k$-dimensional MDS code. Then for every $S\subseteq B$ with $|S|\ge k$, restriction induces an injection $\mathcal M(U,T^\perp)\hookrightarrow\bigl((U|_S)\star T_S\bigr)^\perp.$
	In particular,
	\[
	\dim\bigl((U|_S)\star T_S\bigr)\le |S|-\dim\mathcal M(U,T^\perp).
	\]
\end{lemma}

\begin{proof}
	Since restriction commutes with the Schur product, \eqref{Eqn: multiplier_duality} gives
	\[
	\mathcal M(U,T^\perp)|_S\subseteq\mathcal M\bigl(U|_S,(T^\perp)|_S\bigr)=\bigl((U|_S)\star T_S\bigr)^\perp.
	\]
	If $\boldsymbol\rho\in\mathcal M(U,T^\perp)$ vanishes on $S$, then $\boldsymbol\rho\star\mathbf u=0$ for every $\mathbf u\in U$, since $T^\perp$ is MDS and $|S|\ge k$. As $U$ has full support, $\boldsymbol\rho=0$. The inequality follows by taking dimensions.
\end{proof}

In Theorem~\ref{Thm: product}, the projected columns $a_i$ are nonzero, so $U$ has full support. Since $T^\perp$ is a $k$-dimensional MDS code and $|S|=k+j$, Lemma~\ref{Lem: multiplier_bound} reduces the proof of the theorem to the estimate
\begin{equation}\label{Eqn: multiplier_bound}
	\dim\mathcal M(U,T^\perp)\ge k-4.
\end{equation}

\begin{corollary}\label{Cor: multiplier_isomorphism}
	The linear map
	\[
	\mathcal M(U,T^\perp)\longrightarrow (T^\perp)^3,\qquad \boldsymbol\rho\longmapsto(\boldsymbol\rho\star\mathbf a_1,\boldsymbol\rho\star\mathbf a_2,\boldsymbol\rho\star\mathbf a_3)
	\]
	induces an isomorphism onto the subspace of triples $(\mathbf u_1,\mathbf u_2,\mathbf u_3)\in(T^\perp)^3$, with $\mathbf u_r=(u_{r,i})_{i\in B}$, satisfying
	\begin{equation}\label{eq:root-proportional}
		(u_{1,i},u_{2,i},u_{3,i})^{\mathsf T}\in\spn_{\F_q}\{a_i\}\qquad(i\in B).
	\end{equation}
\end{corollary}

\begin{proof}
	For each $\boldsymbol\rho=(\rho_i)_{i\in B}\in\mathcal M(U,T^\perp)$, the corresponding triple satisfies $(u_{1,i},u_{2,i},u_{3,i})^{\mathsf T}=\rho_i a_i\;(i\in B).$
	Since $a_i\ne0$ for every $i\in B$, the map is injective. Conversely, given a triple satisfying \eqref{eq:root-proportional}, there exists a unique $\rho_i\in\F_q$ for each $i\in B$ satisfying the above equality. Putting $\boldsymbol\rho=(\rho_i)_{i\in B}$, we obtain $\boldsymbol\rho\star\mathbf a_r=\mathbf u_r\in T^\perp$ for $1\le r\le3$. Since the $\mathbf a_r$ span $U$, it follows that $\boldsymbol\rho\in\mathcal M(U,T^\perp)$.
\end{proof}

By Corollary~\ref{Cor: multiplier_isomorphism}, it therefore suffices to construct $k-4$ linearly independent triples in $(T^\perp)^3$ satisfying \eqref{eq:root-proportional}.

\subsection{Interpolation on a line projection}\label{sec:root-line}

We begin with an elementary lemma on extending forms from lines to the plane.

\begin{lemma}\label{lem:homogeneous-gluing}
	Let $D_1,\ldots,D_m$ be distinct lines in $\PP^2$ over an arbitrary field $\F$, no three of which pass through a common point. Suppose that $m\ge n+2$. For each $i$, let $F_i\in\F[X,Y,Z]_n$. Suppose that $F_i$ and $F_j$ agree at $D_i\cap D_j$ for all $i\ne j$, where both forms are evaluated at the same representative of the intersection point. Then there exists a unique $F\in\F[X,Y,Z]_n$ such that $F|_{D_i}=F_i|_{D_i}\;(1\le i\le m).$
\end{lemma}

\begin{proof}
	For each $i$, let $\ell_i$ be a defining linear equation of $D_i$. For $1\le i<j\le n+2$, choose a representative $v_{ij}$ of $D_i\cap D_j$ and put $\alpha_{ij}:=F_i(v_{ij})=F_j(v_{ij})$, $L_{ij}:=\prod_{\substack{1\le h\le n+2\\h\ne i,j}}\ell_h$. Since no three lines pass through a common point, $L_{ij}$ vanishes at all the pairwise intersections of the first $n+2$ lines except $D_i\cap D_j$. Thus the homogeneous form
	\[
	F:=\sum_{1\le i<j\le n+2}\frac{\alpha_{ij}}{L_{ij}(v_{ij})}L_{ij}
	\]
	has degree $n$ and satisfies $F(v_{ij})=\alpha_{ij}$ for every $1\le i<j\le n+2$.

	For each $1\le i\le n+2$, the restrictions of $F$ and $F_i$ to $D_i$ agree at $n+1$ distinct points and hence coincide. For each $i>n+2$, they agree at the intersections of $D_i$ with the first $n+2$ lines and hence also coincide. Finally, the difference of any two extensions is divisible by $\ell_1\cdots\ell_m$ and is therefore zero.
\end{proof}

\begin{lemma}\label{lem:root-affine}
	Let $q$ be a power of two and let $A\subseteq\F_q$. Suppose that the points $[1:s:b_s]$, $s\in A$, form a plane arc. There exists a homogeneous binary form $G$ of degree $q/2$ such that $G(1,s)=\sqrt{b_s}$ for all $s\in A$.
\end{lemma}

\begin{proof}
	If $|A|\le q/2+1$, the assertion follows from Lagrange interpolation. We may therefore assume that $|A|\ge q/2+2$. In the dual plane with coordinates $[X:Y:Z]$, consider the lines $D_s$ and the homogeneous forms $F_s$ given by
	\[
	D_s:\ sX+Y+b_sZ=0,\qquad F_s=\sqrt{s}\,Z^{q/2-1}X+\sqrt{b_s}\,X^{q/2},\qquad s\in A.
	\]
	Since the points $[1:s:b_s]$, $s\in A$, form a plane arc, no three of the lines $D_s$ pass through a common point. For distinct $s,t\in A$, the intersection of $D_s$ and $D_t$ does not lie on the line $Z=0$. Thus we may choose a representative $(x,y,1)$ of $D_s\cap D_t$, where $x,y\in\F_q$. The identity $(s+t)x=b_s+b_t$ gives $(F_s(x,y,1)+F_t(x,y,1))^2=(s+t)x^2+(b_s+b_t)x=0$. Hence by Lemma~\ref{lem:homogeneous-gluing}, there exists $F\in\F_q[X,Y,Z]_{q/2}$ such that $F|_{D_s}=F_s|_{D_s}$ for every $s\in A$. In particular, $F(1,s,0)=F_s(1,s,0)=\sqrt{b_s}\;(s\in A).$
	Taking $G(X,Y):=F(X,Y,0)$ completes the proof.
\end{proof}

\subsection{Local interpolation on the dual lines}\label{sec:local-interpolation}

By Corollary~\ref{Cor: multiplier_isomorphism}, the task is to construct $k-4$ linearly independent triples in $(T^\perp)^3$ satisfying \eqref{eq:root-proportional}. To this end, we shall associate with each $\mathbf u\in T^\perp$ a vector $A_{\mathbf u}$ of three homogeneous forms of degree $q/2$ on the dual plane so that the polynomial identity
\[
X_1A_{\mathbf u_1}+X_2A_{\mathbf u_2}+X_3A_{\mathbf u_3}=0
\]
implies \eqref{eq:root-proportional}. We shall then obtain the desired number of linearly independent triples by a dimension count.

The construction of $A_{\mathbf u}$ proceeds in two steps. For each $i\in B$, we use Lemma~\ref{lem:root-affine} to interpolate the coordinates $u_j$, $j\ne i$, by a homogeneous binary form of degree $q/2$ on the line dual to $[a_i]$. In the next subsection, we combine these local forms to construct $A_{\mathbf u}$.

Recall the projected columns $a_i$ defined in \eqref{Eqn: a_i}. Write $X=(X_1,X_2,X_3)^{\mathsf T}$ for the coordinates on $(\F_q^3)^\vee$. For each $i\in B$, put
\begin{equation}\label{Eqn: tilde_Pi}
	L_i(X):=a_{1,i}X_1+a_{2,i}X_2+a_{3,i}X_3,\qquad H_i:=\ker L_i\subseteq(\F_q^3)^\vee.
\end{equation}
Thus $\PP(H_i)$ is the line in the dual plane parametrizing the lines in $\PP^2$ passing through $[a_i]$. For distinct $i,j\in B$, put
\begin{equation}\label{Eqn: pij}
	p_{ij}:=a_i\times a_j\in(\F_q^3)^\vee,\qquad p_{ij}(v)=\det(a_i,a_j,v).
\end{equation}
Then $\PP(H_i)\cap\PP(H_j)=\{[p_{ij}]\}$ and $p_{ij}=p_{ji}$, since $\F_q$ has characteristic two. Since the points $[a_i]$, $i\in B$, form a plane arc, no three of the lines $\PP(H_i)$ pass through a common point. In particular, for each fixed $i\in B$, the $N-1$ points $[p_{ij}]$, $j\in B\setminus\{i\}$, are distinct.

Fix $i\in B$ and choose coordinates $x,y$ on $H_i$. Consider the linear map
\[
\begin{aligned}
	\F_q[x,y]_{q/2}\oplus\F_q&\longrightarrow\F_q^B,\\
	(G,c)&\longmapsto (u_j)_{j\in B},
\end{aligned}
\qquad
u_j=\begin{cases}
	G(p_{ij})&\text{if }j\ne i,\\
	c&\text{if }j=i.
\end{cases}
\]
Let $Z_i$ denote its image. Since a nonzero homogeneous binary form of degree $q/2$ has at most $q/2$ distinct projective zeros and $N-1=q-k+3>q/2$, the above map is injective. Consequently,
\begin{equation}\label{Eqn: dim_Zi}
	\dim Z_i=\dim\F_q[x,y]_{q/2}+1=q/2+2.
\end{equation}
In particular, for every $\mathbf u=(u_j)_{j\in B}\in Z_i$, there exists a unique homogeneous binary form $G_{\mathbf u,i}$ of degree $q/2$ satisfying
\begin{equation}\label{eq:local-interpolation}
	G_{\mathbf u,i}(p_{ij})=u_j\qquad(j\in B\setminus\{i\}).
\end{equation}
Moreover, the assignment $\mathbf u\mapsto G_{\mathbf u,i}$ is linear.
We let
$
Z_*:=\bigcap_{i\in B}Z_i.
$

\begin{proposition}\label{prop:root-local}
	We have $T^\perp\subseteq Z_*$.
\end{proposition}
\begin{proof}
	Fix $i\in B$. By \eqref{Eqn: two_proj}, projecting first from the columns indexed by $I$ and then from $[a_i]$ is equivalent to projecting from the columns indexed by $I\cup\{i\}$. Since the linear map $v\mapsto a_i\times v$ has kernel $\langle a_i\rangle$ and image $H_i$, it induces an isomorphism $\F_q^3/\langle a_i\rangle\xrightarrow{\sim}H_i,\; v+\langle a_i\rangle\longmapsto a_i\times v.$
	Under this identification, the projected columns are precisely $p_{ij}$, $j\in B\setminus\{i\}$. Since $N-1<q+1$, we may choose coordinates $x,y$ on $H_i$ such that none of the points $[p_{ij}]$ is $[0:1]$. Thus we may write
	$
	p_{ij}=\lambda_j(1,s_j)^{\mathsf T}
	$ for all $j\in B\setminus\{i\}$,
	where $\lambda_j\in\F_q^\times$ and the $s_j\in\F_q$ are pairwise distinct.

	The composite projection $\F_q^k\xrightarrow{\pi_I}\F_q^3\longrightarrow H_i,\; v\longmapsto a_i\times\pi_I(v)$
	has kernel $W_{I\cup\{i\}}$. Since the $k-2$ columns indexed by $I\cup\{i\}$ form a basis of this kernel, adjoining lifts of a basis of $H_i$ gives a basis of $\F_q^k$. With respect to this basis, the generator matrix $M$ takes the form
	\[
	\left(
	\begin{array}{ccc|c}
		\cdots&\lambda_j&\cdots&0\\
		\cdots&\lambda_j s_j&\cdots&0\\ \hline
		\cdots&w_{3,j}&\cdots&\\
		&\vdots&&I_{k-2}\\
		\cdots&w_{k,j}&\cdots&
	\end{array}
	\right),
	\]
	where the first and second blocks are indexed by $B\setminus\{i\}$ and $I\cup\{i\}$, respectively. This change of basis amounts to applying invertible row operations to $M$ and hence preserves $C$.

	Fix $3\le h\le k$. Of the columns $e_3,\ldots,e_k$, omit $e_h$ and project from the span of the remaining $k-3$ columns. This amounts to retaining the first, second and $h$-th coordinates. By Lemma~\ref{lem:projection}, the points $[0:0:1]$ and $[1:s_j:b_{s_j}]$, where $b_{s_j}:=w_{h,j}/\lambda_j$ for $j\in B\setminus\{i\}$,
	form a plane arc. By Lemma~\ref{lem:root-affine}, there exists $G_h\in\F_q[x,y]_{q/2}$ such that $G_h(1,s_j)=\sqrt{b_{s_j}}$ for every $j\ne i$. By homogeneity,
	\[
	G_h(p_{ij})=\lambda_j^{q/2}G_h(1,s_j)=\sqrt{\lambda_j}\sqrt{b_{s_j}}=\sqrt{w_{h,j}}.
	\]
	Similarly, taking $G_1=x^{q/2}$ and $G_2=y^{q/2}$, we have $G_1(p_{ij})=\sqrt{\lambda_j},\; G_2(p_{ij})=\sqrt{\lambda_j s_j}.$
	Thus the coordinatewise square root of each row of $M|_B$ satisfies \eqref{eq:local-interpolation} and hence belongs to $Z_i$. By \eqref{eq:root-dual}, these vectors span $T^\perp$. Consequently, $T^\perp\subseteq Z_i$ for every $i\in B$, and hence $T^\perp\subseteq Z_*$.
\end{proof}
\subsection{Interpolation on the dual plane}\label{Sect: gluing}

For each $\mathbf u=(u_i)_{i\in B}\in Z_*$, the homogeneous binary forms $G_{\mathbf u,i}$ constructed in Section~\ref{sec:local-interpolation} need not agree at the intersections of the corresponding dual lines. Indeed, $p_{ij}=p_{ji}$, and \eqref{eq:local-interpolation} gives
$
G_{\mathbf u,i}(p_{ij})=u_j $ and $ G_{\mathbf u,j}(p_{ij})=u_i
$
for all distinct $i,j\in B$. To apply Lemma~\ref{lem:homogeneous-gluing}, we shall combine these local forms into vectors of three homogeneous binary forms which agree at every intersection.

For each $i\in B$, put
$
b_i:=a_i^{[q/2]}=(a_{1,i}^{q/2},a_{2,i}^{q/2},a_{3,i}^{q/2})^{\mathsf T},
$
and write $\mathbf b_r:=\mathbf a_r^{[q/2]}=(a_{r,i}^{q/2})_{i\in B}$ for the $r$-th row of the matrix $(b_i)_{i\in B}$. Since $\mathbf a_r\in U\subseteq C|_B$, it follows from \eqref{eq:root-dual} and Proposition~\ref{prop:root-local} that $\mathbf b_r\in T^\perp\subseteq Z_*\;(1\le r\le3).$
In particular, the homogeneous binary forms $G_{\mathbf b_r,i}$ are defined for every $i\in B$ and $1\le r\le3$.

Recall the linear forms $L_i$ defined in \eqref{Eqn: tilde_Pi} and put
\[
\mathbf F:=(X_1^{q/2},X_2^{q/2},X_3^{q/2})^{\mathsf T},\qquad J:=\prod_{i\in B}L_i.
\]
Since the map $x\mapsto x^{q/2}$ is a field automorphism of $\F_q$, we have
\begin{equation}\label{eq:root-frobenius}
	b_i\cdot \mathbf F=L_i^{q/2},\qquad b_i\times b_j=\mathbf F(p_{ij})
\end{equation}
for all distinct $i,j\in B$.

For any graded ring or graded module $M=\bigoplus_{n\in\mathbb Z}M_n$, we write $M_n$ for its homogeneous component of degree $n$.
\begin{lemma}\label{lem:root-vector}
	For every $\mathbf u=(u_i)_{i\in B}\in Z_*$, there exists a unique $A_{\mathbf u}\in \F_q[X_1,X_2,X_3]_{q/2}^3$ satisfying
	\begin{equation}\label{eq:root-nodes}
		A_{\mathbf u}(p_{ij})=u_i b_j+u_j b_i\qquad(i,j\in B,\ i\ne j).
	\end{equation}
	The map $\mathbf u\mapsto A_{\mathbf u}$ is linear and injective. Moreover, for every $i\in B$, we have
	\begin{equation}\label{eq:root-cross}
		b_i\times A_{\mathbf u}=u_i\mathbf F\qquad\text{on }H_i,
	\end{equation}
	and $J$ divides $\mathbf F\cdot A_{\mathbf u}$ in $\F_q[X_1,X_2,X_3]$.
\end{lemma}

\begin{proof}
	Fix $\mathbf u\in Z_*$. For each $i\in B$, define a vector of homogeneous binary forms of degree $q/2$ on $H_i$ by
	\[
	\begin{aligned}
		A_{\mathbf u,i}
		&:=u_i
		\begin{pmatrix}
			G_{\mathbf b_1,i}\\
			G_{\mathbf b_2,i}\\
			G_{\mathbf b_3,i}
		\end{pmatrix}
		+G_{\mathbf u,i}b_i
		&=
		\begin{pmatrix}
			u_iG_{\mathbf b_1,i}+a_{1,i}^{q/2}G_{\mathbf u,i}\\
			u_iG_{\mathbf b_2,i}+a_{2,i}^{q/2}G_{\mathbf u,i}\\
			u_iG_{\mathbf b_3,i}+a_{3,i}^{q/2}G_{\mathbf u,i}
		\end{pmatrix}.
	\end{aligned}
	\]
	By \eqref{eq:local-interpolation}, for any distinct $i,j\in B$, we have $A_{\mathbf u,i}(p_{ij})=u_i b_j+u_j b_i=A_{\mathbf u,j}(p_{ij}).$
	Thus the vectors $A_{\mathbf u,i}$ agree at the pairwise intersections of the lines $\PP(H_i)$. Since $N-1>q/2$, applying Lemma~\ref{lem:homogeneous-gluing} to each component gives a unique $A_{\mathbf u}\in\F_q[X_1,X_2,X_3]_{q/2}^3$ such that $A_{\mathbf u}|_{H_i}=A_{\mathbf u,i}\;(i\in B).$
	In particular, $A_{\mathbf u}$ satisfies \eqref{eq:root-nodes}.

	Conversely, for each $i\in B$, the values prescribed in \eqref{eq:root-nodes} determine the restriction of $A_{\mathbf u}$ to $H_i$, since the $N-1>q/2$ points $[p_{ij}]$, $j\in B\setminus\{i\}$, are distinct. The uniqueness assertion of Lemma~\ref{lem:homogeneous-gluing} therefore shows that \eqref{eq:root-nodes} uniquely determines $A_{\mathbf u}$. Since the right-hand side of \eqref{eq:root-nodes} depends linearly on $\mathbf u$, the map $\mathbf u\mapsto A_{\mathbf u}$ is linear.

	Fix $i\in B$. Taking the cross product of $b_i$ with both sides of \eqref{eq:root-nodes} and using \eqref{eq:root-frobenius}, we obtain $b_i\times A_{\mathbf u}(p_{ij})=u_i(b_i\times b_j)=u_i\mathbf F(p_{ij})\;(j\in B\setminus\{i\}).$
	Since both $b_i\times A_{\mathbf u}$ and $u_i\mathbf F$ restrict to vectors of homogeneous binary forms of degree $q/2$ on $H_i$, their agreement at the $N-1>q/2$ distinct projective points $[p_{ij}]$ proves \eqref{eq:root-cross}. In particular, if $A_{\mathbf u}=0$, then $u_i\mathbf F$ vanishes identically on $H_i$. Since $\mathbf F$ does not vanish identically on $H_i$, we have $u_i=0$. Thus the map $\mathbf u\mapsto A_{\mathbf u}$ is injective.

	Finally, taking the cross product of $\mathbf F$ with both sides of \eqref{eq:root-cross} and using the vector triple product identity and \eqref{eq:root-frobenius}, we obtain on $H_i$
	\[
	\begin{aligned}
		0=\mathbf F\times(b_i\times A_{\mathbf u})
		=b_i(\mathbf F\cdot A_{\mathbf u})-A_{\mathbf u}(\mathbf F\cdot b_i)
		=b_i(\mathbf F\cdot A_{\mathbf u})-A_{\mathbf u}L_i^{q/2}.
	\end{aligned}
	\]
	Since $L_i$ vanishes identically on $H_i$ and $b_i\ne0$, it follows that $\mathbf F\cdot A_{\mathbf u}$ vanishes identically on $H_i$. Hence $L_i$ divides $\mathbf F\cdot A_{\mathbf u}$ in $\F_q[X_1,X_2,X_3]$. As the linear forms $L_i$, $i\in B$, are pairwise nonproportional, their product $J$ also divides $\mathbf F\cdot A_{\mathbf u}$.
\end{proof}

The divisibility condition in Lemma~\ref{lem:root-vector} is preserved under multiplication by homogeneous forms. For $s=0,1$, put
\[
\mathcal E_s:=\left\{A\in\F_q[X_1,X_2,X_3]_{q/2+s}^3:J\mid \mathbf F\cdot A\right\}.
\]
By Proposition~\ref{prop:root-local} and Lemma~\ref{lem:root-vector}, we have
\begin{equation}\label{eq:root-inclusion}
	T^\perp\subseteq Z_*\hookrightarrow\mathcal E_0,\qquad \mathbf u\mapsto A_{\mathbf u}.
\end{equation}
In particular, $k=\dim T^\perp\le\dim Z_*\le\dim\mathcal E_0$.

Moreover, multiplication by any homogeneous linear form sends $\mathcal E_0$ into $\mathcal E_1$. In particular, for every $(\mathbf u_1,\mathbf u_2,\mathbf u_3)\in(T^\perp)^3$, we have $X_1A_{\mathbf u_1}+X_2A_{\mathbf u_2}+X_3A_{\mathbf u_3}\in\mathcal E_1.$
An upper bound on $\dim\mathcal E_1$ will therefore give a lower bound on the dimension of the space of triples satisfying
\[
X_1A_{\mathbf u_1}+X_2A_{\mathbf u_2}+X_3A_{\mathbf u_3}=0.
\]
We shall use \eqref{eq:root-cross} to show that every such triple satisfies \eqref{eq:root-proportional}.

\subsection{Dimension estimates in two consecutive degrees}\label{sec:root-dimensions}

We retain the assumptions $q=2^m$ and $6\le k\le q/2$. Recall that $N=q-k+4$, and put $d:=q-N=k-4$. Thus $2\le d\le q/2-4.$
Throughout this subsection, we work over $\overline{\F}_q$, regarding $\mathcal E_0$ and $\mathcal E_1$ as their scalar extensions from $\F_q$. This does not change their dimensions. We shall prove
\begin{equation}\label{eq:root-targets}
	\dim\mathcal E_0\le d+4,\qquad \dim\mathcal E_1\le 2d+12.
\end{equation}
The first bound will show that the local interpolation conditions characterize $T^\perp$. The second will provide the required number of multipliers.

Since $\deg J=N=q-d$, the quotient $(\mathbf F\cdot A)/J$ has degree $d+s$ whenever $A\in\mathcal E_s$ and $\mathbf F\cdot A\ne0$. To describe the possible quotients, consider the ideals
\[
I_0=(X_1^{q/2},X_2^{q/2},X_3^{q/2}),\qquad \mathfrak a=(I_0:J)=\{f\in\overline{\F}_q[X_1,X_2,X_3]:Jf\in I_0\}.
\]
Write $\mathfrak a_n=\mathfrak a\cap\overline{\F}_q[X_1,X_2,X_3]_n$ for the homogeneous part of degree $n$. The following count and the perfect pairing below are valid over $\overline{\F}_q$.

\begin{lemma}\label{lem:root-quotient}
	For $s=0,1$ we have
	\begin{equation}\label{eq:root-dimensions}
		\dim\mathcal E_s=3\dim\overline{\F}_q[X_1,X_2,X_3]_s+\dim\mathfrak a_{d+s}.
	\end{equation}
\end{lemma}

\begin{proof}
	Consider the linear map $\theta_s\colon\mathcal E_s\longrightarrow\mathfrak a_{d+s},\; A\longmapsto (\mathbf F\cdot A)/J.$
	For $f\in\mathfrak a_{d+s}$, the polynomial $Jf$ belongs to $I_0$ and has degree $N+d+s=q+s$. Taking the homogeneous part of this degree in a representation of $Jf$ in terms of the generators of $I_0$, we can write
	\[
	Jf=X_1^{q/2}A_1+X_2^{q/2}A_2+X_3^{q/2}A_3,\qquad A_r\in\overline{\F}_q[X_1,X_2,X_3]_{q/2+s}.
	\]
	Hence $\theta_s$ is surjective.

	To determine its kernel, consider the coefficient of a monomial of degree $q+s$ in the sum on the right. If the monomial is divisible by exactly one of the powers $X_r^{q/2}$, its coefficient in that summand must be zero for the sum to vanish. If it is divisible by both $X_r^{q/2}$ and $X_h^{q/2}$ with $r<h$, it has the form $X_r^{q/2}X_h^{q/2}m$ for a monomial $m$ of degree $s$. Since $q+s<3q/2$, it cannot occur in the third summand. The two coefficients contributing to it must sum to zero, leaving one free parameter. These choices are independent for distinct monomials, since each coefficient in each $A_r$ contributes to exactly one monomial of the sum. There are three pairs $r<h$ and $\dim\overline{\F}_q[X_1,X_2,X_3]_s$ choices of $m$ for each pair. Thus $\dim\ker\theta_s=3\dim\overline{\F}_q[X_1,X_2,X_3]_s$, proving \eqref{eq:root-dimensions}.
\end{proof}

We next use the geometry of the dual lines to rule out nonzero elements of $\mathfrak a$ in degrees below $d$.

\begin{lemma}\label{lem:root-vanishing}
	We have $\mathfrak a_{d-1}=0$.
\end{lemma}

\begin{proof}
	Let $f\in\mathfrak a_{d-1}$. Since $\deg(Jf)=q-1$ if $f\ne0$, we may write $Jf=\mathbf F\cdot A$ with $A\in\overline{\F}_q[X_1,X_2,X_3]_{q/2-1}^3$. Fix $i\in B$ and choose a basis $v,w$ of $H_i$. Substituting $X=xv+yw$ gives
	\[
	0=x^{q/2}\bigl(v^{[q/2]}\cdot A(xv+yw)\bigr)+y^{q/2}\bigl(w^{[q/2]}\cdot A(xv+yw)\bigr).
	\]
	A monomial occurring in both summands would be divisible by $x^{q/2}y^{q/2}$, which is impossible since their degree is $q-1$. Thus both expressions in parentheses vanish identically.

	The vectors $v^{[q/2]}$ and $w^{[q/2]}$ are linearly independent since a nonzero minor remains nonzero upon raising it to the $q/2$-th power, and both are orthogonal to $b_i=a_i^{[q/2]}$. Their common orthogonal complement is therefore the line spanned by $b_i$. It follows that the restriction of $A$ to $H_i$ is a binary form times $b_i$. At the intersection $p_{ij}$ we obtain $A(p_{ij})\in\langle b_i\rangle\cap\langle b_j\rangle=\{0\},$
	since $a_i$ and $a_j$ are nonproportional. Each component of $A$ restricts to a binary form of degree $q/2-1$ with $N-1>q/2-1$ distinct projective zeros. Thus $A$ vanishes on every $H_i$. Each component is divisible by $J$, whose degree is $N>q/2-1$. We conclude that $A=0$, and hence $f=0$.
\end{proof}

It remains to control how quickly the dimensions of the homogeneous parts of $\mathfrak a$ can grow in degrees $d$ and $d+1$. Write
\[
h_n=\dim(\overline{\F}_q[X_1,X_2,X_3]/\mathfrak a)_n,\qquad \sigma=3(q/2-1)-N=q/2+d-3.
\]
The integer $\sigma$ is the difference between the highest degree of a nonzero monomial in $\overline{\F}_q[X_1,X_2,X_3]/I_0$ and the degree of $J$.

\begin{lemma}\label{lem:perfect-pairing}
	For $0\le n\le\sigma$, the pairing
	\[
	\begin{aligned}
		(\overline{\F}_q[X_1,X_2,X_3]/\mathfrak a)_n\times(\overline{\F}_q[X_1,X_2,X_3]/\mathfrak a)_{\sigma-n}&\longrightarrow\overline{\F}_q,\\
		(\bar f,\bar g)&\longmapsto\operatorname{coeff}_{(X_1X_2X_3)^{q/2-1}}(Jfg)
	\end{aligned}
	\]
	is perfect. In particular, $h_n=h_{\sigma-n}$.
\end{lemma}

\begin{proof}
	If either representative is changed by an element of $\mathfrak a$, the change in $Jfg$ belongs to $I_0$. No monomial of $I_0$ contributes to the indicated coefficient, so the pairing is well defined.

	Suppose $\bar f\ne0$. Then $Jf\notin I_0$, so $Jf$ contains a monomial $X_1^{e_1}X_2^{e_2}X_3^{e_3}$ with nonzero coefficient and $0\le e_r\le q/2-1$ for all $r$. Choose $g=X_1^{q/2-1-e_1}X_2^{q/2-1-e_2}X_3^{q/2-1-e_3}.$
	Its degree is $3(q/2-1)-(N+n)=\sigma-n$. Multiplication by $g$ carries the chosen monomial to $(X_1X_2X_3)^{q/2-1}$, and no other monomial of $Jf$ contributes to this coefficient. Thus the pairing is nondegenerate in the first argument. The same argument with the two degrees interchanged proves nondegeneracy in the second argument.
\end{proof}

\begin{lemma}\label{lem:root-hilbert}
	We have $h_{d-1}\le h_d\le h_{d+1}$. Consequently,
	\[
	\dim\mathfrak a_d\le d+1,\qquad \dim\mathfrak a_{d+1}\le2d+3.
	\]
\end{lemma}

\begin{proof}
	Fix $n\in\{d,d+1\}$. If $\mathfrak a_n=0$, then {\thickmuskip=3mu plus 1mu minus 1mu $h_n=\dim\overline{\F}_q[X_1,X_2,X_3]_n>\dim\overline{\F}_q[X_1,X_2,X_3]_{n-1}\ge h_{n-1}$}. Otherwise choose $0\ne P\in\mathfrak a_n$. Since $\overline{\F}_q$ is infinite, we may choose a linear form $\ell$ that does not divide $P$. Put $c_m=\dim\bigl(\overline{\F}_q[X_1,X_2,X_3]/(\mathfrak a,\ell)\bigr)_m.$
	We claim that $c_{m+1}\le c_m$ for every $m\ge n$. Indeed, identify $\overline{\F}_q[X_1,X_2,X_3]/(\ell)$ with a binary polynomial ring in $x,y$, and let $\overline{\mathfrak a}$ be the image of $\mathfrak a$ in this ring. The image of $P$ is nonzero, so $\overline{\mathfrak a}_m\ne0$ for every $m\ge n$.

	Choose a basis $f_1,\ldots,f_r$ of $\overline{\mathfrak a}_m$ with distinct leading monomials, by row reduction in a fixed monomial order. Reorder the basis so that the leading monomial of $f_r$ has the largest exponent of $y$. Then $xf_1,\ldots,xf_r,\ yf_r$
	have distinct leading monomials and all belong to $\overline{\mathfrak a}_{m+1}$. Thus $\dim\overline{\mathfrak a}_{m+1}\ge\dim\overline{\mathfrak a}_m+1$. Since $c_m=m+1-\dim\overline{\mathfrak a}_m$, the claim follows.

	We now compare the two multiplication maps
	\[
	\begin{aligned}
	(\overline{\F}_q[X_1,X_2,X_3]/\mathfrak a)_{n-1}&\xrightarrow{\ \ell\ }(\overline{\F}_q[X_1,X_2,X_3]/\mathfrak a)_n,\\
	(\overline{\F}_q[X_1,X_2,X_3]/\mathfrak a)_{\sigma-n}&\xrightarrow{\ \ell\ }(\overline{\F}_q[X_1,X_2,X_3]/\mathfrak a)_{\sigma-n+1}.
	\end{aligned}
	\]
	They are dual under the pairings of Lemma~\ref{lem:perfect-pairing}, since $J(\ell f)g=Jf(\ell g)$. The cokernel of the first map has dimension $c_n$, so its rank is $h_n-c_n$. Similarly, the rank of the second map is $h_{\sigma-n+1}-c_{\sigma-n+1}=h_{n-1}-c_{\sigma-n+1}$. Equating the ranks yields
	\begin{equation}\label{eq:hilbert-difference}
		h_n-h_{n-1}=c_n-c_{\sigma-n+1}.
	\end{equation}
	For $n=d$ and $n=d+1$, the index $\sigma-n+1$ equals $q/2-2$ and $q/2-3$, respectively. Since $d\le q/2-4$, both indices are at least the corresponding $n$. The monotonicity just proved makes the right-hand side of \eqref{eq:hilbert-difference} nonnegative in both cases.

	Finally, Lemma~\ref{lem:root-vanishing} gives $h_{d-1}=\dim\overline{\F}_q[X_1,X_2,X_3]_{d-1}=\binom{d+1}{2}$. Since $h_d$ and $h_{d+1}$ are at least this large, we obtain
	\[
	\begin{aligned}
		\dim\mathfrak a_d&\le\binom{d+2}{2}-\binom{d+1}{2}=d+1,\\
		\dim\mathfrak a_{d+1}&\le\binom{d+3}{2}-\binom{d+1}{2}=2d+3.
	\end{aligned}
	\]
	This completes the proof.
\end{proof}

Combining Lemmas~\ref{lem:root-quotient} and~\ref{lem:root-hilbert}, we obtain the estimates announced in \eqref{eq:root-targets}. Indeed, $\dim\overline{\F}_q[X_1,X_2,X_3]_0=1$ and $\dim\overline{\F}_q[X_1,X_2,X_3]_1=3$, so
\[
\begin{aligned}
	\dim\mathcal E_0&=3+\dim\mathfrak a_d\le3+(d+1)=d+4,\\
	\dim\mathcal E_1&=9+\dim\mathfrak a_{d+1}\le9+(2d+3)=2d+12.
\end{aligned}
\]

\subsection{Proof of the Schur product bound}\label{sec:root-proof}

The passage from polynomial relations to multipliers uses only \eqref{eq:root-cross} and linear algebra. Extend the spaces and maps to a field $\F$ containing $\F_q$. Let $T\subseteq\F^B$ be any code such that $T^\perp\subseteq Z_*$. As before, $U$ is generated by the three rows $\mathbf a_r$ of $(a_i)_{i\in B}$. Since $\mathbf u\mapsto A_{\mathbf u}$ is linear and $\F[X_1,X_2,X_3]_1\mathcal E_0\subseteq\mathcal E_1$, we have a linear map
\begin{equation}\label{eq:root-psi}
	\begin{aligned}
		\Psi\colon (T^\perp)^3&\longrightarrow\mathcal E_1,\\
		(\mathbf u_1,\mathbf u_2,\mathbf u_3)&\longmapsto X_1A_{\mathbf u_1}+X_2A_{\mathbf u_2}+X_3A_{\mathbf u_3}.
	\end{aligned}
\end{equation}
We shall recover a multiplier from each element of the kernel of this map.

\begin{proposition}\label{prop:root-multiplier-injection}
	For every $(\mathbf u_1,\mathbf u_2,\mathbf u_3)\in\ker\Psi$, there is a unique $\boldsymbol\rho\in\mathcal M(U,T^\perp)$ such that
	\begin{equation}\label{eq:root-recovered}
		\mathbf u_r=\boldsymbol\rho\star \mathbf a_r\qquad(1\le r\le3).
	\end{equation}
	The resulting map $\ker\Psi\longrightarrow\mathcal M(U,T^\perp)$ is linear and injective.
\end{proposition}

\begin{proof}
	Fix $(\mathbf u_1,\mathbf u_2,\mathbf u_3)\in\ker\Psi$ and $i\in B$. Restrict the identity $\sum_{r=1}^3 X_r A_{\mathbf u_r}=0$ to $H_i$ and take the cross product with $b_i$. By \eqref{eq:root-cross}, we obtain on $H_i$
	\[
	\begin{aligned}
		0&=b_i\times\left(\sum_{r=1}^3X_r A_{\mathbf u_r}\right)
		=\sum_{r=1}^3X_r(b_i\times A_{\mathbf u_r})\\
		&=\left(\sum_{r=1}^3u_{r,i}X_r\right)\mathbf F.
	\end{aligned}
	\]
	At least one component of $\mathbf F=(X_1^{q/2},X_2^{q/2},X_3^{q/2})^{\mathsf T}$ restricts to a nonzero polynomial on $H_i$. Since the coordinate ring of $H_i$ is a polynomial ring in two variables, we may cancel this component. It follows that the linear form $\sum_{r=1}^3u_{r,i}X_r$ vanishes on $\ker L_i$.

	The linear forms vanishing on $\ker L_i$ form the one-dimensional space spanned by $L_i$. Hence there is a unique $\rho_i\in\F$ such that, as an identity of linear forms on the ambient space,
	\[
	\sum_{r=1}^3u_{r,i}X_r=\rho_i L_i(X)=\sum_{r=1}^3\rho_i a_{r,i}X_r.
	\]
	Comparing coefficients gives $u_{r,i}=\rho_i a_{r,i}$ for all $r$. As $i$ varies, this gives \eqref{eq:root-recovered} with $\boldsymbol\rho=(\rho_i)_{i\in B}$. Since each $\mathbf u_r$ belongs to $T^\perp$ and the three rows $\mathbf a_r$ span $U$, we obtain $\boldsymbol\rho\star U\subseteq T^\perp$, as required.

	For each $i$, choose an index $r$ with $a_{r,i}\ne0$. Then $\rho_i=u_{r,i}/a_{r,i}$, which depends linearly on the triple. Finally, if $\boldsymbol\rho=0$, equation~\eqref{eq:root-recovered} gives $\mathbf u_1=\mathbf u_2=\mathbf u_3=0$. This proves injectivity.
\end{proof}

\begin{proof}[Proof of Theorem~\ref{Thm: product}]
	We now return to $\F_q$, with $N=q-k+4$ and $d=k-4$. By Proposition~\ref{prop:root-local}, $T^\perp\subseteq Z_*$. The domain of $\Psi$ has dimension $3k$, while \eqref{eq:root-targets} gives $\dim\mathcal E_1\le 2d+12=2k+4$. Thus
	\begin{equation}\label{eq:root-nullity}
		\dim\ker\Psi\ge 3k-(2k+4)=k-4.
	\end{equation}
	Proposition~\ref{prop:root-multiplier-injection} now gives \eqref{Eqn: multiplier_bound}. For $S\subseteq B$ of size $k+j$, Lemma~\ref{Lem: multiplier_bound} yields
	\[
	\dim\bigl((U|_S)\star T_S\bigr)\le |S|-\dim\mathcal M(U,T^\perp)\le(k+j)-(k-4)=j+4.
	\]
\end{proof}

\begin{corollary}\label{cor:product}
	Let $S\subseteq B$. If $|S|=k+6$, the eighteen products of the three basis vectors of $U|_S$ with the six basis vectors of $T_S$ satisfy at least eight linearly independent relations. If $|S|=k+5$, the corresponding fifteen products span a space of dimension at most nine.
\end{corollary}

\begin{proof}
	Since $U$ is a three-dimensional MDS code and $|S|\ge3$, its puncturing $U|_S$ has dimension three. Writing $|S|=k+j$, we see from \eqref{eq:root-shortening} that $\dim T_S=j$. The $3j$ pairwise products span a space of dimension at most $j+4$, so the space of relations has dimension at least $3j-(j+4)=2j-4$. Taking $j=6$ and $j=5$ gives the assertions.
\end{proof}

\subsection{Explicit generators of the dual code}\label{sec:checks}

For the code of Theorem~\ref{Thm: product}, the first estimate in \eqref{eq:root-targets} gives $\dim\mathcal E_0\le d+4=k$. Combining this with \eqref{eq:root-inclusion}, we find
\[
T^\perp\subseteq Z_*,\qquad k=\dim T^\perp\le\dim Z_*\le\dim\mathcal E_0\le k.
\]
Thus the local interpolation conditions characterize $T^\perp$ exactly. Taking orthogonal complements, we obtain
\begin{equation}\label{eq:root-check-sum}
	T^\perp=\bigcap_{i\in B}Z_i,\qquad T=\sum_{i\in B}Z_i^\perp.
\end{equation}
It remains to describe each $Z_i^\perp$. We first give a formula over an arbitrary field. We then explain the symmetry of the weights in characteristic two.

\begin{lemma}\label{lem:root-weights}
	Let $H$ be a two-dimensional vector space over an arbitrary field $\F$, equipped with a nonzero alternating bilinear form $[\ ,\ ]$. Let $p_1,\ldots,p_m$ represent distinct points of $\PP(H)$, where $m\ge2$. For every homogeneous form $P$ of degree $m-2$ on $H$, we have
	\[
	\sum_{j=1}^m\frac{P(p_j)}{\prod_{\ell\ne j}[p_j,p_\ell]}=0.
	\]
\end{lemma}

\begin{proof}
	Replacing each $p_j$ by $\lambda_jp_j$ multiplies every summand by the same scalar $(\prod_{\ell=1}^m\lambda_\ell)^{-1}$. Indeed, the numerator acquires a factor $\lambda_j^{m-2}$ and the denominator a factor $\lambda_j^{m-1}\prod_{\ell\ne j}\lambda_\ell$. After extending scalars if necessary, choose an affine chart containing all the points and take $p_j=(1,s_j)^{\mathsf T}$. The $s_j$ are distinct, and $[p_j,p_\ell]$ is a fixed nonzero multiple of $s_j-s_\ell$. Lagrange interpolation gives
	\[
	P(1,x)=\sum_{j=1}^m P(1,s_j)\prod_{\ell\ne j}\frac{x-s_\ell}{s_j-s_\ell}.
	\]
	The coefficient of $x^{m-1}$ on the left is zero. Comparing coefficients gives the asserted identity.
\end{proof}

Return to the local spaces $Z_i$ defined by \eqref{eq:local-interpolation} over $\F_q$. Since $N=q-k+4$ and $k\le q/2$, we have $N\ge q/2+4$. Put $V=\F_q^3$ and fix $i\in B$. The isomorphism $V/\langle a_i\rangle\simeq H_i$ induced by $v\mapsto a_i\times v$ gives a nonzero alternating form on $H_i$ defined by $[a_i\times v,a_i\times w]_i:=\det(a_i,v,w).$
This is well defined because adding a multiple of $a_i$ to either $v$ or $w$ leaves the determinant unchanged. In particular, $[p_{ij},p_{i\ell}]_i=\det(a_i,a_j,a_\ell)$. For $j\ne i$ put
\begin{equation}\label{eq:phi}
	\omega_{ij}:=\left(\prod_{\ell\in B\setminus\{i,j\}}\det(a_i,a_j,a_\ell)\right)^{-1}.
\end{equation}
The arc condition gives $\omega_{ij}\ne0$. Interchanging $i$ and $j$ yields $\omega_{ji}=(-1)^{N-2}\omega_{ij}$.
Put $t=N-q/2-2$. For a homogeneous binary form $f$ of degree $t-1$ on $H_i$, define $\boldsymbol\eta_i(f)\in\F_q^B$ by
\begin{equation}\label{Eqn: eta_i}
	\bigl(\boldsymbol\eta_i(f)\bigr)_j=
	\begin{cases}
		0,&j=i,\\
		\omega_{ij}f(p_{ij}),&j\ne i.
	\end{cases}
\end{equation}
The zero in position $i$ accounts for the fact that $u_i$ is unrestricted in the definition of $Z_i$.

\begin{proposition}\label{prop:root-checks}
	For each $i\in B$, the map $f\mapsto\boldsymbol\eta_i(f)$ is an isomorphism from the space of homogeneous binary forms of degree $t-1$ on $H_i$ onto $Z_i^\perp$. In particular, for the code of Theorem~\ref{Thm: product}, we have
	\begin{equation}\label{eq:checkspace}
		T=\spn_{\F_q}\{\boldsymbol\eta_i(f):i\in B,\ f\text{ a binary form of degree }t-1\text{ on }H_i\}.
	\end{equation}
\end{proposition}

\begin{proof}
	Let $\mathbf u\in Z_i$ and let $G_{\mathbf u,i}$ be the corresponding form of degree $q/2$. The product $G_{\mathbf u,i}f$ has degree $q/2+t-1=N-3$. Applying Lemma~\ref{lem:root-weights} to the $N-1$ points represented by $p_{ij}$ on $\PP(H_i)$, we obtain
	\[
	\begin{aligned}
		\langle\mathbf u,\boldsymbol\eta_i(f)\rangle
		&=\sum_{j\in B\setminus\{i\}}\omega_{ij}G_{\mathbf u,i}(p_{ij})f(p_{ij})\\
		&=\sum_{j\in B\setminus\{i\}}\frac{(G_{\mathbf u,i}f)(p_{ij})}{\prod_{\ell\in B\setminus\{i,j\}}[p_{ij},p_{i\ell}]_i}=0.
	\end{aligned}
	\]
	Thus $\boldsymbol\eta_i(f)\in Z_i^\perp$.

	If $\boldsymbol\eta_i(f)=0$, the nonvanishing of the weights forces $f$ to vanish at $N-1$ distinct points. Since $N-1>t-1$, this implies $f=0$. Thus the image has dimension $t$. By \eqref{Eqn: dim_Zi}, we also have $\dim Z_i^\perp=N-(q/2+2)=t.$
	This proves surjectivity. For the code of Theorem~\ref{Thm: product}, the spanning assertion follows from \eqref{eq:root-check-sum}.
\end{proof}

In our setting, $N=q-k+4$, so $t=q/2-k+2$ and $\dim T=N-k=2t$. For use in the later sections, we also express the weights as $\Phi_i(p_{ij})$. Indeed, choose coordinates $(x,y)$ on $H_i$ in which $[\ ,\ ]_i$ is the standard determinant. Then $[p_{ij},X]_i=L_j(X)$ for $X\in H_i$. The form $x^qy-xy^q$ vanishes simply at all the rational points of $\PP(H_i)$. Hence
\[
\Phi_i:=\frac{x^qy-xy^q}{\prod_{\ell\in B\setminus\{i\}}L_\ell|_{H_i}}
\]
is a binary form of degree $k-2$, vanishing precisely at the rational directions through $[a_i]$ unused by the arc. Its normalization is independent of the chosen coordinates, since changes preserving the determinant have determinant one and are defined over $\F_q$. At $p_{ij}=(x_0,y_0)^{\mathsf T}$ the differential of the numerator sends $(u,v)^{\mathsf T}$ to $x_0v-y_0u$, which is $L_j((u,v)^{\mathsf T})$ in these coordinates. Differentiating the product defining the numerator and cancelling this nonzero linear form gives
\begin{equation}\label{eq:phi-eval}
\Phi_i(p_{ij})=\left(\prod_{\ell\in B\setminus\{i,j\}} L_\ell(p_{ij})\right)^{-1}=\omega_{ij}=\omega_{ji}=\Phi_j(p_{ji}).
\end{equation}

For later use, given $A\subseteq B\setminus\{i\}$ with $|A|\le t-1$, the word $\boldsymbol\eta_i(f)$ vanishes at every position in $A$ if and only if $f$ is divisible by $\prod_{j\in A}(L_j|_{H_i}).$
This follows from $\omega_{ij}\ne0$ and the distinctness of the zeros of the indicated linear factors.

When $k=q/2$, we have $t=2$. Every linear form on $H_i$ extends to a linear form on $V^\vee$ and hence has the form $p\mapsto p(x)$ for some $x\in V$. The covectors $\omega_{ij}p_{ij}$, extended by zero on the diagonal, are symmetric in $i,j$ by \eqref{eq:phi-eval}. This yields the alternating forms of Section~\ref{sec:central}.

\section{Plane projections and low-degree curves}\label{sec:plane}

We use the Schur product bound to find a quartic through almost all
the points of a plane projection. Curves are defined over $\F_q$
unless otherwise stated, and geometric components are taken over
$\overline{\F}_q$.

\begin{theorem}\label{thm: plain_quartic}
Let $q=2^m$ with $m\ge15$, and let $84\le k<q/2$. For every plane
projection of an arc of size $q+1$ in $\PP^{k-1}(\F_q)$, there is
a plane quartic $\Gamma$ over $\F_q$ with the following properties.
\begin{enumerate}
\item All but at most $21$ points of the projected arc lie on $\Gamma$.
\item Every geometric irreducible component of $\Gamma$ has degree
at most three.
\end{enumerate}
\end{theorem}

We prove (1) here and (2) in Section~\ref{sec:quartic}. First fix
$k+6$ projected points. The relations of Corollary~\ref{cor:product}
give a matrix of linear forms. Its minors either yield a quartic
directly or show that the auxiliary code comes from evaluating
quadratic forms. In the latter case we vary the center of projection
to obtain a quartic. We then pass from sets of $k+6$ points to the
whole projection, keeping the same bound of $21$ exceptions.

\subsection{Linear relations from the Schur product bound}\label{Sect: Schur_bound_relation}

Let $C$ be the row space of a matrix $M$ representing the arc in
Theorem~\ref{thm: plain_quartic}. Fix a plane projection
from $W_{I'}$, where $I'=\{i_4,\ldots,i_k\}$, and let $B'$ be
the complementary set of labels. As in \eqref{Eqn: M}, choose
coordinates so that $g_{i_j}=e_j$ for $4\le j\le k$. For $i\in B'$ write
\[
 g_i=(X_i,Y_i,Z_i,W_{4i},\ldots,W_{ki})^{\mathsf T},
 \qquad a_i=\pi_{I'}(g_i)=(X_i,Y_i,Z_i)^{\mathsf T}.
\]
The three coordinate rows $\mathbf X_{B'},\mathbf Y_{B'},\mathbf Z_{B'}$
of the projection span $U_{B'}=C_{B'}$. We denote the quartic
sought for this projection by $\Gamma_{I'}$.

Since $k<q/2$, we have $|B'|=q-k+4\ge k+6$. Fix any $S\subseteq B'$
of size $k+6$. By \eqref{eq:root-shortening}, the shortening of
$T=((C|_{B'})^\perp)^{[q/2]}$ to $S$ is the six-dimensional MDS code
\[
 T_S=\bigl((C|_S)^\perp\bigr)^{[q/2]}.
\]
In particular, $T_S$ depends only on $C$ and $S$, a fact we shall
use when changing the center of projection in Section~\ref{sec:exchange}.

Choose a generator matrix of $T_S$ with rows $\mathbf v_1,\ldots,\mathbf v_6$
and columns $z_i$, so that
\begin{equation}\label{Eqn: G_S}
 \mathcal G_S=(z_i)_{i\in S},\qquad
 z_i=(v_{1i},\ldots,v_{6i})^{\mathsf T},\qquad
 \mathbf v_\nu=(v_{\nu i})_{i\in S}.
\end{equation}
Any six distinct columns $z_i$ are linearly independent.
By Corollary~\ref{cor:product},
\begin{equation}\label{Eqn: six_row_product_bound}
 \dim\bigl((U_{B'}|_S)\star T_S\bigr)\le10.
\end{equation}
Thus the eighteen products of the three coordinate rows restricted
to $S$ with the six rows of $\mathcal G_S$ satisfy at least eight
independent linear relations.

In any such relation, group the three terms involving each
$\mathbf v_\nu$. Their coefficients define a linear form
$L_\nu(X,Y,Z)$. Reading the relation one coordinate at a time gives
\begin{equation}\label{Eqn: linear_relations}
 \sum_{\nu=1}^6 L_\nu(a_i)v_{\nu i}=0\qquad(i\in S).
\end{equation}
Conversely, the coefficients of the six forms recover the relation.
Choose eight independent relations and arrange the corresponding
six-tuples of forms as the rows of the $8\times6$ matrix
\begin{equation}\label{Eqn: A(XYZ)}
 \mathsf A(X,Y,Z)=\bigl(L_{h\nu}(X,Y,Z)\bigr)_{1\le h\le8,\ 1\le\nu\le6}.
\end{equation}
Its rows are linearly independent over $\F_q$ in
$(\F_q[X,Y,Z]_1)^6$, and \eqref{Eqn: linear_relations} gives
\begin{equation}\label{Eqn: matrix_relation}
 \mathsf A(a_i)z_i=0\qquad(i\in S).
\end{equation}

\subsection{The generic rank and maximal minors of the relation matrix}

In this subsection, we work over $\overline{\F}_q$. Let $r_{\mathsf A}$ denote the rank of $\mathsf A(X,Y,Z)$ over the function field $\overline{\F}_q(X,Y,Z)$. The common zero locus of the $r_{\mathsf A}\times r_{\mathsf A}$ minors consists precisely of the points $[a]\in\PP^2(\overline{\F}_q)$ at which $\rk \mathsf A(a)<r_{\mathsf A}$.

We take all gcds with leading coefficient one in a fixed monomial order, so the gcd of polynomials over $\F_q$ is fixed by Frobenius.
Let $G_{\mathsf A}(X,Y,Z)$ denote the greatest common divisor of all nonzero $r_{\mathsf A}\times r_{\mathsf A}$ minors of $\mathsf A$. Thus the curve defined by $G_{\mathsf A}(X,Y,Z)=0$, if nonempty, is the union of the one-dimensional irreducible components of the locus where the rank of $\mathsf A$ drops.

\begin{lemma}\label{Lem: A0_line_rank}
	For any line $\ell\subseteq\PP^2_{\overline{\F}_q}$, the restrictions of the eight rows of $\mathsf A$ to $\ell$ are linearly independent in $H^0(\ell,\OO_\ell(1))^{\oplus6}$ over $\overline{\F}_q$.
\end{lemma}
\begin{proof}
Let $f$ be a linear form defining $\ell$. A dependence on $\ell$
would give a nontrivial constant linear combination of the rows of
$\mathsf A$ with each entry divisible by $f$. This combination must
be $fc$ for some nonzero constant row vector $c$, since the entries
are linear and the rows remain independent over $\overline{\F}_q$.
By \eqref{Eqn: matrix_relation}, $f(a_i)cz_i=0$ for all $i\in S$.
At most two of the points $[a_i]$ lie on $\ell$, and at most five
of the $z_i$ satisfy $cz_i=0$, since any six are independent.
Thus $|S|\le7$, a contradiction.
\end{proof}

The generic row space of $\mathsf A$ determines a rational map
\begin{equation}\label{Eqn: varphi_A}
	\varphi_{\mathsf A}:\PP^2_{\overline{\F}_q}\dashrightarrow\operatorname{Gr}(r_{\mathsf A},6)\hookrightarrow\PP^{\binom{6}{r_{\mathsf A}}-1},
\end{equation}
where $\operatorname{Gr}(r_{\mathsf A},6)$ denotes the Grassmannian of $r_{\mathsf A}$-dimensional subspaces of $\overline{\F}_q^6$, and the second arrow is the Pl\"ucker embedding. For details on Grassmannians, the Pl\"ucker embedding and the associated sheaves, see \cite[\S~3.2]{EH16}. To describe the map in coordinates, choose a row set $I_0$ such that the corresponding $r_{\mathsf A}\times6$ submatrix $\mathsf A'$ has generic rank $r_{\mathsf A}$. Then the map $\varphi_{\mathsf A}$ is represented by the maximal minors of $\mathsf A'$. After removing their greatest common divisor in $\overline{\F}_q[X,Y,Z]$, we may write
\[
\varphi_{\mathsf A}([X:Y:Z])=[P_J(X,Y,Z)]_{J\subseteq\{1,\ldots,6\},\,|J|=r_{\mathsf A}},
\]
where the nonzero $P_J$ are homogeneous polynomials of the same degree $e$ with no nonconstant common factor. We refer to $(P_J)_J$ as the primitive Pl\"ucker coordinates of $\varphi_{\mathsf A}$.

The above map is independent of the choice of $I_0$. In fact, for any other $I$, the rows of the corresponding submatrix $\mathsf A_I$ belong to the generic row space of $\mathsf A'$. Hence there exists a matrix
$
C_I\in\operatorname{Mat}_{r_{\mathsf A}\times r_{\mathsf A}}
(\overline{\F}_q(X,Y,Z))
$
such that $\mathsf A_I=C_I\mathsf A'$. Let $\{M_{I,J}\}_J$ be the corresponding $r_{\mathsf A}\times r_{\mathsf A}$ minors of $\mathsf A_I$, and denote by $N$ the greatest common divisor of the nonzero maximal minors $\{M_{I_0, J}\}_J$ of $\mathsf A'$. Then $M_{I,J}=\det(C_I)N P_J$. Thus, when $\det(C_I)\neq 0$, the map induced by $(M_{I,J})_J$ is the same as the one induced by $(P_J)_J$.

For the proof of the next lemma, recall that the degree of a vector bundle $\mathcal F$ on a smooth projective curve $X$ is defined by $\deg\mathcal F:=\deg(\det\mathcal F)$ (see \cite[Definition~4.2]{Ramanan}\footnote{Although the definition in \cite{Ramanan} is given over $\mathbb C$, the same definition applies over an arbitrary algebraically closed field.}).

\begin{lemma}\label{Lem: degree_maximal_minors}
	With the above notation, one has
	$
	\deg G_{\mathsf A}+e\le 2r_{\mathsf A}-8.
	$
\end{lemma}

\begin{proof}
	For each $I\subset \{1, \dots, 8\}$ with $|I|=r_{\mathsf A}$, the identity $M_{I,J}=\det(C_I)N P_J$ and the fact that $\gcd_JP_J=1$ show that $\det(C_I)N$ is a polynomial, homogeneous of degree $r_{\mathsf A}-e$ if nonzero. Hence the definition of $G_{\mathsf A}$ gives
	$
	G_{\mathsf A}=\gcd_I\bigl(\det(C_I)N\bigr).
	$
	Write $F_I=\det(C_I)N/G_{\mathsf A}$. Then
	$
	\gcd_I F_I=1.
	$
	In particular, the common zero locus of the nonzero $F_I$ in $\PP^2_{\overline{\F}_q}$ is finite.

	Choose a general line $\ell\subseteq\PP^2_{\overline{\F}_q}$ avoiding this common zero locus and the common zero locus of the primitive Pl\"ucker coordinates. We may also assume that $G_{\mathsf A}|_\ell\ne0$ and that $\mathsf A|_\ell$ has generic rank $r_{\mathsf A}$. Consider the morphism
	\[
	\OO_\ell^{\oplus8}\xrightarrow{\mathsf A|_\ell}\OO_\ell(1)^{\oplus6},
	\qquad
	(s_1,\ldots,s_8)\longmapsto
	(s_1,\ldots,s_8)\mathsf A|_\ell
	=
	\left(\sum_{h=1}^8s_hL_{h\nu}|_\ell\right)_{\nu=1}^6.
	\]
	Let $\mathscr E_\ell$ denote its image sheaf, which is locally free of rank $r_{\mathsf A}$, since it is a coherent torsion-free sheaf on the smooth curve $\ell$. The surjection $\OO_\ell^{\oplus8}\twoheadrightarrow\mathscr E_\ell$ shows that $\mathscr E_\ell$ is globally generated. Its eight generating sections are linearly independent by Lemma~\ref{Lem: A0_line_rank}. Thus $h^0(\ell,\mathscr E_\ell)\ge8$. Since $\ell$ is a projective line and $\mathscr E_\ell$ is globally generated, Serre duality gives $H^1(\ell,\mathscr E_\ell)=0$. By the Riemann--Roch theorem for vector bundles on curves (\cite[Appendix~A, Theorem~4.1]{Hartshorne} or \cite[Theorem~4.4]{Ramanan}), we obtain
	\begin{equation}\label{Eqn: degree_E_lower_bound}
		8\le h^0(\ell,\mathscr E_\ell)=r_{\mathsf A}+\deg\mathscr E_\ell.
	\end{equation}

	Fix an $r_{\mathsf A}$-element subset $J_0\subseteq\{1,\ldots,6\}$ such that $P_{J_0}|_\ell\ne0$, and consider the coordinate projection
	$
	\pi_{J_0}:\OO_\ell(1)^{\oplus6}\longrightarrow\OO_\ell(1)^{\oplus r_{\mathsf A}}.
	$ Since the restriction of $\pi_{J_0}$ to $\mathscr E_\ell$ is generically an isomorphism, taking determinants gives a nonzero morphism of invertible sheaves $\det(\pi_{J_0}|_{\mathscr E_\ell}): \det\mathscr E_\ell\longrightarrow\OO_\ell(r_{\mathsf A}).$
	Let $D_{J_0}$ be the effective divisor of zeros of $\det(\pi_{J_0}|_{\mathscr E_\ell})$. Then
	\begin{equation}\label{Eqn: 05}
		\OO_\ell(D_{J_0})\cong
		(\det\mathscr E_\ell)^\vee\otimes\OO_\ell(r_{\mathsf A}).
	\end{equation}
	Taking the $r_{\mathsf A}$-th exterior power of the composition
	$
	\OO_\ell^{\oplus8}\twoheadrightarrow\mathscr E_\ell
	\xrightarrow{\pi_{J_0}|_{\mathscr E_\ell}}\OO_\ell(1)^{\oplus r_{\mathsf A}},
	$
	we obtain
	\[
	\OO_\ell^{\oplus\binom{8}{r_{\mathsf A}}}
	\twoheadrightarrow\det\mathscr E_\ell
	\overset{\det(\pi_{J_0}|_{\mathscr E_\ell})}{\longrightarrow}\OO_\ell(r_{\mathsf A}).
	\]
	The composition is represented by the minors $M_{I,J_0}|_\ell$. Since $\OO_\ell^{\oplus\binom{8}{r_{\mathsf A}}}\twoheadrightarrow\det\mathscr E_\ell$
	is surjective, the maximal minors $M_{I,J_0}|_\ell$ locally generate
	the same ideal as the morphism
	$\det\mathscr E_\ell\hookrightarrow\OO_\ell(r_{\mathsf A})$.
	Consequently, their common zero divisor is precisely $D_{J_0}$. On the other hand, since $\ell$ avoids the common zeros of the $F_I$, we have
	$
	\gcd_I(M_{I,J_0}|_\ell)
	=(G_{\mathsf A}|_\ell)(P_{J_0}|_\ell)
	$
	up to a nonzero constant. Therefore, $\deg D_{J_0}=\deg G_{\mathsf A}+e.$

	Finally, by \eqref{Eqn: degree_E_lower_bound} and \eqref{Eqn: 05} we conclude that $\deg G_{\mathsf A}+e =\deg D_{J_0} =r_{\mathsf A}-\deg\mathscr E_\ell \le 2r_{\mathsf A}-8,$
	as desired.
\end{proof}

\subsection{A plane quartic in the constant-annihilator case}\label{sec:dichotomy}
Let $K=\overline{\F}_q(X,Y,Z)$. By viewing the entries of $\mathsf A$ in \eqref{Eqn: A(XYZ)} as elements of $K$, we obtain a $K$-linear map $\mathsf A_K:K^6\longrightarrow K^8,\; v\longmapsto \mathsf A(X,Y,Z)v.$
We call $\mathcal K=\ker \mathsf A_K$ the \emph{generic right kernel} of $\mathsf A$. It has a \emph{constant annihilator} if there exist constants $c_1,\ldots,c_6\in\overline{\F}_q$, not all zero, such that $c_1v_1+\cdots+c_6v_6=0$ for every $v=(v_1,\ldots,v_6)^{\mathsf T}\in\mathcal K$.
We first prove Proposition~\ref{prop:quartic_sample} for those $S$ for which $\mathcal K$ has a constant annihilator (Proposition~\ref{Prop:quartic-equation_annihilator} below).

Suppose that there exists a nonzero constant vector $c\in(\overline{\F}_q^6)^\vee$ annihilating $\mathcal K$. Since the row space of $\mathsf A_K$ is the annihilator of $\mathcal K$, the vector $c$ belongs to the generic row space of $\mathsf A$. Hence all minors of order $r_{\mathsf A}+1$ of the matrix obtained by adjoining $c$ as a row to $\mathsf A$ vanish identically. Thus whenever $\rk \mathsf A(a_i)=r_{\mathsf A}$, the vector $c$ belongs to the row space of $\mathsf A(a_i)$. For every such $i\in S$, \eqref{Eqn: matrix_relation} and \eqref{Eqn: G_S} give
$
c(z_i)=0.
$
All such $z_i$ span a subspace of $\overline{\F}_q^6$ with dimension at most five. Since any six distinct columns $z_i$ are linearly independent, at most five indices $i\in S$ can satisfy $\rk \mathsf A(a_i)=r_{\mathsf A}$.

Recall that $M_{I,J}$ denotes the $r_{\mathsf A}\times r_{\mathsf A}$ minor of $\mathsf A$ determined by the row set $I$ and the column set $J$. By the definition of $G_{\mathsf A}$, the nonzero polynomials $F_{I,J}=M_{I,J}/G_{\mathsf A}$ have no common nonconstant factor and are homogeneous of degree $r_{\mathsf A}-\deg G_{\mathsf A}$. Fix a nonzero $F$ in their span over $\overline{\F}_q$. For each irreducible factor of $F$, the forms in this span divisible by that factor constitute a proper subspace. Since $\overline{\F}_q$ is infinite, we can choose a nonzero $G$ outside the union of these finitely many subspaces. By B\'ezout's theorem, their common zero locus contains at most $(r_{\mathsf A}-\deg G_{\mathsf A})^2$ points.

Let $H_0$ be the square-free part of $G_{\mathsf A}$, i.e., the product of the distinct irreducible factors of $G_{\mathsf A}$ over $\overline{\F}_q$. Thus $G_{\mathsf A}$ and $H_0$ have the same zero locus, and $\deg H_0\le\deg G_{\mathsf A}$. For every index $i\in S$, if $H_0(a_i)\ne0$ and $\rk \mathsf A(a_i)<r_{\mathsf A}$, then $a_i$ is a common zero of $F$ and $G$, since all the $r_{\mathsf A}\times r_{\mathsf A}$ minors vanish at $a_i$. Combining this with the bounds of the two preceding paragraphs, we obtain $\bigl|\{i\in S:H_0(a_i)\ne0\}\bigr|\le 5+(r_{\mathsf A}-\deg G_{\mathsf A})^2.$

We claim that $\deg H_0\ge2$. Indeed, if $\deg H_0\le1$, then the zero locus of $H_0$ is either empty or a line. Since the points $[a_i]$ form an arc, at most two of them satisfy $H_0(a_i)=0$. Hence
\[
|S|=|\{i\in S: H_0(a_i)=0\}|+\bigl|\{i\in S:H_0(a_i)\ne0\}\bigr|\le 2+5+(r_{\mathsf A}-\deg G_{\mathsf A})^2\le43,
\]
contradicting $|S|=k+6\ge90$. Thus $\deg H_0\ge2$. It follows that
\[
\bigl|\{i\in S:H_0(a_i)\ne0\}\bigr|
\le 5+(r_{\mathsf A}-\deg G_{\mathsf A})^2
\le 5+4^2=21.
\]

\begin{proposition}\label{Prop:quartic-equation_annihilator}
	If $\mathcal K$ has a constant annihilator, then there exists a nonzero homogeneous quartic polynomial $Q\in\F_q[X,Y,Z]_4$ such that $Q(a_i)=0$ for all but at most $21$ indices $i\in S$.
\end{proposition}
\begin{proof}
	By Lemma~\ref{Lem: degree_maximal_minors}, $\deg G_{\mathsf A}\le2r_{\mathsf A}-8\le4$. Since $G_{\mathsf A}$ is defined over $\F_q$, one can choose a nonzero homogeneous polynomial $R\in\F_q[X,Y,Z]_{4-\deg G_{\mathsf A}}$ and put $Q=G_{\mathsf A}R$. Then $Q$ is homogeneous of degree four and vanishes at every point where $H_0$ vanishes.
\end{proof}

\subsection{Quadratic evaluation in the absence of a constant annihilator}\label{sec:no_annihilator}
We now suppose that no nonzero constant vector annihilates $\mathcal K$. We prove Proposition~\ref{prop:quartic_sample} for this $S$ in several steps. We first show that, after a fixed change of basis, each column $z_i$ is a nonzero scalar multiple of the quadratic Veronese vector evaluated at $a_i$ (see \eqref{Eqn: veronese_2} and Corollary~\ref{Cor:veronese_no_annihilator} below).

We have $r_{\mathsf A}\le5$, since otherwise $\mathcal K=0$ and every constant vector would annihilate it. Recall that $e=\deg P_J$ is the degree of the primitive Pl\"ucker coordinates of $\varphi_{\mathsf A}$. We have $e\ge1$. Otherwise, the primitive Pl\"ucker coordinates would all be constants, so the generic row space of $\mathsf A$ would be a fixed nonzero subspace of $\overline{\F}_q^6$, yielding a nonzero constant annihilator of $\mathcal K$. By Lemma~\ref{Lem: degree_maximal_minors}, $1\le e\le2r_{\mathsf A}-8,$
which forces $r_{\mathsf A}=5$. In particular,
$
\deg G_{\mathsf A}+e\le2.
$

Since $r_{\mathsf A}=5$, the generic right kernel $\mathcal K$ is one-dimensional over $K$. By the complementary-minor description of the kernel of a $5\times6$ matrix, the six primitive Pl\"ucker coordinates of the generic row space, up to signs, form a generator of $\mathcal K$. Denote these coordinates by $P_1,\ldots,P_6$. By construction, they are homogeneous polynomials of degree $e$ with no common nonconstant factor.

The absence of a constant annihilator means precisely that $P_1,\ldots,P_6$ are linearly independent in $\overline{\F}_q[X,Y,Z]_e$. Since $\dim_{\overline{\F}_q}\overline{\F}_q[X,Y,Z]_1\le 3$, we must have $e\ge2$. Combining this with $\deg G_{\mathsf A}+e\le2$, we conclude that
\begin{equation}
	{r_{\mathsf A}=5,\qquad e=2,\qquad \deg G_{\mathsf A}=0.}
\end{equation}
Thus $P_1,\ldots,P_6$ form a basis of the space of quadratics, both over $\F_q$ and over $\overline{\F}_q$.

\begin{lemma}
	Under the above conditions, $\rk \mathsf A(a)=5$ for every nonzero vector $a\in\overline{\F}_q^3$.
\end{lemma}
\begin{proof}
	Since the generic rank of $\mathsf A$ is five, we have $\rk \mathsf A(a)\le5$. Let $V$ be the eight-dimensional $\overline{\F}_q$-linear space spanned by the rows of $\mathsf A$. Thus every element $\mathbf L=(L_1,\ldots,L_6)\in V$ is a row vector whose entries are homogeneous linear forms in $X,Y,Z$. For any nonzero column vector $a\in\overline{\F}_q^3$, consider the evaluation map
	\[
	\operatorname{ev}_a:V\longrightarrow\operatorname{Mat}_{1\times6}(\overline{\F}_q),\qquad \mathbf L\longmapsto\mathbf L(a)=(L_1(a),\ldots,L_6(a)).
	\]
	Since the image of $\operatorname{ev}_a$ is precisely the row space of $\mathsf A(a)$, we have $\rk \mathsf A(a)=8-\dim_{\overline{\F}_q}\ker(\operatorname{ev}_a).$
	Thus it suffices to show that $\dim_{\overline{\F}_q}\ker(\operatorname{ev}_a)\le3$.

	Choose two linearly independent homogeneous linear forms $u,v\in\overline{\F}_q[X,Y,Z]_1$ vanishing at $a$. Since $u,v$ form a basis of the space of homogeneous linear forms vanishing at $a$, every element $\mathbf L\in\ker(\operatorname{ev}_a)$ can be uniquely written as $\mathbf L(X,Y,Z)=u(X,Y,Z)\mathbf c+v(X,Y,Z)\mathbf d,$
	where $\mathbf c=(c_1,\ldots,c_6)$ and $\mathbf d=(d_1,\ldots,d_6)$ are constant row vectors with entries in $\overline{\F}_q$. We define the \emph{Veronese vector}
	\begin{equation}\label{Eqn: veronese_2}
		\nu_2(X,Y,Z)=(P_1,\ldots,P_6)^{\mathsf T}
	\end{equation}
	to be the column vector whose entries are the primitive Pl\"ucker coordinates. Since $\mathbf L$ is a constant linear combination of the rows of $\mathsf A$, the polynomial identity $\mathsf A(X,Y,Z)\nu_2(X,Y,Z)=0$ implies that
	\[
	0=\mathbf L\nu_2=u(\mathbf c\nu_2)+v(\mathbf d\nu_2)=u\sum_{\nu=1}^6c_\nu P_\nu+v\sum_{\nu=1}^6d_\nu P_\nu.
	\]
	As $u$ and $v$ are relatively prime, there exists a unique homogeneous linear form $h\in\overline{\F}_q[X,Y,Z]_1$ such that
	\[
	\sum_{\nu=1}^6c_\nu P_\nu=vh,\qquad \sum_{\nu=1}^6d_\nu P_\nu=-uh.
	\]
	Since $P_1,\ldots,P_6$ form a basis of $\overline{\F}_q[X,Y,Z]_2$, the linear form $h$ uniquely determines the coefficients $c_\nu,d_\nu$, and hence the row vector $\mathbf L$. Thus the assignment $\mathbf L\mapsto h$ defines an injective $\overline{\F}_q$-linear map $\ker(\operatorname{ev}_a)\hookrightarrow\overline{\F}_q[X,Y,Z]_1.$
	Consequently, $\dim_{\overline{\F}_q}\ker(\operatorname{ev}_a)\le3$, and hence $\rk \mathsf A(a)\ge5$. This completes the proof.
\end{proof}

\begin{corollary}\label{Cor:veronese_no_annihilator}
	Suppose that $\mathcal K$ has no nonzero constant annihilator. Then for every $i\in S$ there exists $\lambda_i\in\F_q^\times$ such that
	\begin{equation}\label{Eqn: veronese_z_i}
		z_i=\lambda_i\nu_2(a_i).
	\end{equation}
	In particular, no conic in $\PP^2_{\overline{\F}_q}$ contains six distinct points of $\{[a_i]:i\in S\}$.
\end{corollary}

\begin{proof}
	By the preceding lemma, we have $\ker \mathsf A(a_i)=\langle\nu_2(a_i)\rangle$ for every $i\in S$. By \eqref{Eqn: matrix_relation}, $\mathsf A(a_i)z_i=0$ for every $i\in S$, and $z_i\ne0$. Thus there exists $\lambda_i\in\F_q^\times$ such that $z_i=\lambda_i\nu_2(a_i)$.

	By the MDS property of $T_S$, any six distinct columns $z_i$ are linearly independent over $\overline{\F}_q$. It follows from \eqref{Eqn: veronese_z_i} that any six corresponding vectors $\nu_2(a_i)$ are also linearly independent. Suppose that a conic $Q$ contains six distinct points $[a_{i_1}],\ldots,[a_{i_6}]$. Then there exists a nonzero vector $(c_1,\ldots,c_6)\in\overline{\F}_q^6$ such that $0=Q(a_{i_j})=(c_1,\ldots,c_6)\nu_2(a_{i_j}) \;\text{for every }1\le j\le6.$
	Thus the six vectors $\nu_2(a_{i_1}),\ldots,\nu_2(a_{i_6})$ lie in the same five-dimensional hyperplane, contradicting their linear independence.
\end{proof}

Recall that in Section~\ref{Sect: Schur_bound_relation}, we constructed a six-dimensional MDS code $T_S$ with generator matrix $\mathcal G_S=(z_i)_{i\in S}$ as in \eqref{Eqn: G_S}.
\begin{corollary}
	Suppose that $\mathcal K$ has no nonzero constant annihilator. Then
	\begin{equation}\label{Eqn: T_S_quadratic_evaluation}
		T_S=\left\{(\lambda_i f(a_i))_{i\in S}:f\in\F_q[X,Y,Z]_2\right\}.
	\end{equation}
\end{corollary}
\begin{proof}
	By Corollary~\ref{Cor:veronese_no_annihilator}, for every $i\in S$, there exists a nonzero scalar $\lambda_i\in\F_q^\times$ such that $z_i=\lambda_i\nu_2(a_i)$. Since $T_S$ is the row space of $\mathcal G_S$ and $P_1,\ldots,P_6$ form a basis of $\F_q[X,Y,Z]_2$, we obtain \eqref{Eqn: T_S_quadratic_evaluation}.
\end{proof}

We now seek a homogeneous polynomial of degree at most four vanishing at all but at most five of the points $[a_i]$, $i\in S$. To this end, we compare the Schur product bounds associated with two different plane projections of the original arc.

\subsection{Comparing plane projections from different centers}\label{sec:exchange}
We vary the center of projection. For each choice of $\beta\in S$, we either obtain a cubic through the points indexed by $S$ or construct three quintic forms $F_{\mu\nu}$ as in \eqref{eq:cross} below. Under the assumption that no quartic contains all but at most five of the projected points indexed by $S$, we show that at least two distinct choices of $\beta$ must make all three forms vanish identically. By Lemma~\ref{Lem: two_exchanged_cones}, these two centers give rise to distinct quadric cones in $\PP^3$, whose equations can be combined to produce a nonzero cubic vanishing at all $a_i$, $i\in S$. This contradiction will prove Proposition~\ref{Prop: quartic_equation_no_annihilator}.

Recall that in Section~\ref{Sect: Schur_bound_relation}, we fixed $I'=\{i_4,\ldots,i_k\}$ as the set of labels used for the plane projection. Fix a label $\alpha\in I'$ and put $I''=I'\setminus\{\alpha\}$. Consider the quotient map $\pi_{I''}:\F_q^k\longrightarrow\F_q^k/W_{I''}\cong\F_q^4.$
For every $i\in B'\cup\{\alpha\}$, put $\widetilde a_i=\pi_{I''}(g_i)$. By Lemma~\ref{lem:projection}, the points $[\widetilde a_i]$, $i\in B'\cup\{\alpha\}$, form an arc in $\PP^3(\F_q)$. The plane arc $\{[a_i]:i\in B'\}$ is obtained by projecting the arc $\{[\widetilde a_i]:i\in B'\cup\{\alpha\}\}$ in $\PP^3(\F_q)$ from the point $[\widetilde a_\alpha]$.

Now fix a label $\beta\in S$. After a linear change of coordinates in $\F_q^4$, we may assume that $\widetilde a_\alpha=(0,0,0,1)^{\mathsf T},\; \widetilde a_\beta=(0,0,1,0)^{\mathsf T}.$
Write $\widetilde a_i=(X_i,Y_i,Z_i,W_i)^{\mathsf T}$ for every $i\in B'\cup\{\alpha\}$. Then the original plane projection $\pi_{I'}$, corresponding to the set $I'=I''\cup\{\alpha\}$, and the plane projection corresponding to the set $I'_\beta=I''\cup\{\beta\}$ are respectively given by
\[
\pi_{I'}: (X,Y,Z,W)\mapsto (X,Y,Z), \qquad \pi_{I_\beta'}: (X,Y,Z,W)\mapsto (X,Y,W).
\]

Put $S_\beta=S\setminus\{\beta\}$, and let $T_{S_\beta}$ be the shortening of $T_S$ to $S_\beta$ as in Section~\ref{Sect: Schur_bound_relation}. Since $a_\beta=(0,0,1)^{\mathsf T}$, the description of $T_S$ in \eqref{Eqn: T_S_quadratic_evaluation} gives
\begin{equation}\label{Eqn: T_Sb_quadrics}
	T_{S_\beta}=\left\{(\lambda_i f(a_i))_{i\in S_\beta}:f\in V_\beta\right\},
\end{equation}
where
$
V_\beta=\{f\in\F_q[X,Y,Z]_2:f(a_\beta)=0\}=\spn_{\F_q}\{X^2,XY,Y^2,XZ,YZ\}.
$
By \eqref{eq:root-shortening}, $T_{S_\beta}=\bigl((C|_{S_\beta})^\perp\bigr)^{[q/2]}$ depends only on $C$ and $S_\beta$. It is therefore unchanged when we replace $I'$ by $I'_\beta$. Since $|S_\beta|=k+5$, applying Corollary~\ref{cor:product} to the projection from the new center gives
\begin{equation}\label{Eqn: exchanged_product_bound}
	\dim\left(\spn_{\F_q}\{\mathbf X_{S_\beta},\mathbf Y_{S_\beta},\mathbf W_{S_\beta}\}\star T_{S_\beta}\right)\le9.
\end{equation}

Consider the space of homogeneous cubic forms $\mathcal C_\beta=XV_\beta+YV_\beta+WV_\beta=H_\beta\oplus WV_\beta\subseteq\F_q[X,Y,Z,W]_3$,
where
$
H_\beta=XV_\beta+YV_\beta=\spn_{\F_q}\{X^3,X^2Y,XY^2,Y^3,X^2Z,XYZ,Y^2Z\}.
$
We have $\dim H_\beta=7$ and $\dim \mathcal C_\beta=12$. Consider the evaluation map
\begin{equation}\label{Eqn: map_ev}
	\widetilde{\operatorname{ev}}_{S_\beta}:\mathcal C_\beta\longrightarrow\F_q^{S_\beta},\qquad F\longmapsto(F(\widetilde a_i))_{i\in S_\beta}.
\end{equation}
By the description of $T_{S_\beta}$ in \eqref{Eqn: T_Sb_quadrics} and the definition of the Schur product, we have
\[
\spn_{\F_q}\{\mathbf X_{S_\beta},\mathbf Y_{S_\beta},\mathbf W_{S_\beta}\}\star T_{S_\beta}=\{(\lambda_i F(\widetilde a_i))_{i\in S_\beta}:F\in \mathcal C_\beta\}.
\]
Since every $\lambda_i$ is nonzero, the dimension of the above space is precisely the dimension of the image of $\widetilde{\operatorname{ev}}_{S_\beta}$. Thus, by \eqref{Eqn: exchanged_product_bound},
$
\dim\operatorname{im}\widetilde{\operatorname{ev}}_{S_\beta}\le9
$
and
$
\dim\ker\widetilde{\operatorname{ev}}_{S_\beta}\ge12-9=3.
$ The following lemma is immediate.

\begin{lemma}\label{Lem: ev_not_inj}
	If the restriction of $\widetilde{\operatorname{ev}}_{S_\beta}$ to $H_\beta$ is not injective, then there exists a nonzero cubic form $h\in H_\beta$ such that $h(a_i)=0$ for every $i\in S_\beta$.
\end{lemma}

We may therefore assume that the restriction of $\widetilde{\operatorname{ev}}_{S_\beta}$ to $H_\beta$ is injective. Choose three linearly independent cubic forms $F_1,F_2,F_3\in\ker\widetilde{\operatorname{ev}}_{S_\beta}$. Since $\mathcal C_\beta=H_\beta\oplus WV_\beta$, each $F_\mu$ can be uniquely written as $F_\mu=Wf_\mu-h_\mu,\; f_\mu\in V_\beta,\; h_\mu\in H_\beta.$
We claim that $f_1,f_2,f_3$ are linearly independent. Indeed, if $\sum_{\mu=1}^3c_\mu f_\mu=0$ for some $c_\mu\in\F_q$, then
\[
\sum_{\mu=1}^3c_\mu F_\mu=-\sum_{\mu=1}^3c_\mu h_\mu\in H_\beta\cap\ker\widetilde{\operatorname{ev}}_{S_\beta}=0.
\]
By the linear independence of $F_1,F_2,F_3$, we conclude that $c_1=c_2=c_3=0$.

Since $F_\mu\in\ker\widetilde{\operatorname{ev}}_{S_\beta}$, we have
\begin{equation}\label{Eqn: restored_coordinate_relation}
	W_if_\mu(a_i)=h_\mu(a_i)\qquad\text{for every }i\in S_\beta,\quad \mu=1,2,3.
\end{equation}
Moreover, since every element of $V_\beta$ vanishes at $[a_\beta]$, every element of $H_\beta=XV_\beta+YV_\beta$ vanishes to order at least two at $[a_\beta]$. In particular,
$
\ord_{[a_\beta]}f_\mu\ge1 $ and $ \ord_{[a_\beta]}h_\mu\ge2.
$

For each $1\le\mu<\nu\le3$, \eqref{Eqn: restored_coordinate_relation} shows that the homogeneous polynomial
\begin{equation}\label{eq:cross}
	F_{\mu\nu}:=h_\mu f_\nu-h_\nu f_\mu\in\F_q[X,Y,Z]_5
\end{equation}
vanishes at $a_i$ for every $i\in S_\beta$. Moreover, $\ord_{[a_\beta]}F_{\mu\nu}\ge3$. Therefore,
\begin{equation}\label{Eqn: cross_vanishing}
	F_{\mu\nu}(a_i)=0\quad\text{for every }i\in S,\qquad \ord_{[a_\beta]}F_{\mu\nu}\ge3.
\end{equation}
In particular, if at least one of the polynomials $F_{12},F_{13},F_{23}$ is nonzero, then there exists a plane quintic containing all the projected points $[a_i]$, $i\in S$, and having multiplicity at least three at $[a_\beta]$.

\begin{lemma}\label{Lem: exchange_cone}
	With the above notation, suppose that $F_{12}=F_{13}=F_{23}=0$. Then there exists a geometrically integral quadric surface in $\PP^3_{\F_q}$ containing all the points $[\widetilde a_i]$, $i\in S\cup\{\alpha\}$, and having $[\widetilde a_\beta]$ as its unique singular point.
\end{lemma}

\begin{proof}
	We first show that $h_\mu\ne0$ for every $\mu\in\{1,2,3\}$. Otherwise, by \eqref{Eqn: restored_coordinate_relation}, we would have $W_if_\mu(a_i)=0$ for every $i\in S_\beta$. Since $f_\mu$ is a nonzero quadratic form, Corollary~\ref{Cor:veronese_no_annihilator} shows that at most five indices $i\in S$ satisfy $f_\mu(a_i)=0$. On the other hand, since the points $[\widetilde a_i]$ form an arc in $\PP^3(\F_q)$, at most three of them lie in the plane defined by $W=0$. It follows that $|S_\beta|\le5+3=8$, contradicting $|S_\beta|=k+5$.

	Since $F_{12}=F_{13}=F_{23}=0$, by \eqref{eq:cross} we have
	$
	\frac{h_1}{f_1}=\frac{h_2}{f_2}=\frac{h_3}{f_3}
	$
	in $\F_q(X,Y,Z)$. Write this common fraction as $h/f$, where $f,h\in\F_q[X,Y,Z]$ are relatively prime nonzero homogeneous polynomials. We have $\deg f\le \deg f_\mu=2$, $\deg h\le \deg h_\mu=3$, and $\deg h=\deg f+1$. Moreover, since $f_\mu h=h_\mu f$, there exist homogeneous polynomials $d_1,d_2,d_3$ of degree $2-\deg f$ such that $f_\mu=fd_\mu,\; h_\mu=hd_\mu,\; \mu=1,2,3.$
	Since $f_1,f_2,f_3$ are linearly independent over $\F_q$, so are the polynomials $d_1,d_2,d_3$. Therefore $\deg d_\mu\ge 1$ and hence $\deg f\le1$.

	Suppose that $\deg f=0$. Then $h/f$ is a homogeneous linear form. By \eqref{Eqn: restored_coordinate_relation}, for every $i\in S_\beta$ satisfying $f_1(a_i)\ne0$, we have
	$
	W_i=\frac{h(a_i)}{f}.
	$
	Again, by Corollary~\ref{Cor:veronese_no_annihilator}, at most five indices $i\in S_\beta$ satisfy $f_1(a_i)=0$. Thus the plane defined by $W-h/f=0$ contains at least $|S_\beta|-5>3$ points $[\widetilde a_i]$, contradicting the arc condition in $\PP^3(\F_q)$.

	Therefore $\deg f=1$ and $\deg h=2$. In particular, $d_1,d_2,d_3$ form a basis of $\F_q[X,Y,Z]_1$. Choose $\mu\in\{1,2,3\}$ such that $d_\mu(a_\beta)\ne0$. Since $f_\mu=fd_\mu$ and $h_\mu=hd_\mu$, the inequalities $\ord_{[a_\beta]}f_\mu\ge1$ and $\ord_{[a_\beta]}h_\mu\ge2$ imply that
	$
	\ord_{[a_\beta]}f\ge1$ and $\ord_{[a_\beta]}h\ge2.
	$
	Recalling that $a_\beta=(0,0,1)^{\mathsf T}$, we deduce that $f\in\F_q[X,Y]_1$ and $h\in\F_q[X,Y]_2$.

	Substituting $f_\mu=fd_\mu$ and $h_\mu=hd_\mu$ into \eqref{Eqn: restored_coordinate_relation}, we obtain $\bigl(W_if(a_i)-h(a_i)\bigr)d_\mu(a_i)=0\;\text{for every }i\in S_\beta,\; \mu=1,2,3.$
	Since $d_1,d_2,d_3$ form a basis of $\F_q[X,Y,Z]_1$, they have no common zero in $\PP^2$. Consequently, $W_if(a_i)-h(a_i)=0$ for every $i\in S_\beta$. Thus the quadric surface $\Sigma_\beta: Wf(X,Y)-h(X,Y)=0$
	contains all the points $[\widetilde a_i]$, $i\in S_\beta$. Moreover, since $\widetilde a_\alpha=(0,0,0,1)^{\mathsf T}$ and $\widetilde a_\beta=(0,0,1,0)^{\mathsf T}$, both $[\widetilde a_\alpha]$ and $[\widetilde a_\beta]$ lie on $\Sigma_\beta$. Therefore $\Sigma_\beta$ contains all the points $[\widetilde a_i]$, $i\in S\cup\{\alpha\}$.

	It remains to show that $\Sigma_\beta$ is geometrically integral and that $[\widetilde a_\beta]$ is its unique singular point. Since $f$ is a linear form over $\F_q$ and does not divide $h$, the polynomials $f$ and $h$ remain relatively prime over $\overline{\F}_q$. Consequently, the polynomial $Wf(X,Y)-h(X,Y)$ is irreducible over $\overline{\F}_q$, since any nontrivial factorization would have a factor independent of $W$ dividing both $f$ and $h$.

	The same equation of $\Sigma_\beta$ also defines a geometrically integral conic in the plane with homogeneous coordinates $[X:Y:W]$. This conic is nonsingular, since every singular plane conic over $\overline{\F}_q$ is a union of two possibly coincident lines. Since the defining equation of $\Sigma_\beta$ is independent of $Z$, the surface $\Sigma_\beta$ is the cone over this conic with vertex $[\widetilde a_\beta]=[0:0:1:0]$. It follows that $[\widetilde a_\beta]$ is its unique singular point.
\end{proof}

\begin{lemma}\label{Lem: two_exchanged_cones}
	Suppose that there exist two distinct labels $\beta,\gamma\in S$ for which the hypotheses of Lemma~\ref{Lem: exchange_cone} are satisfied. Then there exists a nonzero homogeneous cubic polynomial $F\in\F_q[X,Y,Z]_3$ such that $F(a_i)=0$ for every $i\in S$.
\end{lemma}

\begin{proof}
	By Lemma~\ref{Lem: exchange_cone}, there exist two geometrically integral quadric surfaces $\Sigma_\beta,\Sigma_\gamma\subseteq\PP^3_{\F_q}$, both containing the points $[\widetilde a_i]$ for all $i\in S\cup\{\alpha\}$. Moreover, $[\widetilde a_\beta]$ and $[\widetilde a_\gamma]$ are the unique singular points of $\Sigma_\beta$ and $\Sigma_\gamma$, respectively. Since $\beta\ne\gamma$, we have $[\widetilde a_\beta]\ne[\widetilde a_\gamma]$, and hence $\Sigma_\beta\ne\Sigma_\gamma$.

	Note that the coordinates used in the construction of $\Sigma_\beta$ and $\Sigma_\gamma$ may depend on the choice of $\beta$ and $\gamma$. We now express both surfaces in the same homogeneous coordinates $[X:Y:Z:W]$ such that $\widetilde a_\alpha=(0,0,0,1)^{\mathsf T}$ and the original plane projection $\pi_{I'}$ is given by $[X:Y:Z:W]\mapsto[X:Y:Z]$. Since both surfaces contain $[\widetilde a_\alpha]$, the coefficient of $W^2$ in each of their defining equations must be zero. Thus their defining equations have the form
	\[
	\Sigma_\beta:WL_\beta(X,Y,Z)+Q_\beta(X,Y,Z)=0,\qquad
	\Sigma_\gamma:WL_\gamma(X,Y,Z)+Q_\gamma(X,Y,Z)=0,
	\]
	where $L_\beta,L_\gamma\in\F_q[X,Y,Z]_1$ and $Q_\beta,Q_\gamma\in\F_q[X,Y,Z]_2$. Moreover, since both surfaces are nonsingular at $[\widetilde a_\alpha]$, we have $L_\beta\ne0$ and $L_\gamma\ne0$.

	Since both surfaces contain $[\widetilde a_i]$ for every $i\in S$, we have $W_iL_\beta(a_i)+Q_\beta(a_i)=0$ and $W_iL_\gamma(a_i)+Q_\gamma(a_i)=0$. Thus the homogeneous polynomial $F:=L_\beta Q_\gamma-L_\gamma Q_\beta\in\F_q[X,Y,Z]_3$
	satisfies $F(a_i)=0$ for every $i\in S$.

	It remains to show that $F\ne0$. Suppose otherwise. Then $L_\beta Q_\gamma=L_\gamma Q_\beta.$
	Since $\Sigma_\beta$ and $\Sigma_\gamma$ are geometrically integral, we have $\gcd(L_\beta,Q_\beta)=\gcd(L_\gamma,Q_\gamma)=1$. It follows that $L_\gamma=cL_\beta$ for a scalar $c\in\F_q^\times$ and hence $Q_\gamma=cQ_\beta$. Consequently, the defining equations of $\Sigma_\beta$ and $\Sigma_\gamma$ differ only by a nonzero scalar, implying $\Sigma_\beta=\Sigma_\gamma$. This contradicts the fact that these two surfaces have distinct singular points. Therefore $F\ne0$, as desired.
\end{proof}

\begin{proposition}\label{Prop: quartic_equation_no_annihilator}
	Suppose that the generic right kernel $\mathcal K$ of $\mathsf A$ has no nonzero constant annihilator. Then there exists a nonzero homogeneous polynomial $Q\in\F_q[X,Y,Z]_4$ such that $Q(a_i)=0$ for all but at most five indices $i\in S$.
\end{proposition}

\begin{proof}
	For any fixed set of indices, the vanishing conditions on $Q$ are linear over $\F_q$. Thus a nonzero solution exists over $\F_q$ if and only if one exists over $\overline{\F}_q$.

	Suppose that no quartic over $\overline{\F}_q$ contains all but at most five of the points indexed by $S$. For every $\beta\in S$, the restriction of $\widetilde{\operatorname{ev}}_{S_\beta}$ in \eqref{Eqn: map_ev} to $H_\beta$ is then injective. Indeed, multiplying the cubic in Lemma~\ref{Lem: ev_not_inj} by a linear form vanishing at $a_\beta$ would give a quartic through all the points indexed by $S$. Consequently, for every $\beta\in S$, the preceding construction gives three homogeneous polynomials $F_{12},F_{13},F_{23}\in\F_q[X,Y,Z]_5$ satisfying \eqref{Eqn: cross_vanishing}. We claim that every nonzero polynomial obtained in this way is irreducible over $\overline{\F}_q$. Indeed, suppose that such a polynomial $F_{\mu\nu}$ is reducible over $\overline{\F}_q$. Since $\deg F_{\mu\nu}=5$, it has an irreducible factor $D$ of degree at most two. By Corollary~\ref{Cor:veronese_no_annihilator}, at most five indices $i\in S$ satisfy $D(a_i)=0$. Since $F_{\mu\nu}(a_i)=0$ for every $i\in S$, the nonzero homogeneous polynomial $F_{\mu\nu}/D$ vanishes at all but at most five of the projected points. Since $\deg(F_{\mu\nu}/D)\le4$, multiplying by a linear form if necessary gives a quartic contradicting our assumption.

	Each nonzero polynomial $F_{\mu\nu}$ in \eqref{eq:cross} defines a quintic curve in the same plane $\PP(\F_q^k/W_{I'})$, regardless of the choice of $\beta$. Any two such curves contain all $|S|=k+6>25$ projected points $[a_i]$, $i\in S$. By B\'ezout's theorem, they must coincide.

	If at least one of the quintic forms is nonzero, let $\Gamma$ be the curve it defines. We claim that $\Gamma$ has at most two points of multiplicity at least three over $\overline{\F}_q$. Otherwise, let $p_1,p_2,p_3$ be three distinct points of $\Gamma$ of multiplicity at least three, and choose two further distinct points $p_4,p_5$ on $\Gamma$. Then there exists a conic $\Gamma'$ passing through these five points. Since $\Gamma$ is geometrically integral of degree five, $\Gamma$ and $\Gamma'$ have no common irreducible component. On the other hand, the sum of their intersection multiplicities satisfies
	\[
	\sum_{j=1}^5 I_{p_j}(\Gamma,\Gamma')\ge3+3+3+1+1=11>10=\deg\Gamma\cdot\deg\Gamma',
	\]
	contradicting B\'ezout's theorem.

	By \eqref{Eqn: cross_vanishing}, each label $\beta$ giving rise to a nonzero quintic contributes a distinct point $[a_\beta]$ of multiplicity at least three on $\Gamma$. Thus, in all cases, $F_{12}=F_{13}=F_{23}=0$ for all but at most two labels $\beta\in S$.

	Since $|S|=k+6\ge90$, we may choose two distinct labels $\beta,\gamma\in S$ for which the hypotheses of Lemma~\ref{Lem: exchange_cone} are satisfied. Applying Lemma~\ref{Lem: two_exchanged_cones}, we obtain a nonzero homogeneous cubic polynomial over $\F_q$ vanishing at every $a_i$, $i\in S$. Multiplying this polynomial by a nonzero linear form gives a nonzero quartic form vanishing at all the projected points, which contradicts our assumption. This completes the proof.
\end{proof}

Combining Propositions~\ref{Prop:quartic-equation_annihilator} and \ref{Prop: quartic_equation_no_annihilator}, we obtain the following proposition.

\begin{proposition}\label{prop:quartic_sample}
	For every subset $S\subseteq B'$ of cardinality $k+6$, there exists a nonzero homogeneous polynomial $Q_S\in\F_q[X,Y,Z]_4$ satisfying
	\[
	\bigl|\{i\in S:Q_S(a_i)\ne0\}\bigr|\le21.
	\]
\end{proposition}

Here $Q_S$ may depend on $S$. Theorem~\ref{thm: plain_quartic}(1) requires a single quartic with at most $21$ exceptions in all of $B'$.

\subsection{From partial quartics to a global quartic}\label{sec:global_quartic}
Proposition~\ref{prop:quartic_sample} provides a quartic equation for every subset of the projected arc of cardinality $k+6$, although the equation may depend on the chosen subset. In this subsection, we show that these partial quartics can be replaced by a single quartic containing all but at most $21$ points of the entire projected arc. The key idea is to consider the geometrically irreducible components of all the chosen partial quartics and identify those containing sufficiently many points of the projected arc, which we call \emph{large components}. We first show that the union of all large components contains all but at most $50$ points of the projected arc (Corollary~\ref{Cor: outside_D}). Next, applying Proposition~\ref{prop:quartic_sample} to a suitable subset $S$ yields a single quartic containing all large components and hence all but at most $21$ points of the projected arc.

We retain the notation and assumptions of the preceding subsections. In particular, $84\le k\le q/2-1$. For each subset $S\subseteq B'$ of cardinality $k+6$, Proposition~\ref{prop:quartic_sample} guarantees the existence of a nonzero homogeneous polynomial $Q_S\in\F_q[X,Y,Z]_4$ such that $\bigl|\{i\in S:Q_S(a_i)\ne0\}\bigr|\le21.$
We fix one such polynomial $Q_S$ for each $S$. Throughout this subsection, we regard the zero locus of each $Q_S$ as a plane quartic over $\overline{\F}_q$.

We first identify the irreducible components that can occur in these chosen sample quartics. Call a geometrically irreducible component $D$ of one of the quartics $\{Q_S=0\}$ a \emph{large component} if $\bigl|\{i\in B':[a_i]\in D\}\bigr|\ge4\deg D+22.$
Let $\mathscr D$ denote the collection of all distinct large components arising from these chosen quartics, as $S$ ranges over the subsets of $B'$ of cardinality $k+6$. For each $D\in\mathscr D$, choose a subset $S_D\subseteq\{i\in B':[a_i]\in D\}$
of cardinality $4\deg D+22$. We establish several basic properties of the collection $\mathscr D$ that will be used in the sequel.

\begin{lemma}
	For each subset $S\subseteq B'$ with $|S|=k+6$, the plane curve $\{Q_S=0\}$ has a large component. In particular, $\mathscr D$ is not empty.
\end{lemma}
\begin{proof}
	Indeed, for each such $S$, the quartic $\{Q_{S}=0\}$ contains at least $(k+6)-21\ge69$ of the points $[a_i]$, $i\in S$. Suppose that none of its geometrically irreducible components is large. By the definition of a large component and the arc property, the following bounds hold for the entire projected arc $\{[a_i]:i\in B'\}$.
	\begin{itemize}
		\item Each conic component contains at most $29$ points.
		\item Each cubic component contains at most $33$ points.
		\item Each quartic component contains at most $37$ points.
		\item Each line component contains at most two points.
	\end{itemize}
	Thus the quartic contains at most $58$ points of the projected arc, contradicting the lower bound of $69$.
\end{proof}

\begin{lemma}\label{Lem: S_contain_S_D}
	If $S\subseteq B'$ has cardinality $k+6$ and contains $S_D$, then the corresponding quartic $\{Q_S=0\}$ must contain $D$ as an irreducible component.
\end{lemma}
\begin{proof}
	Indeed, since $Q_S$ vanishes at $a_i$ for all but at most $21$ indices of $S$, at least $4\deg D+1$ distinct points of $D$ indexed by $S_D$ lie on $\{Q_S=0\}$. If $D$ were not a component of $\{Q_S=0\}$, B\'ezout's theorem would give at most $4\deg D$ intersection points, a contradiction.
\end{proof}

Since the points $[a_i]$, $i\in B'$, form a plane arc, every line contains at most two of them. Thus every $D\in\mathscr D$ has degree at least two. On the other hand, each $D$ has degree at most four by definition. The next lemma concerns the total degree of all large components.

\begin{lemma}
	The total degree of the large components is at most four, i.e., $\sum_{D\in\mathscr D}\deg D\le4$.
\end{lemma}
\begin{proof}
	Suppose otherwise. First suppose that there are two distinct large components $D_1,D_2$ with $\deg D_1+\deg D_2>4$. We have $|S_{D_1}\cup S_{D_2}|\le(4\deg D_1+22)+(4\deg D_2+22)\le76<k+6.$
	We can therefore choose a subset $S\subseteq B'$ of cardinality $k+6$ containing both $S_{D_1}$ and $S_{D_2}$. By Lemma~\ref{Lem: S_contain_S_D}, $Q_S$ must contain both $D_1$ and $D_2$, which is impossible for a quartic.

	So every pair of distinct large components has total degree at most four. Then all large components have degree two. Since their total degree is assumed to exceed four, there must be at least three of them. Choosing three such components, we have $|S_{D_1}\cup S_{D_2}\cup S_{D_3}|\le3(4\cdot2+22)=90\le k+6.$
	Extending this union to a set $S$ of size $k+6$ and applying Lemma~\ref{Lem: S_contain_S_D} again gives a contradiction. This proves the claim.
\end{proof}

Since every large component has degree at least two, there are at most two such components. Putting
$
S_{\mathrm{large}}:=\bigcup_{D\in\mathscr D}S_D,
$
we have
\begin{equation}\label{Eqn: 07}
	|S_{\mathrm{large}}|\le\sum_{D\in\mathscr D}(4\deg D+22)\le60.
\end{equation}
We denote the union of all large components by
$
\mathcal D=\bigcup_{D\in\mathscr D}D\subseteq\PP^2_{\overline{\F}_q}.
$

\begin{lemma}\label{Lem: 29_pts_outside_D}
	For each $S\subseteq B'$ with $|S|=k+6$, if $S\supset S_{\mathrm{large}}$, then $\{Q_S=0\}$ contains at most $29$ points of the projected arc outside $\mathcal D$.
\end{lemma}
\begin{proof}
	By Lemma~\ref{Lem: S_contain_S_D}, such a quartic contains every component in $\mathscr D$. The factor that remains after removing these components has degree at most
	$
	4-\sum_{D\in\mathscr D}\deg D\le2.
	$

	If the remaining factor is constant or all its components lie in $\mathcal D$, it contributes no points outside $\mathcal D$. If it has an irreducible conic component not contained in $\mathcal D$, that conic contains at most $29$ points of the projected arc, since it is not large. If the remaining factor is a product of linear forms, its zero locus contains at most four points of the plane arc. The claim follows.
\end{proof}

\begin{corollary}\label{Cor: outside_D}
	At most $50$ points of the projected arc lie outside $\mathcal D$. If there are two large components, at most $21$ points lie outside $\mathcal D$.
\end{corollary}
\begin{proof}
	If there is only one large component, then $|S_{\mathrm{large}}|\le4\cdot4+22=38$. If $51$ points of the projected arc lay outside $\mathcal D$, we could choose a set $S\subseteq B'$ of size $k+6$ containing $S_{\mathrm{large}}$ and the labels of these $51$ points, since $38+51=89<k+6$. By Lemma~\ref{Lem: 29_pts_outside_D}, the quartic $\{Q_S=0\}$ would miss at least $51-29=22$ of them, contradicting Proposition~\ref{prop:quartic_sample}.

	If there are two large components, both are conics. By Lemma~\ref{Lem: S_contain_S_D}, every quartic $\{Q_S=0\}$ with $S_{\mathrm{large}}\subseteq S$ contains both conics. Since their degrees sum to four, the quartic has no points outside $\mathcal D$. If $22$ points of the projected arc lay outside $\mathcal D$, we could include their labels together with $S_{\mathrm{large}}$ in a set $S$ of size $k+6$, since $60+22=82<k+6$. Again this contradicts Proposition~\ref{prop:quartic_sample}.
\end{proof}

\begin{proof}[Proof of Theorem~\ref{thm: plain_quartic}(1)]
	Let $U=\{i\in B':[a_i]\notin\mathcal D\}$. By \eqref{Eqn: 07} and Corollary~\ref{Cor: outside_D}, the set $S_{\mathrm{large}}\cup U$ has size at most $38+50=88$ if there is one large component and at most $60+21=81$ if there are two. Since $k+6\ge90$, we may extend this union to a set $S\subseteq B'$ of size $k+6$. Take $Q=Q_S$ to be the quartic supplied by Proposition~\ref{prop:quartic_sample}. By Lemma~\ref{Lem: S_contain_S_D}, $Q$ vanishes at every point $[a_i]$ lying on $\mathcal D$. All remaining points of the projected arc are indexed by elements of $S$, and at most $21$ of them fail to lie on $\{Q=0\}$. This proves the first assertion.
\end{proof}

\section{Excluding geometrically integral plane quartics}\label{sec:quartic}

In this section, we prove the second assertion of Theorem~\ref{thm: plain_quartic}. We retain the notation and assumptions of the preceding section. In particular, we assume that $84\le k\le q/2-1$ and $q=2^m$ with $m\ge15$.

We argue by contradiction under the following assumption.
\begin{equation}\tag{$\ast$}\label{ass:integral-quartic}
	\text{\emph{The plane quartic obtained in Theorem~\ref{thm: plain_quartic}(1) is geometrically integral.}}
\end{equation}
Write $\Gamma$ for this quartic and $F_\Gamma\in\F_q[X,Y,Z]_4$ for its defining polynomial. Thus
$
\bigl|\{i\in B':F_\Gamma(a_i)\ne0\}\bigr|\le21.
$
Since the arithmetic genus of $\Gamma$ is three, it has at most three geometric singular points \cite[\S3.6, Proposition]{Reid}. Consequently,
\begin{equation}\label{Eqn: smooth_points_quartic}
	\bigl|\{i\in B':[a_i]\in\Gamma_{\mathrm{sm}}\}\bigr|\ge |B'|-24,
\end{equation}
where $\Gamma_{\mathrm{sm}}$ denotes the smooth locus of $\Gamma$.

\subsection{Relation matrices associated with a geometrically integral quartic}
As in Section~\ref{sec:plane}, fix a subset $I'\subset \{1, \dots, q+1\}$ of size $k-3$ and write $B'$ for its complement. For any subset $S\subseteq B'$ of cardinality $k+6$, let $T_S$ be the six-dimensional MDS code constructed in Section~\ref{Sect: Schur_bound_relation}, and let $\mathsf A(X,Y,Z)$ be the corresponding $8\times6$ matrix of linear forms in \eqref{Eqn: A(XYZ)}. As before, we denote by $r_{\mathsf A}$ the generic rank of $\mathsf A$, by $\mathcal K$ its generic right kernel, and by $G_{\mathsf A}$ the greatest common divisor of its nonzero $r_{\mathsf A}\times r_{\mathsf A}$ minors. Recall also that $e$ denotes the degree of the primitive Pl\"ucker coordinates of the rational map $\varphi_{\mathsf A}$ defined in \eqref{Eqn: varphi_A}.

The existence of the geometrically integral quartic $\Gamma$ imposes strong restrictions on the structure of $\mathsf A$.

\begin{lemma}\label{Lem: must_admit_anni}
	Under assumption \eqref{ass:integral-quartic}, $\mathcal K$ admits a nonzero constant annihilator.
\end{lemma}
\begin{proof}
	Suppose otherwise. By \eqref{Eqn: T_S_quadratic_evaluation}, we have
	\[
	T_S=\left\{(\lambda_i f(a_i))_{i\in S}:f\in\F_q[X,Y,Z]_2\right\}
	\]
	for some $\lambda_i\in\F_q^\times$, $i\in S$. By \eqref{Eqn: smooth_points_quartic}, at least $|S|-24=k-18$ of the points $[a_i]$, $i\in S$, belong to $\Gamma_{\mathrm{sm}}$. Fix a label $\beta\in S$ such that $[a_\beta]\in\Gamma_{\mathrm{sm}}$, and apply the construction in Section~\ref{sec:exchange} to this choice of $\beta$.

	We first observe that the restriction of the evaluation map $\widetilde{\operatorname{ev}}_{S_\beta}$ in \eqref{Eqn: map_ev} to $H_\beta$ is injective. Otherwise Lemma~\ref{Lem: ev_not_inj} would give a nonzero cubic form vanishing at every $a_i$, $i\in S_\beta$. This cubic and $\Gamma$ share at least $|S_\beta|-21=k-16>12$ points. Since $\Gamma$ is geometrically integral, B\'ezout's theorem would force $F_\Gamma$ to divide the nonzero cubic form, which is impossible.

	Consequently, the construction in Section~\ref{sec:exchange} gives three homogeneous quintic forms $F_{12},F_{13},F_{23}$ satisfying \eqref{Eqn: cross_vanishing}. In particular,
	$
	F_{\mu\nu}(a_i)=0$ for every $i\in S$, and $
	\ord_{[a_\beta]}F_{\mu\nu}\ge3.
	$
	Suppose one of these forms is nonzero. It vanishes on at least $|S|-21=k-15>20$ distinct points of $\Gamma$, so B\'ezout's theorem implies that it is divisible by $F_\Gamma$. Thus we may write
	$
	F_{\mu\nu}=F_\Gamma L_{\mu\nu}
	$
	for some nonzero homogeneous linear form $L_{\mu\nu}$. Since $[a_\beta]$ is a smooth point of $\Gamma$, we have
	$
	\ord_{[a_\beta]}F_{\mu\nu}
	=\ord_{[a_\beta]}F_\Gamma+\ord_{[a_\beta]}L_{\mu\nu}
	\le2,
	$
	a contradiction. Thus for every choice of $\beta\in S$ such that $[a_\beta]\in\Gamma_{\mathrm{sm}}$, the three corresponding quintic forms satisfy $F_{12}=F_{13}=F_{23}=0.$

	Since there are at least $k-18>2$ such labels, we may choose two distinct labels $\beta,\gamma\in S$ satisfying the hypotheses of Lemma~\ref{Lem: two_exchanged_cones}. Applying this lemma, we obtain a nonzero homogeneous cubic form vanishing at every $a_i$, $i\in S$. Again, this contradicts B\'ezout's theorem, since at least $k-15>12$ of the corresponding points lie on the geometrically integral quartic $\Gamma$. This proves that $\mathcal K$ admits a nonzero constant annihilator.
\end{proof}

\begin{lemma}\label{Lem: relation_matrix_integral_quartic}
	For every subset $S\subseteq B'$ of cardinality $k+6$, the corresponding relation matrix $\mathsf A(X,Y,Z)$ satisfies $r_{\mathsf A}=6$. Moreover, $G_{\mathsf A}$ coincides with $F_\Gamma$ up to multiplication by a nonzero constant.
\end{lemma}

\begin{proof}
	By Lemma~\ref{Lem: must_admit_anni}, $\mathcal K$ has a nonzero constant annihilator. The argument in Section~\ref{sec:dichotomy} therefore shows that at most five indices $i\in S$ satisfy $\rk \mathsf A(a_i)=r_{\mathsf A}$. On the other hand, at most $21$ of the points $[a_i]$ with $i\in S$ lie outside $\Gamma$. Consequently,
	\[
	\bigl|\{i\in S:[a_i]\in\Gamma,\ \rk \mathsf A(a_i)<r_{\mathsf A}\}\bigr|\ge |S|-21-5=k-20.
	\]
	In particular, every $r_{\mathsf A}\times r_{\mathsf A}$ minor of $\mathsf A$ vanishes at these points of $\Gamma$. Since $k-20>4r_{\mathsf A}$, B\'ezout's theorem implies that every nonzero $r_{\mathsf A}\times r_{\mathsf A}$ minor of $\mathsf A$ is divisible by $F_\Gamma$. Hence $F_\Gamma\mid G_{\mathsf A}$. Combining this with Lemma~\ref{Lem: degree_maximal_minors}, we obtain
	\[
	4\le\deg G_{\mathsf A}\le\deg G_{\mathsf A}+e\le2r_{\mathsf A}-8\le4.
	\]
	Therefore, $r_{\mathsf A}=6$, $\deg G_{\mathsf A}=4$ and $e=0$.
	This completes the proof.
\end{proof}

In particular, under the assumption that $\Gamma$ is geometrically integral, every six-dimensional shortening $T_S$ gives rise to a relation matrix of full generic column rank, whose nonzero maximal minors are all divisible by $F_\Gamma$. We shall use these properties in the following subsection to bound the growth of the dual code under multiplication by homogeneous forms.

\subsection{Dimension growth via multiplication by forms}\label{sec: dim_growth}
We continue to work under assumption \eqref{ass:integral-quartic}. Put $t:=q/2-k+2$, so that $|B'|=q-k+4=k+2t$ and $T$ is an $[k+2t,2t,k+1]_q$ MDS code. Throughout this subsection, we extend scalars to $\overline{\F}_q$.

Consider a partition
\begin{equation}\label{Eqn: partition_B'}
	B'=B'_{\Gamma,0}\bigsqcup B'_{\Gamma,1}\bigsqcup B'_{\Gamma,\mathrm{exc}},
\end{equation}
where
\begin{enumerate}
	\item $B'_{\Gamma,0}\bigsqcup B'_{\Gamma,1}
	=\{i\in B':[a_i]\in\Gamma\}$,
	\item $B'_{\Gamma,\mathrm{exc}}
	=\{i\in B':[a_i]\notin\Gamma\}$, with
	$|B'_{\Gamma,\mathrm{exc}}|\le21$, and
	\item $r_\Gamma:=2t-|B'_{\Gamma,0}|\ge6$.
\end{enumerate}
Define
$$
\widetilde T_\Gamma:=\{v\in T\otimes_{\F_q}\overline{\F}_q:v_i=0\text{ for every }i\in B'_{\Gamma,0}\}\subseteq\overline{\F}_q^{B'}.
$$
This is the shortening of the extended code to $B'\setminus B'_{\Gamma,0}$ with the deleted coordinates restored as zeros. Thus $\dim_{\overline{\F}_q}\widetilde T_\Gamma=r_\Gamma$, and every nonzero vector in $\widetilde T_\Gamma$ has weight at least $k+1$. Moreover, the restriction map
$
\widetilde T_{\Gamma}\longrightarrow\overline{\F}_q^{B'_{\Gamma,1}}
$
is injective, since any vector in its kernel is supported on $B'_{\Gamma,\mathrm{exc}}$, which has size at most $21<k+1$.

For every $n\ge0$, let
$
\mathcal V_n:=\left\{\bigl(H(a_i)\bigr)_{i\in B'_{\Gamma,1}}:H\in\overline{\F}_q[X,Y,Z]_n\right\}\subseteq\overline{\F}_q^{B'_{\Gamma,1}},
$
and define $E_n:=\mathcal V_n\star\left(\widetilde T_\Gamma|_{B'_{\Gamma,1}}\right).$

Since $|B'_{\Gamma,1}|=k+r_\Gamma-|B'_{\Gamma,\mathrm{exc}}|\ge r_\Gamma$, we may choose distinct labels $i_1,\ldots,i_{r_\Gamma}\in B'_{\Gamma,1}$. By the MDS property of the shortened code, restriction to these positions is an isomorphism from $\widetilde T_\Gamma$ to $\overline{\F}_q^{r_\Gamma}$. Choose the corresponding systematic basis $\mathbf v_1,\ldots,\mathbf v_{r_\Gamma}$ (defined over $\F_q$ by uniqueness) of $\widetilde T_\Gamma$, with each $\mathbf v_h=(v_{h,i})_{i\in B'}$, so that
\begin{equation}\label{Eqn: choice_v}
	v_{h,i_\ell}=\delta_{h\ell}\qquad(1\le h,\ell\le r_\Gamma).
\end{equation}

\begin{lemma}\label{Lem: growth-first-six}
	Define the subspace
	$
	E_n^{(6)}:=\mathcal V_n\star\spn_{\overline{\F}_q}\{\mathbf v_1|_{B'_{\Gamma,1}},\ldots,\mathbf v_6|_{B'_{\Gamma,1}}\}\subseteq E_n.
	$
	Then $\dim_{\overline{\F}_q}E_n^{(6)}\le6+4n$.
\end{lemma}
\begin{proof}
	Consider the subset
	\[
	S_6:=\{i_1,\ldots,i_6\}\cup\left(B'\setminus(B'_{\Gamma,0}\cup\{i_1,\ldots,i_{r_\Gamma}\})\right).
	\]
	Since $|B'|=q-k+4$ and $|B'_{\Gamma,0}|=2t-r_\Gamma$, we have
	$
	|S_6|=6+|B'|-|B'_{\Gamma,0}|-r_\Gamma=k+6.
	$
	Moreover,
	$
	B'\setminus S_6=B'_{\Gamma,0}\bigsqcup\{i_7,\ldots,i_{r_\Gamma}\}
	$
	has cardinality $2t-6$. Since $T$ is an MDS code of dimension $2t$, its shortening to $S_6$ is an $[k+6,6,k+1]_q$ code. We denote this shortened code by $T_{S_6}$. The restrictions of $\mathbf v_1,\ldots,\mathbf v_6$ to $S_6$ form a basis of this code. By \eqref{Eqn: choice_v}, the restrictions of
	$\mathbf v_1,\ldots,\mathbf v_6$ to
	$\{i_1,\ldots,i_6\}$ form the standard basis of
	$\overline{\F}_q^6$. Hence $\dim_{\overline{\F}_q}E_0^{(6)}=6.$
	Moreover, these six codewords vanish on
	$B'_{\Gamma,1}\setminus S_6
	=\{i_7,\ldots,i_{r_\Gamma}\}.
	$

	We next bound the dimension of $E_1^{(6)}$. Applying the construction in Section~\ref{Sect: Schur_bound_relation} with $S=S_6$, we obtain from \eqref{Eqn: six_row_product_bound} that
	$
	\dim_{\F_q}\big((U_{B'}|_{S_6})\star T_{S_6}\big)\le10.
	$
	Since $\mathbf v_1|_{S_6},\ldots,\mathbf v_6|_{S_6}$ form a basis of $T_{S_6}$, the Schur product $(U_{B'}|_{S_6})\star T_{S_6}$ is spanned by the eighteen vectors
	\[
	(\mathbf X_{B'}|_{S_6})\star(\mathbf v_h|_{S_6}),\qquad (\mathbf Y_{B'}|_{S_6})\star(\mathbf v_h|_{S_6}),\qquad (\mathbf Z_{B'}|_{S_6})\star(\mathbf v_h|_{S_6}),\qquad 1\le h\le6.
	\]
	Restricting these vectors to $S_6\cap B'_{\Gamma,1}$ and extending by zero to $B'_{\Gamma,1}$ gives precisely the eighteen generators of $E_1^{(6)}$. Hence $\dim_{\overline{\F}_q}E_1^{(6)}\le10.$

	We next show that, for every $n\ge1$,
	\begin{equation}\label{Eqn: successive_dimension_bound}
		\dim E_{n+1}^{(6)}-\dim E_n^{(6)}\le\dim E_n^{(6)}-\dim E_{n-1}^{(6)}.
	\end{equation}
	The construction in \eqref{Eqn: A(XYZ)} gives an $8\times6$ matrix $\mathsf A^{(6)}(X,Y,Z)$. By Lemmas~\ref{Lem: must_admit_anni} and \ref{Lem: relation_matrix_integral_quartic}, the generic rank of $\mathsf A^{(6)}$ is six and the greatest common divisor of its nonzero $6\times6$ minors is $F_\Gamma$, up to multiplication by a nonzero scalar. In particular, the common zero locus of these minors outside $\Gamma$ is finite.

	Following the notation in \eqref{Eqn: G_S}, put $z_i:=(v_{1,i},\ldots,v_{6,i})^{\mathsf T}$ for every $i\in B'_{\Gamma,1}$. Since $z_i=0$ for every $i\in B'_{\Gamma,1}\setminus S_6=\{i_7,\ldots,i_{r_\Gamma}\}$, it follows from \eqref{Eqn: matrix_relation} that $\mathsf A^{(6)}(a_i)z_i=0\;\text{for every }i\in B'_{\Gamma,1}.$
	Now choose a point $[a]\in\PP^2(\overline{\F}_q)\setminus\Gamma$ such that $\rk \mathsf A^{(6)}(a)=6$. Choose a basis $\xi,\eta,\zeta$ of $\overline{\F}_q[X,Y,Z]_1$ such that
	$
	\xi(a)=\eta(a)=0$, $\zeta(a)=1,
	$
	with the additional requirement that $\xi(a_i)\ne0$ for every $i\in B'_{\Gamma,1}$. Such a choice is possible because we work over $\overline{\F}_q$.

	Choose six rows of $\mathsf A^{(6)}$ forming a $6\times6$ submatrix $\mathsf A'$ such that $\mathsf A'(a)$ is invertible. Writing $\mathsf A'=\xi \mathsf A_\xi+\eta \mathsf A_\eta+\zeta \mathsf A_\zeta,$
	where $\mathsf A_\xi,\mathsf A_\eta,\mathsf A_\zeta\in\operatorname{Mat}_{6\times6}(\overline{\F}_q)$, we have $\mathsf A_\zeta=\mathsf A'(a)\in\operatorname{GL}_6(\overline{\F}_q)$. Since $\mathsf A'(a_i)z_i=0$ for every $i\in B'_{\Gamma,1}$, we obtain
	\[
	\zeta(a_i)z_i=-\mathsf A_\zeta^{-1}\mathsf A_\xi\,\xi(a_i)z_i-\mathsf A_\zeta^{-1}\mathsf A_\eta\,\eta(a_i)z_i.
	\]
	Identifying each linear form $\ell\in\overline{\F}_q[X,Y,Z]_1$ with its evaluation vector $(\ell(a_i))_{i\in B'_{\Gamma,1}}$, we obtain
	$
	\zeta\star E_0^{(6)}\subseteq\xi\star E_0^{(6)}+\eta\star E_0^{(6)}.
	$
	Multiplying by arbitrary homogeneous forms of degree $n$, we deduce that
	$
	\zeta\star E_n^{(6)}\subseteq\xi\star E_n^{(6)}+\eta\star E_n^{(6)}.
	$
	Since $\xi,\eta,\zeta$ form a basis of $\overline{\F}_q[X,Y,Z]_1$, it follows that
	\begin{equation}\label{eq:growth-recurrence}
		E_{n+1}^{(6)}=\xi\star E_n^{(6)}+\eta\star E_n^{(6)}\qquad(n\ge0).
	\end{equation}

	For $n\ge1$, \eqref{eq:growth-recurrence} gives a surjective linear map
	\[
	E_n^{(6)}/(\xi\star E_{n-1}^{(6)})\overset{\star \eta}{\longrightarrow} E_{n+1}^{(6)}/(\xi\star E_n^{(6)}),\qquad [c]\longmapsto[\eta\star c].
	\]
	Since $\xi(a_i)\ne0$ for every $i\in B'_{\Gamma,1}$, we have $\dim(\xi\star E_n^{(6)})=\dim E_n^{(6)}$ for every $n\ge0$. Consequently, $\dim E_{n+1}^{(6)}-\dim E_n^{(6)}\le\dim E_n^{(6)}-\dim E_{n-1}^{(6)}.$
	Together with $\dim E_0^{(6)}=6$ and $\dim E_1^{(6)}\le10$, this proves the lemma.
\end{proof}

\begin{corollary}\label{Cor: growth}
	For every $n\ge0$, we have
	$
	\dim_{\overline{\F}_q}E_n\le r_\Gamma+4n.$
\end{corollary}

\begin{proof}
	By Lemma~\ref{Lem: growth-first-six}, it remains to estimate the contribution of the additional basis vectors $\mathbf v_h$, $7\le h\le r_\Gamma$. Fix such an $h$ and consider the subset
	\[
	S_h:=\{i_1,\ldots,i_5,i_h\}\cup\left(B'\setminus(B'_{\Gamma,0}\cup\{i_1,\ldots,i_{r_\Gamma}\})\right).
	\]
	As in the proof of Lemma~\ref{Lem: growth-first-six}, we obtain an $8\times6$ matrix $\mathsf A^{(h)}(X,Y,Z)$ of generic rank six. The greatest common divisor of its nonzero $6\times6$ minors is $F_\Gamma$, up to multiplication by a nonzero scalar.

	Denote the entries of the last column of $\mathsf A^{(h)}$ by $\ell_1,\ldots,\ell_8\in\overline{\F}_q[X,Y,Z]_1$. Since the column of the generator matrix at $i_h$ is $(0,0,0,0,0,1)^{\mathsf T}$, it follows from \eqref{Eqn: matrix_relation} that
	$
	\mathsf A^{(h)}(a_{i_h})(0,0,0,0,0,1)^{\mathsf T}=0.
	$
	In particular, $\ell_r(a_{i_h})=0\;(1\le r\le8).$
	We claim that $\ell_1,\ldots,\ell_8$ span a two-dimensional subspace of $\overline{\F}_q[X,Y,Z]_1$. Since they all vanish at $[a_{i_h}]$, their span has dimension at most two. They cannot all vanish identically, since $\mathsf A^{(h)}$ has generic rank six. If they spanned a one-dimensional subspace, they would all be divisible by a common nonzero linear form $\ell$. Consequently, every nonzero $6\times6$ minor of $\mathsf A^{(h)}$ would be divisible by $\ell$, contradicting the geometric irreducibility of $F_\Gamma$. This proves the claim.

	Choose two linearly independent forms $\ell_{h,1},\ell_{h,2}$ among $\ell_1,\ldots,\ell_8$, and write the corresponding two rows of $\mathsf A^{(h)}$ as
	$
	(L_{s,1},\ldots,L_{s,5},\ell_{h,s}),
	$ $s=1,2$. By the construction of $\mathsf A^{(h)}$, we have
	\[
	\ell_{h,s}(a_i)v_{h,i}=-\sum_{u=1}^5L_{s,u}(a_i)v_{u,i}\qquad(i\in S_h,\ s=1,2).
	\]
	As in the proof of Lemma~\ref{Lem: growth-first-six}, these relations give
	\[
	\ell_{h,s}\star(\mathbf v_h|_{B'_{\Gamma,1}})=-\sum_{u=1}^5L_{s,u}\star(\mathbf v_u|_{B'_{\Gamma,1}})\in E_1^{(6)}\qquad(s=1,2),
	\]
	where the inclusion follows from the definition of $E_1^{(6)}$.

	Let $I_h:=(\ell_{h,1},\ell_{h,2})\subseteq\overline{\F}_q[X,Y,Z]$. Then $\dim_{\overline{\F}_q}\left(\overline{\F}_q[X,Y,Z]/I_h\right)_n=1$. For $n\ge1$, multiplying the preceding relations by arbitrary homogeneous forms of degree $n-1$, we obtain
	$
	H\star(\mathbf v_h|_{B'_{\Gamma,1}})\in E_n^{(6)}
	$
	for every $H\in(I_h)_n$. For $n=0$ this is immediate, since $(I_h)_0=0$. It follows that the image of $\mathcal V_n\star(\mathbf v_h|_{B'_{\Gamma,1}})$ in $E_n/E_n^{(6)}$ has dimension at most one. Summing over $h=7,\ldots,r_\Gamma$ and applying Lemma~\ref{Lem: growth-first-six}, we conclude that
	\[
	\dim E_n\le\dim E_n^{(6)}+(r_\Gamma-6)\le6+4n+(r_\Gamma-6)=r_\Gamma+4n,
	\]
	as desired.
\end{proof}

\subsection{Excluding geometrically integral quartics for \texorpdfstring{$t\ge5$}{t >= 5}}\label{sec:quartic_large_t}
As before, let $t=q/2-k+2$ (Section~\ref{sec: dim_growth}). To rule out \eqref{ass:integral-quartic} when $t\ge5$, we shall obtain a lower bound for $\dim E_2$ using the explicit description of $T$ in \eqref{eq:checkspace} and B\'ezout's theorem. For a suitable choice of the partition in \eqref{Eqn: partition_B'}, this lower bound exceeds the upper bound established in Corollary~\ref{Cor: growth}.

Put $a:=\lfloor(t-5)/2\rfloor$, so that $t-2a\in\{5,6\}$. Since $0\le a\le t-5$ and at least $|B'|-21=k+2t-21$ of the projected points lie on $\Gamma$, we may choose a partition as in \eqref{Eqn: partition_B'} with $|B'_{\Gamma,0}|=a$. In particular, $r_\Gamma=2t-a\ge6$. Applying Corollary~\ref{Cor: growth} with $n=2$, we obtain
\begin{equation}\label{Eqn: E2_upper_bound}
	\dim_{\overline{\F}_q}E_2\le r_\Gamma+8=2t-a+8.
\end{equation}
We now seek a lower bound for $\dim_{\overline{\F}_q}E_2$.

Since $\Gamma$ has at most three geometric singular points and $|B'_{\Gamma,1}|>3$, we may choose $i_0\in B'_{\Gamma,1}$ such that $[a_{i_0}]\in\Gamma_{\mathrm{sm}}$. After a change of coordinates over $\F_q$, we may assume that $a_{i_0}=(0,0,1)^{\mathsf T}$. In particular, $p_{i_0i}=a_{i_0}\times a_i=(Y_i,X_i,0)^{\mathsf T}$ for every $i\ne i_0$. We use $(p_2,p_1)$ as coordinates on $H_{i_0}=\{p_3=0\}$. It follows from \eqref{Eqn: eta_i} and \eqref{eq:checkspace} that, for every $f\in\overline{\F}_q[X,Y]_{t-1}$, the codeword $\boldsymbol\eta_{i_0}(f)\in T\otimes_{\F_q}\overline{\F}_q$ is given by
\[
\bigl(\boldsymbol\eta_{i_0}(f)\bigr)_i=\begin{cases}
	0,&i=i_0,\\
	\Phi_{i_0}(p_{i_0i})f(X_i,Y_i),&i\ne i_0,
\end{cases}
\]
where $\Phi_{i_0}(p_{i_0i})\ne0$ for every $i\ne i_0$ by \eqref{eq:phi-eval}. To obtain codewords in $\widetilde T_\Gamma$, we take
\[
f(X,Y)=g(X,Y)\prod_{j\in B'_{\Gamma,0}}(Y_jX-X_jY),\qquad g\in\overline{\F}_q[X,Y]_{t-1-a}.
\]
Since no three points of the projected arc are collinear, the product of the linear factors is nonzero at $(X_i,Y_i)$ for every $i\in B'_{\Gamma,1}\setminus\{i_0\}$. Thus, for every $Q\in\overline{\F}_q[X,Y,Z]_2$ and $i\in B'_{\Gamma,1}\setminus\{i_0\}$, we have
\[
\bigl(Q\star\boldsymbol\eta_{i_0}(f)\bigr)_i=\omega_i Q(X_i,Y_i,Z_i)g(X_i,Y_i),
\]
where
$
\omega_i:=\Phi_{i_0}(p_{i_0i})\prod_{j\in B'_{\Gamma,0}}(Y_jX_i-X_jY_i)\ne0.
$

Let $\mathcal P_{t,a}$ denote the subspace of $\overline{\F}_q[X,Y,Z]_{t+1-a}$ consisting of polynomials of the form
\begin{equation}\label{eq:aux}
	H(X,Y,Z)=H_0(X,Y)+ZH_1(X,Y)+Z^2H_2(X,Y),\qquad H_j\in\overline{\F}_q[X,Y]_{t+1-a-j}.
\end{equation}
Counting monomials gives
$
\dim_{\overline{\F}_q}\mathcal P_{t,a}=3(t-a)+3.
$
\begin{lemma}
	The evaluation map
	\[
	\operatorname{ev}\colon\mathcal P_{t,a}\longrightarrow\overline{\F}_q^{B'_{\Gamma,1}},\qquad H\longmapsto\bigl(H(a_i)\bigr)_{i\in B'_{\Gamma,1}}
	\]
	is injective.
\end{lemma}
\begin{proof}
	Suppose that there exists a nonzero $H\in\ker(\operatorname{ev})$. Since $[0:0:1]$ is a smooth point of $\Gamma$, we have $\deg_ZF_\Gamma=3>\deg_ZH$. Thus $F_\Gamma\nmid H$. Moreover, by \eqref{eq:aux}, every monomial of $H(X,Y,1)$ has total degree at least $t-1-a$, so that $I_{[a_{i_0}]}(\Gamma,V(H))\ge t-1-a.$
	Since $H(a_i)=0$ for every $i\in B'_{\Gamma,1}$, B\'ezout's theorem gives
	\[
	4(t+1-a)\ge\sum_{i\in B'_{\Gamma,1}}I_{[a_i]}(\Gamma,V(H))\ge(t-1-a)+|B'_{\Gamma,1}|-1.
	\]
	Consequently,
	$
	|B'_{\Gamma,1}|\le3(t-a)+6.
	$
	On the other hand, since $|B'|=k+2t$, $|B'_{\Gamma,\mathrm{exc}}|\le21$, $k\ge 84$ and $t-2a\in \{5,6\}$, we have
	$
	|B'_{\Gamma,1}|>3(t-a)+6.
	$
	This contradiction proves the lemma.
\end{proof}

We now relate the image of the evaluation map to $E_2$. Put $\omega_{i_0}=1$ and write $\omega=(\omega_i)_{i\in B'_{\Gamma,1}}$. Since $g(X_{i_0},Y_{i_0})=g(0,0)=0$, the preceding calculation gives
\[
\omega\star\operatorname{ev}(Qg)=Q\star\bigl(\boldsymbol\eta_{i_0}(f)|_{B'_{\Gamma,1}}\bigr)\in E_2
\]
for every $Q\in\overline{\F}_q[X,Y,Z]_2$ and $g\in\overline{\F}_q[X,Y]_{t-1-a}$. Since the products $Qg$ span $\mathcal P_{t,a}$, we obtain
\begin{equation}\label{Eqn: ev_H_E2}
	\omega\star\operatorname{ev}(\mathcal P_{t,a})\subseteq E_2.
\end{equation}
Since the evaluation map is injective and every coordinate of $\omega$ is nonzero, we have
\[
\dim_{\overline{\F}_q}\bigl(\omega\star\operatorname{ev}(\mathcal P_{t,a})\bigr)=\dim_{\overline{\F}_q}\mathcal P_{t,a}=3(t-a)+3.
\]
Furthermore, every element of $\omega\star\operatorname{ev}(\mathcal P_{t,a})$ vanishes at $i_0$. Since the shortening of $T$ to $B'\setminus B'_{\Gamma,0}$ is MDS, there exists $v\in\widetilde T_\Gamma$ with $v_{i_0}\ne0$. Hence $Z^2\star(v|_{B'_{\Gamma,1}})$ is an element of $E_2$ that does not vanish at $i_0$. Together with \eqref{Eqn: ev_H_E2}, this gives
\[
\dim_{\overline{\F}_q}E_2\ge\dim_{\overline{\F}_q}\bigl(\omega\star\operatorname{ev}(\mathcal P_{t,a})\bigr)+1=3(t-a)+4.
\]
Combining this with \eqref{Eqn: E2_upper_bound}, we obtain
\[
3(t-a)+4\le\dim_{\overline{\F}_q}E_2\le2t-a+8,
\]
which implies $t-2a\le4$, contradicting our choice of $a$. We have proved the following proposition.
\begin{proposition}\label{Prop: t_ge_5_impossible}
	If $t\ge 5$, then \eqref{ass:integral-quartic} cannot hold.
\end{proposition}

\subsection{Excluding geometrically integral quartics for \texorpdfstring{$t=3,4$}{t = 3,4}}\label{sec:quartic_t=34}
By Proposition~\ref{Prop: t_ge_5_impossible}, it remains to derive a contradiction to \eqref{ass:integral-quartic} when $t=3$ or $t=4$. To this end, we lift the dimension-growth bound of Corollary~\ref{Cor: growth} to the homogeneous coordinate ring of $\Gamma$. Throughout this subsection, we work over $\overline{\F}_q$.

Take $B'_{\Gamma,0}=\varnothing$ in \eqref{Eqn: partition_B'}, so that $r_\Gamma=2t$. Choose distinct positions $i_1,\ldots,i_{2t}\in B'_{\Gamma,1}$ and a basis $\mathbf v_1,\ldots,\mathbf v_{2t}$ of $T\otimes_{\F_q}\overline{\F}_q$ satisfying \eqref{Eqn: choice_v}. Recall that, for a coherent sheaf $\mathscr F$ on an integral curve $\Gamma$, its rank is the dimension of its generic stalk $\mathscr F_{\eta_\Gamma}$ over the function field $K(\Gamma)$.

\begin{proposition}\label{Prop: degree_dual_sheaf}
	There exist homogeneous forms $b_1,\ldots,b_{2t}\in \overline{\F}_q[X,Y,Z]_d$ of common degree $d\le7$ and a set $\Omega\subseteq B'_{\Gamma,1}$ of size at least $53$ satisfying the following conditions.
	\begin{enumerate}
		\item For every $i\in\Omega$, we have $[a_i]\in\Gamma_{\mathrm{sm}}$ and $(b_1(a_i),\ldots,b_{2t}(a_i))=\lambda_i(v_{1,i},\ldots,v_{2t,i})$
		for some $\lambda_i\in\overline{\F}_q^\times$.
		\item The forms $b_1,\ldots,b_{2t}$ define linearly independent global sections of $\OO_\Gamma(d)$.
		\item The rank-one torsion-free sheaf
		\[
		\mathscr L_\Gamma:=\operatorname{im}\left(\OO_\Gamma^{\oplus 2t}\xrightarrow{(b_1,\ldots,b_{2t})}\OO_\Gamma(d)\right)
		\]
		satisfies $\deg\mathscr L_\Gamma\le2t+2$.
	\end{enumerate}
\end{proposition}

\begin{proof}
	Consider the relation matrix $\mathsf A^{(6)}$ constructed in the proof of Lemma~\ref{Lem: growth-first-six}. By Lemma~\ref{Lem: relation_matrix_integral_quartic}, the greatest common divisor of its nonzero maximal minors is $F_\Gamma$ up to a nonzero scalar. Over the discrete valuation ring $\OO_{\PP^2,\eta_\Gamma}$, the ideal of maximal minors therefore has valuation one. In the Smith normal form exactly one invariant factor has valuation one and the other five are units. Hence $\mathsf A^{(6)}|_\Gamma$ has generic rank five. We use the elementary fact that the kernel of a rank-five $5\times6$ matrix is spanned by its vector of signed complementary minors. Choose five rows of $\mathsf A^{(6)}$ that are generically independent on $\Gamma$, and let $c=(c_1,\ldots,c_6)^{\mathsf T}$ be the vector of their signed complementary minors, each of degree five. Fix one such minor $\Delta$ not divisible by $F_\Gamma$. For every $i\in S_6\cap B'_{\Gamma,1}$ with $\Delta(a_i)\ne0$, the vectors $c(a_i)$ and $z_i$ span the same kernel line, so $c(a_i)=\mu_i z_i$ for some $\mu_i\in\overline{\F}_q^\times$.

	For each $7\le h\le 2t$, the construction in the proof of Corollary~\ref{Cor: growth} gives two linearly independent linear forms $\ell_{h,1},\ell_{h,2}$ and linear forms $L_{h,s,u}\in\overline{\F}_q[X,Y,Z]_1$ such that
	\begin{equation}\label{Eqn: 08}
		\ell_{h,s}(a_i)v_{h,i}=-\sum_{u=1}^5 L_{h,s,u}(a_i)v_{u,i}\qquad(i\in B'_{\Gamma,1},\ s=1,2).
	\end{equation}
	The relations initially hold on the set $S_h$ used in the proof of Corollary~\ref{Cor: growth}. They also hold on $B'_{\Gamma,1}\setminus S_h$, because at each of these systematic positions the coordinates $v_{h,i},v_{1,i},\ldots,v_{5,i}$ all vanish. Put $\ell_h:=\ell_{h,1}$ and $L_{h,u}:=L_{h,1,u}$. Set $D:=\prod_{h=7}^{2t}\ell_h$, with the empty product taken to be $1$, and define
	$$
	b_h:=\begin{cases}
		Dc_h,&1\le h\le 6,\\
		-\dfrac{D}{\ell_h}\displaystyle\sum_{u=1}^5 L_{h,u}c_u,&7\le h\le 2t.
	\end{cases}
	$$
	The forms $b_1,\ldots,b_{2t}$ are homogeneous of common degree $d=5+(2t-6)=2t-1\le7$.

	Let $\Omega$ consist of the labels $i\in B'_{\Gamma,1}\setminus\{i_1,\ldots,i_{2t}\}$ such that $[a_i]\in\Gamma_{\mathrm{sm}}$ and $\Delta(a_i)D(a_i)\ne0$. By construction, $\Omega\subseteq S_6$. Since $\Gamma$ is an integral quartic and $F_\Gamma\nmid\Delta$, by B\'ezout's theorem at most $20$ points of $\Gamma$ lie on $\Delta=0$ and at most four on each line defined by a factor of $D$. Here $|B'|-2t=k=q/2+2-t\ge2^{14}-2$ since $t\in\{3,4\}$ and $q\ge2^{15}$. As the points $[a_i]$ are distinct, with at most $21$ off $\Gamma$ and at most three on its singular locus, we have
	$$
	|\Omega|\ge |B'|-2t-21-3-20-4(2t-6)\ge53.
	$$

	For each $i\in\Omega$, the kernel comparison shows that $c(a_i)$ is a nonzero scalar multiple of $z_i$. Thus $(b_1(a_i),\ldots,b_6(a_i))$ is a nonzero scalar multiple of $(v_{1,i},\ldots,v_{6,i})$, since $D(a_i)\ne0$. Then \eqref{Eqn: 08} gives the same proportionality factor for every $h>6$. Hence $(b_1(a_i),\ldots,b_{2t}(a_i))$ is a nonzero scalar multiple of $(v_{1,i},\ldots,v_{2t,i})$, proving \textup{(1)}.

	Any linear relation among the restrictions of $b_1,\ldots,b_{2t}$ to $\Gamma$ would, by \textup{(1)}, give the same relation among the rows $\mathbf v_1,\ldots,\mathbf v_{2t}$ on $\Omega$. Since $|\Omega|\ge 2t$ and $T$ is MDS, this relation must be trivial. This proves \textup{(2)}.

	Now we prove \textup{(3)}. Since $b_1,\ldots,b_{2t}$ generate $\mathscr L_\Gamma$, twisting by $\OO_\Gamma(n)$ gives a surjection
	$$
	\OO_\Gamma(n)^{\oplus 2t}\twoheadrightarrow\mathscr L_\Gamma(n),\qquad (s_1,\ldots,s_{2t})\longmapsto\sum_{h=1}^{2t}s_hb_h.
	$$
	Let $\mathscr K$ be the kernel of this surjection for $n=0$. The kernel for general $n$ is $\mathscr K(n)$. By Serre vanishing \cite[III, Theorem~5.2(b)]{Hartshorne}, $H^1(\Gamma,\mathscr K(n))=0$ for all sufficiently large $n$. The long exact sequence in cohomology then gives surjectivity on global sections. Since $H^1(\PP^2,\OO_{\PP^2}(n-4))=0$, the restriction sequence for $\Gamma$ identifies $H^0(\Gamma,\OO_\Gamma(n))$ with the degree-$n$ part of $\overline{\F}_q[X,Y,Z]/(F_\Gamma)$. Thus, through the inclusion $\mathscr L_\Gamma(n)\subseteq\OO_\Gamma(d+n)$, we identify $H^0(\Gamma,\mathscr L_\Gamma(n))$ with the space of classes
	$$
	\left\{\left(\sum_{h=1}^{2t}H_hb_h\right)+(F_\Gamma): H_1,\ldots,H_{2t}\in\overline{\F}_q[X,Y,Z]_n\right\}.
	$$

	Recall that the degree of a rank-one torsion-free sheaf is defined by $\deg\mathscr L_\Gamma=\chi(\mathscr L_\Gamma)-\chi(\OO_\Gamma)$ \cite[18.4.7]{Vakil}. Since $\deg\OO_\Gamma(1)=4$, twisting by $\OO_\Gamma(n)$ adds $4n$ to the degree. Also, $\chi(\OO_\Gamma)=1-p_a(\Gamma)=-2$. By Serre vanishing, $H^1(\Gamma,\mathscr L_\Gamma(n))=0$ for $n$ sufficiently large, so
	\begin{equation}\label{Eqn: 11}
		h^0(\Gamma,\mathscr L_\Gamma(n))=\chi(\mathscr L_\Gamma(n))=4n+\deg\mathscr L_\Gamma-2.
	\end{equation}

	We now bound $h^0(\Gamma,\mathscr L_\Gamma(n))$ from above. Every relation $\sum_{h=1}^{2t}M_h(a_i)v_{h,i}=0$ on $\Omega$, with $M_h\in \overline{\F}_q[X,Y,Z]_1$, gives, by \textup{(1)}, a form $\sum_{h=1}^{2t}M_hb_h$ of degree $d+1$ vanishing at the points indexed by $\Omega$. Since $|\Omega|>4(d+1)$, B\'ezout's theorem gives
	$
	\sum_{h=1}^{2t}M_hb_h=0\pmod F_\Gamma.
	$
	Since $\Omega\subseteq S_6\cap B'_{\Gamma,1}$, applying this observation to the rows of the matrix $\mathsf A^{(6)}$ in Lemma~\ref{Lem: growth-first-six} gives
	\begin{equation}\label{Eqn: 09}
		\mathsf A^{(6)}(b_1,\ldots,b_6)^{\mathsf T}\equiv 0\pmod F_\Gamma.
	\end{equation}
	For each $7\le h\le2t$ and $s\in\{1,2\}$, the homogeneous form $R_{h,s}:=\ell_{h,s}b_h+\sum_{u=1}^5L_{h,s,u}b_u$
	has degree $d+1$ and vanishes at every point $[a_i]$ with $i\in\Omega$, by \textup{(1)} and \eqref{Eqn: 08}. Since $|\Omega|\ge53>4(d+1)$ and $\Gamma$ is an integral plane quartic, B\'ezout's theorem implies that $F_\Gamma$ divides $R_{h,s}$. Thus
	\begin{equation}\label{Eqn: 10}
		\ell_{h,s}b_h+\sum_{u=1}^5L_{h,s,u}b_u\equiv 0\pmod F_\Gamma
		\qquad(7\le h\le2t,\ s=1,2).
	\end{equation}

	For each $n\ge0$, put
	\[
	\mathcal W_n^{(6)}:=
	\left\{
	\left(\sum_{h=1}^{6}H_hb_h\right)+(F_\Gamma):
	H_h\in\overline{\F}_q[X,Y,Z]_n
	\right\}
	\subseteq\bigl(\overline{\F}_q[X,Y,Z]/(F_\Gamma)\bigr)_{d+n}.
	\]
	By \textup{(2)}, $\dim\mathcal W_0^{(6)}=6$. The eight independent relations in \eqref{Eqn: 09} give $\dim\mathcal W_1^{(6)}\le18-8=10$. With $\xi,\eta,\zeta$ as in the proof of Lemma~\ref{Lem: growth-first-six}, the same six rows of $\mathsf A^{(6)}$ express each $\zeta b_h$ for $1\le h\le6$ as a linear combination of the $\xi b_u$ and $\eta b_u$ modulo $F_\Gamma$. Thus $\mathcal W_{n+1}^{(6)}=\xi\mathcal W_n^{(6)}+\eta\mathcal W_n^{(6)}$. Multiplication by $\xi$ is injective since the quotient ring is a domain. As in that lemma, the successive dimension increments are therefore nonincreasing, so $\dim\mathcal W_n^{(6)}\le6+4n$.

	Let $\mathcal W_n$ be the analogous space generated by all $b_1,\ldots,b_{2t}$. For each $7\le h\le2t$, put $I_h:=(\ell_{h,1},\ell_{h,2}) \subseteq\overline{\F}_q[X,Y,Z].$
	Since $\ell_{h,1}$ and $\ell_{h,2}$ are linearly independent, we have $\dim_{\overline{\F}_q} \left(\overline{\F}_q[X,Y,Z]/I_h\right)_n=1 \;(n\ge0).$
	Moreover, \eqref{Eqn: 10} shows that the map
	\[
	\overline{\F}_q[X,Y,Z]_n
	\longrightarrow\mathcal W_n/\mathcal W_n^{(6)},\qquad
	H\longmapsto Hb_h+\mathcal W_n^{(6)}
	\]
	vanishes on $(I_h)_n$. For $n\ge1$, if
	$H=\ell_{h,1}A+\ell_{h,2}B$ with
	$A,B\in\overline{\F}_q[X,Y,Z]_{n-1}$, then modulo $F_\Gamma$
	the product $Hb_h$ belongs to $\mathcal W_n^{(6)}$ by
	\eqref{Eqn: 10}. For $n=0$, we have $(I_h)_0=0$, so the
	same assertion is immediate. Hence the image of
	$\overline{\F}_q[X,Y,Z]_n b_h$ in
	$\mathcal W_n/\mathcal W_n^{(6)}$ has dimension at most one.
	Summing over $h=7,\ldots,2t$, and using the bound
	$\dim\mathcal W_n^{(6)}\le6+4n$ proved above, we obtain,
	for every $n\ge0$,
	\[
	\dim_{\overline{\F}_q}\mathcal W_n
	\le \dim\mathcal W_n^{(6)}+(2t-6)
	\le 6+4n+(2t-6)=2t+4n.
	\]
	Comparing this inequality with \eqref{Eqn: 11}, we obtain \textup{(3)}.
\end{proof}

We now use Proposition~\ref{Prop: degree_dual_sheaf} to exclude the remaining cases $t=3$ and $t=4$.

\begin{lemma}\label{Lem: injection_dual_sheaf}\label{Lem: injection_dual_sheaf_alt}
	Let $i_0\in\Omega$ and put $P=[a_{i_0}]$. Then there is an injection
	\[
	\OO_\Gamma(t-1)\otimes\OO_\Gamma(-(t-2)P)\hookrightarrow\mathscr L_\Gamma.
	\]
\end{lemma}
\begin{proof}[First proof]
	Choose two linearly independent linear forms $u,v\in\overline{\F}_q[X,Y,Z]_1$ vanishing at $P$. Recall from \eqref{Eqn: tilde_Pi} that $H_{i_0}=\{\lambda\in(\F_q^3)^\vee:\lambda(a_{i_0})=0\}$. Thus the linear map $a\mapsto a_{i_0}\times a$ induces an isomorphism
	\[
	\overline{\F}_q^3/\langle a_{i_0}\rangle\xrightarrow{\ \varphi_{i_0}\ }H_{i_0}\otimes_{\F_q}\overline{\F}_q.
	\]
	Recall from \eqref{Eqn: pij} that $p_{i_0i}=a_{i_0}\times a_i$. Since $u$ and $v$ vanish at $a_{i_0}$, they descend to linear forms on $\overline{\F}_q^3/\langle a_{i_0}\rangle$. Transporting these linear forms via the isomorphism $\varphi_{i_0}$, we obtain linear forms $\bar u,\bar v$ on $H_{i_0}\otimes_{\F_q}\overline{\F}_q$ satisfying $\bar u(p_{i_0i})=u(a_i)$ and $\bar v(p_{i_0i})=v(a_i)$. For each $0\le j\le t-1$, define the homogeneous form $f_j:=\bar u^{t-1-j}\bar v^j$ of degree $t-1$ on $H_{i_0}\otimes_{\F_q}\overline{\F}_q$. Then $f_j(p_{i_0i})=u(a_i)^{t-1-j}v(a_i)^j\;(i\ne i_0).$

	By the explicit check construction
	in \eqref{Eqn: eta_i} and \eqref{eq:checkspace}, we can write
	$$
	\boldsymbol\eta_{i_0}(f_j)=\sum_{h=1}^{2t}\alpha_{j,h}\mathbf v_h.
	$$
	Set $\sigma_j=\sum_{h=1}^{2t}\alpha_{j,h}b_h\in H^0(\Gamma,\mathscr L_\Gamma)$.
	Proposition~\ref{Prop: degree_dual_sheaf}(1) and the check formula give
	$$
	\sigma_j(a_i)=\lambda_i\Phi_{i_0}(p_{i_0i})
	u(a_i)^{t-1-j}v(a_i)^j
	\qquad(i\in\Omega\setminus\{i_0\}),
	$$
	and $\sigma_j$ vanishes at $P$. Hence $v\sigma_j-u\sigma_{j+1}$
	vanishes at all points indexed by $\Omega$ for $0\le j\le t-2$.
	As this form has degree $d+1$ and $|\Omega|>4(d+1)$, B\'ezout's
	theorem gives $v\sigma_j=u\sigma_{j+1}$ on $\Gamma$.

	Thus the ratios $\sigma_j/(u^{t-1-j}v^j)$ agree at the generic point
	and define a nonzero rational section $\tau$ of $\mathscr L_\Gamma(1-t)$.
	The monomials $u^{t-1-j}v^j$ generate
	$\OO_\Gamma(t-1)\otimes\OO_\Gamma(-(t-1)P)$ because they have no common
	zero away from $P$, and at least one of the two lines is transverse
	to $\Gamma$ at $P$. Multiplication by $\tau$ sends these generators
	to the sections $\sigma_j$. Since some $b_h$ is nonzero at $P$,
	we have $(\mathscr L_\Gamma)_P=\OO_\Gamma(d)_P$, so the vanishing of the
	$\sigma_j$ at $P$ puts the image in $\mathscr L_\Gamma(-P)$. The resulting
	map is injective because it is nonzero at the generic point and
	its source is a line bundle. Tensoring by $\OO_\Gamma(P)$ gives
	the required injection.
\end{proof}

\Needspace{6\baselineskip}
\begin{proof}[Second proof]
	It suffices to construct a nonzero rational section $\tau$ of $\mathscr L_\Gamma(1-t)$ which is regular away from $P$ and has a pole of order at most $t-2$ at $P$. Such a section gives an injection
	\[
	\tau: \OO_\Gamma \hookrightarrow \mathscr L_\Gamma(1-t)\otimes\OO_\Gamma((t-2)P),
	\]
	which gives the desired injection after twisting.

	Choose two linearly independent linear forms $u,v$ vanishing at $P$, with the line $u=0$ transverse to $\Gamma$ at $P$. Recall from \eqref{Eqn: pij} that $p_{i_0i}=a_{i_0}\times a_i$. Since the kernel of the linear map $a\mapsto a_{i_0}\times a$ is $\langle a_{i_0}\rangle$, both $u(a_i)$ and $v(a_i)$ are linear functions of $p_{i_0i}$.
	Recall that $\Phi_{i_0}$ is the homogeneous form introduced in Section~\ref{sec:checks} to provide the nonzero weights $\Phi_{i_0}(p_{i_0i})$ in the explicit construction of codewords of $T$ at the center $[a_{i_0}]$. By \eqref{Eqn: eta_i} and \eqref{eq:checkspace}, there exist two codewords in $T\otimes_{\F_q}\overline{\F}_q$ whose $i$-th coordinates for $i\ne i_0$ are respectively
	$
	\Phi_{i_0}(p_{i_0i})u(a_i)^{t-1}$ and $\Phi_{i_0}(p_{i_0i})v(a_i)^{t-1},
	$
	and whose $i_0$-th coordinates are zero.

	Denote the two codewords constructed above by $\mathbf w_u$ and $\mathbf w_v$. Since $\mathbf v_1,\ldots,\mathbf v_{2t}$ form a basis of $T\otimes_{\F_q}\overline{\F}_q$, we may write $\mathbf w_u=\sum_{h=1}^{2t}\alpha_h\mathbf v_h,\; \mathbf w_v=\sum_{h=1}^{2t}\beta_h\mathbf v_h$
	for some $\alpha_h,\beta_h\in\overline{\F}_q$. Using the same coefficients, we define two sections $\sigma_u:=\sum_{h=1}^{2t}\alpha_hb_h,\; \sigma_v:=\sum_{h=1}^{2t}\beta_hb_h$
	of $\mathscr L_\Gamma$. By Proposition~\ref{Prop: degree_dual_sheaf}(1), for every $i\in\Omega$, we have
	$
	\sigma_u(a_i)=\lambda_i(\mathbf w_u)_i,
	$
	and similarly $\sigma_v(a_i)=\lambda_i(\mathbf w_v)_i$. It follows from the explicit expressions for the coordinates of $\mathbf w_u$ and $\mathbf w_v$ that both $\sigma_u$ and $\sigma_v$ vanish at $P$ and that
	$
	\sigma_u(a_i)=\lambda_i\Phi_{i_0}(p_{i_0i})u(a_i)^{t-1}$, $
	\sigma_v(a_i)=\lambda_i\Phi_{i_0}(p_{i_0i})v(a_i)^{t-1}
	$
	for every $i\in\Omega\setminus\{i_0\}$. Thus the homogeneous form $v^{t-1}\sigma_u-u^{t-1}\sigma_v$ vanishes at all points indexed by $\Omega$. Since its degree is $d+t-1\le10$ and $|\Omega|\ge53$, B\'ezout's theorem implies that it vanishes identically on $\Gamma$.

	We can therefore define a nonzero rational section of $\mathscr L_\Gamma(1-t)$ by
	\[
	\tau:=\frac{\sigma_u}{u^{t-1}}=\frac{\sigma_v}{v^{t-1}}.
	\]
	Since $u$ and $v$ have no common zero away from $P$, the section $\tau$ is regular on $\Gamma\setminus\{P\}$. Furthermore, by Proposition~\ref{Prop: degree_dual_sheaf}(1), we have $(\mathscr L_\Gamma)_P=\OO_\Gamma(d)_P$. Since $\sigma_u$ vanishes at $P$ and $u$ has a simple zero at $P$, the first expression for $\tau$ shows that its pole at $P$ has order at most $t-2$. Consequently, $\tau$ is a nonzero global section of $\mathscr L_\Gamma(1-t)\otimes\OO_\Gamma((t-2)P)$, which gives the desired injection.
\end{proof}

\begin{proposition}\label{Prop: t_34_impossible}
	Suppose that $t=3$ or $t=4$. Then \eqref{ass:integral-quartic} cannot hold.
\end{proposition}

\begin{proof}
	Put $\mathcal J:=\mathscr L_\Gamma(1-t)$. By Lemma~\ref{Lem: injection_dual_sheaf}, for every $i_0\in\Omega$ and $P=[a_{i_0}]$, there exists an injection $\OO_\Gamma(-(t-2)P)\hookrightarrow\mathcal J$. In particular,
	\begin{equation}\label{Eqn: nonzero_section_J}
		H^0(\Gamma,\mathcal J((t-2)P))\ne0.
	\end{equation}
	Combining this injection with the degree bound in Proposition~\ref{Prop: degree_dual_sheaf}(3), we obtain
	\begin{equation}\label{Eqn: degree_J_bounds}
		2-t\le\deg\mathcal J\le2t+2-4(t-1)=6-2t.
	\end{equation}
	Recall that $p_a(\Gamma)=3$. As a plane hypersurface, $\Gamma$ is Gorenstein even when singular. Adjunction gives $\omega_\Gamma\simeq\OO_\Gamma(1)$, and Serre duality identifies $H^1(\Gamma,\mathscr F)^\vee$ with $\operatorname{Hom}_\Gamma(\mathscr F,\omega_\Gamma)$ functorially for every coherent sheaf $\mathscr F$ on $\Gamma$ \cite[Tag~0BS3]{stacks-project}.

	\medskip

	\noindent\textbf{Case I: $t=4$.} In this case, \eqref{Eqn: degree_J_bounds} gives $\deg\mathcal J=-2$. Thus, for every point $P$ indexed by $\Omega$, the injection $\OO_\Gamma(-2P)\hookrightarrow\mathcal J$ is an isomorphism, since its source and target have the same degree. Taking two distinct points $P,P'$ indexed by $\Omega$, we obtain $\OO_\Gamma(-2P)\simeq\mathcal J\simeq\OO_\Gamma(-2P')$. Hence $2P\sim2P'$, and consequently $h^0(\Gamma,\OO_\Gamma(2P))\ge2$.

	On the other hand, by Riemann--Roch and Serre duality, we have $h^0(\Gamma,\OO_\Gamma(2P))=h^0(\Gamma,\omega_\Gamma(-2P))=h^0(\Gamma,\OO_\Gamma(1)(-2P))=1,$
	where the last equality follows from the uniqueness of the tangent line to $\Gamma$ at the smooth point $P$. This is a contradiction.

	\medskip

	\noindent\textbf{Case II: $t=3$.} In this case, \eqref{Eqn: degree_J_bounds} gives $-1\le\deg\mathcal J\le0$. We claim that $\mathcal J\simeq\OO_\Gamma$.

	Suppose first that $H^0(\Gamma,\mathcal J)=0$. For every point $P$ indexed by $\Omega$, consider the short exact sequence
	\[
	0\longrightarrow\mathcal J\longrightarrow\mathcal J(P)\longrightarrow\mathcal J(P)/\mathcal J\longrightarrow0.
	\]
	Since $P$ is smooth and $\mathcal J$ is torsion-free of rank one, the quotient $\mathcal J(P)/\mathcal J$ has length one. By \eqref{Eqn: nonzero_section_J}, we have $H^0(\Gamma,\mathcal J(P))\ne0$. Thus the associated long exact sequence in cohomology shows that the natural map $H^1(\Gamma,\mathcal J)\longrightarrow H^1(\Gamma,\mathcal J(P))$ is an isomorphism. By Serre duality, the natural inclusion
	\[
	\operatorname{Hom}_{\Gamma}(\mathcal J,\omega_\Gamma(-P))\hookrightarrow\operatorname{Hom}_{\Gamma}(\mathcal J,\omega_\Gamma)
	\]
	is therefore an isomorphism.

	Since $H^0(\Gamma,\mathcal J)=0$ and $p_a(\Gamma)=3$, the Riemann--Roch formula gives $h^1(\Gamma,\mathcal J)=2-\deg\mathcal J\ge2$. By Serre duality, there exists a nonzero homomorphism $\varphi:\mathcal J\to\omega_\Gamma$. Since both sheaves are torsion-free of rank one, $\varphi$ is injective and
	\[
	\operatorname{length}(\operatorname{coker}\varphi)=\deg\omega_\Gamma-\deg\mathcal J\le5.
	\]
	However, the preceding isomorphism of Hom spaces implies that the image of $\varphi$ is contained in $\omega_\Gamma(-P)$ for every point $P$ indexed by $\Omega$. Consequently, the cokernel of $\varphi$ has length at least $|\Omega|\ge53$, a contradiction.

	Therefore, $H^0(\Gamma,\mathcal J)\ne0$. Since $\deg\mathcal J\le0$, a nonzero section of $\mathcal J$ induces an isomorphism $\OO_\Gamma\simeq\mathcal J$. This proves the claim, and hence $\mathscr L_\Gamma\simeq\OO_\Gamma(2)$.

	Under this isomorphism, the six linearly independent sections $b_1,\ldots,b_6$ of $\mathscr L_\Gamma$ correspond to homogeneous quadratic forms $Q_1,\ldots,Q_6\in\overline{\F}_q[X,Y,Z]_2$. Since the linear relations defining $\mathsf A^{(6)}$ hold among the sections $b_1,\ldots,b_6$ on $\Gamma$, they also hold among $Q_1,\ldots,Q_6$ on $\Gamma$. Hence
	\[
	\mathsf A^{(6)}(Q_1,\ldots,Q_6)^{\mathsf T}\equiv0\pmod F_\Gamma.
	\]
	Since the entries of this product have degree three, whereas $\deg F_\Gamma=4$, we obtain the polynomial identity $\mathsf A^{(6)}(Q_1,\ldots,Q_6)^{\mathsf T}=0$. This contradicts Lemma~\ref{Lem: relation_matrix_integral_quartic}, which asserts that $\mathsf A^{(6)}$ has generic rank six.
\end{proof}

Finally, we complete the proof of the main theorem of Section~\ref{sec:plane}.
\begin{proof}[Proof of Theorem~\ref{thm: plain_quartic}(2)]
	Combining Propositions~\ref{Prop: t_ge_5_impossible} and \ref{Prop: t_34_impossible}, we conclude that $\Gamma$ cannot be geometrically integral. This completes the proof of the second assertion of Theorem~\ref{thm: plain_quartic}.
\end{proof}

\section{Projections to \texorpdfstring{$\PP^3$}{P cubed} and low-degree curves}\label{sec:space}
Throughout this section, we retain the assumptions that $q=2^m$ with $m\ge15$ and $84\le k\le q/2-1$. Using Theorem~\ref{thm: plain_quartic}, we compare different plane projections of an arc in $\PP^3$ to construct a low-degree curve containing many of its points.

As in Section~\ref{sec:exchange}, fix a set $I''\subseteq\{1,\ldots,q+1\}$ of cardinality $k-4$, and put $B'':=\{1,\ldots,q+1\}\setminus I''$. Consider the natural quotient map
$
\pi_{I''}:\F_q^k\longrightarrow\F_q^k/W_{I''}\cong\F_q^4,
$
and write $\widetilde a_i:=\pi_{I''}(g_i)$ for every $i\in B''$. By Lemma~\ref{lem:projection}, the points $\mathcal A:=\{[\widetilde a_i]:i\in B''\}\subseteq\PP^3(\F_q)$
form an arc of cardinality $q-k+5$, so that no four distinct points of $\mathcal A$ lie in a plane. For each $\alpha\in B''$, the projection of $\mathcal A$ from $[\widetilde a_\alpha]$ is precisely the plane arc obtained from the columns of the original generator matrix by projecting away from the subspace $W_{I''\cup\{\alpha\}}$. Hence Theorem~\ref{thm: plain_quartic} applies to every such plane projection.

Recall that a \emph{twisted cubic} is a normal rational curve of degree three in $\PP^3$, and a \emph{smooth elliptic normal quartic} is a smooth complete intersection of two quadrics in $\PP^3$ (see \cite[Chapter~IV, Exercises~3.4 and~3.6]{Hartshorne}). The goal of this section is to prove the following proposition.

\begin{proposition}\label{prop:space}
	There exists a twisted cubic or a smooth elliptic normal quartic in $\PP^3$ defined over $\F_q$ containing at least $q/33$ points of $\mathcal A$.
\end{proposition}

\subsection{Intersecting cones from two projection centers}\label{sec:intersecting_cones}

We first apply Theorem~\ref{thm: plain_quartic} to two distinct plane projections of $\mathcal A$. By intersecting the cones over the resulting plane quartics, we obtain a geometrically integral curve of bounded degree containing many points of $\mathcal A$.

\begin{lemma}\label{Lem: spatial_curve}
	There exists a geometrically integral nonplanar curve $Y\subseteq\PP^3$ defined over $\F_q$ satisfying
	\[
	3\le\deg Y\le9,\qquad |Y(\F_q)\cap\mathcal A|\ge\frac{q}{33}.
	\]
\end{lemma}

\begin{proof}
	Choose two distinct labels $\alpha,\beta\in B''$. For each $\gamma\in\{\alpha,\beta\}$, let $\Gamma_\gamma$ be the plane quartic obtained by applying Theorem~\ref{thm: plain_quartic} to the projection of $\mathcal A$ from $[\widetilde a_\gamma]$. Recall that $\Gamma_\gamma$ contains all but at most $21$ points of the corresponding plane arc, and that each of its geometric irreducible components has degree at most three. Since a line contains at most two points of the arc, the quartic must have a nonlinear component. It therefore has at most two linear components over $\overline{\F}_q$, and removing them costs at most four further points.

	Let $\Sigma_\gamma\subseteq\PP^3$ be the reduced union of the cones over the remaining geometric irreducible components of $\Gamma_\gamma$, all with vertex $[\widetilde a_\gamma]$. Then $\Sigma_\gamma$ has degree at most four, and each of its geometric irreducible components has degree two or three. Moreover,
	\[
	|\mathcal A\setminus\Sigma_\gamma|\le1([\widetilde a_\gamma])+21(\text{points outside }\Gamma_\gamma)+4(\text{points on linear components})=26.
	\]

	The two surfaces $\Sigma_\alpha$ and $\Sigma_\beta$ have no common geometric irreducible component since an integral surface of degree at least two in $\PP^3$ cannot be a cone with two distinct vertices. B\'ezout's theorem therefore shows that the intersection $\Sigma_\alpha\cap\Sigma_\beta$ is a union of curves of total degree at most $16$. Moreover,
	\[
	|\mathcal A\cap\Sigma_\alpha\cap\Sigma_\beta|\ge|\mathcal A|-52=q-k-47\ge\frac q2-46.
	\]
	Thus there is a geometric irreducible component $Y$ of $\Sigma_\alpha\cap\Sigma_\beta$ such that $|Y\cap\mathcal A|\ge\frac{q/2-46}{16}\ge\frac q{33},$
	where the last inequality follows from $q\ge2^{15}$. Since every plane contains at most three points of $\mathcal A$, the curve $Y$ is nonplanar. Moreover, $Y$ is contained in the intersection of two integral surfaces of degree at most three. Another application of B\'ezout's theorem therefore gives
	$
	3\le d_Y:=\deg Y\le9.
	$

	It remains to show that $Y$ is defined over $\F_q$. Recall that two distinct integral curves of degrees $D_1$ and $D_2$ in $\PP^3$ have at most $D_1D_2$ common points. If $Y$ were not defined over $\F_q$, then $Y$ and its Frobenius conjugate would be distinct integral curves of degree $d_Y$, but their intersection would contain every point of $Y\cap\mathcal A$. This would imply
	$
	\frac q{33}\le|Y\cap\mathcal A|\le d_Y^2\le81,
	$
	contradicting $q\ge2^{15}$. Hence $Y$ is defined over $\F_q$, as desired.
\end{proof}

\subsection{Degree of \texorpdfstring{$Y$}{Y}}
We now show that $d_Y$ is either $3$ or $4$. Put
$
\mathcal S:=Y_{\mathrm{sm}}\cap\mathcal A.
$
Since $Y$ is nonplanar and $d_Y\le9$, we have
$
p_a(Y)\le\frac{(d_Y-2)(d_Y-3)}2\le21
$
by \cite[Theorem~2.2]{HLS15}. Thus $Y$ has at most $21$ geometric singular points, so
\begin{equation}\label{Eqn: smooth_arc_points}
	|\mathcal S|\ge\frac q{33}-21\ge\frac q{34}.
\end{equation}

\begin{lemma}\label{Lem: projected_degree}
	For every $P\in\mathcal S$, let $Y_P\subseteq\PP^2$ be the closure of the image of $Y\setminus\{P\}$ under projection from $P$. Then $Y_P$ is a geometrically integral curve of degree $d_P\in\{2,3\}$. Moreover, if $e_P$ denotes the degree of the induced morphism $Y\to Y_P$, then
	\begin{equation}\label{Eqn: projection_degree}
		d_Y-1=e_Pd_P.
	\end{equation}
\end{lemma}

\begin{proof}
	Since $P$ is a smooth point of $Y$, projection from $P$ extends to a morphism $\pi_P:Y\to Y_P$. The planes through $P$ cut out a linear system on $Y$ whose fixed divisor is precisely $P$. Removing this fixed divisor gives the linear system defining $\pi_P$. Thus $\pi_P^*\bigl(\OO_{Y_P}(1)\bigr)\simeq\OO_Y(1)\otimes\OO_Y(-P).$
	Taking degrees on both sides gives $e_Pd_P=d_Y-1$.

	Write $P=[\widetilde a_\gamma]$. Since projection from $P$ is injective on $\mathcal A\setminus\{P\}$, Theorem~\ref{thm: plain_quartic} gives
	\[
	|Y_P\cap\Gamma_\gamma|\ge|Y\cap\mathcal A|-1-21\ge\frac q{33}-22>4d_P.
	\]
	By B\'ezout's theorem, $Y_P$ is a geometric irreducible component of $\Gamma_\gamma$. Hence $d_P\le3$. On the other hand, $d_P\ne1$, since otherwise $Y$ would be contained in a plane through $P$.
\end{proof}

\begin{proposition}\label{Prop: space_degree}
	We have $d_Y=3$ or $d_Y=4$.
\end{proposition}

\begin{proof}
	Suppose that $d_Y\ge5$. For each $P\in\mathcal S$, let $\Sigma_P$ be the cone over $Y_P$ with vertex $P$. Then $Y\subseteq\Sigma_P$ and $\deg\Sigma_P=d_P$.

	If $d_P=d_{P'}=2$ for two distinct points $P,P'\in\mathcal S$, then $Y$ is contained in the intersection of two distinct geometrically integral quadric surfaces. B\'ezout's theorem gives $d_Y\le4$, a contradiction. Thus $d_P=3$ for all but at most one point $P\in\mathcal S$. By \eqref{Eqn: projection_degree}, we have $3\mid d_Y-1$. Since $5\le d_Y\le9$, it follows that $d_Y=7$. Moreover, if $d_P=2$ for some $P\in\mathcal S$, choosing $P'\in\mathcal S$ with $d_{P'}=3$ gives $d_Y\le2\cdot3=6$, again a contradiction. Thus for every $P\in\mathcal S$ we have
	$
	d_P=3$ and $e_P=2.
	$

	We now show that almost every pair of distinct points of $\mathcal S$ determines a line containing a third $\F_q$-rational point of $Y$. Fix $P\in\mathcal S$ and consider a point $Q\in\mathcal S\setminus\{P\}$. Suppose that
	\begin{enumerate}
		\item $\pi_P(Q)$ is a smooth point of $Y_P$, and
		\item the line $\overline{PQ}$ is tangent to $Y$ at neither $P$ nor $Q$.
	\end{enumerate}
	The finite morphism $\pi_P$ is flat over the smooth locus of $Y_P$, since the direct image of $\OO_Y$ is torsion-free there. The fiber over $\pi_P(Q)$ therefore has length two. As $\overline{PQ}$ is not tangent at $Q$, the differential of $\pi_P$ at $Q$ is nonzero, so $Q$ occurs with multiplicity one. The image of $P$ is the tangent direction at $P$, so $P$ does not belong to this fiber. Thus the fiber consists of $Q$ and a second point $R\in Y$ distinct from both $P$ and $Q$. Since $\pi_P$ is defined over $\F_q$ and $Q$ is $\F_q$-rational, the point $R$ is also $\F_q$-rational. In particular, $R\in\overline{PQ}\cap Y(\F_q).$

	We bound the number of ordered pairs $(P,Q)$ of distinct points of $\mathcal S$ that fail at least one of the two conditions. Write $N:=|\mathcal S|$. Since an integral plane cubic has at most one singular point and $\pi_P$ is injective on $\mathcal S\setminus\{P\}$, at most $N$ ordered pairs fail the first condition. Moreover, since no three points of $\mathcal A$ are collinear, the tangent line to $Y$ at each point of $\mathcal S$ contains at most one other point of $\mathcal S$. Thus at most $2N$ ordered pairs fail the second condition. Consequently, there are at least
	$
	\frac{N(N-1)-3N}{2}=\frac{N(N-4)}2
	$
	distinct unordered pairs $\{P,Q\}$ for which the line $\overline{PQ}$ contains a third $\F_q$-rational point of $Y$.

	None of these third points belongs to $\mathcal A$, since otherwise the arc would contain three distinct collinear points. To see that the third points are pairwise distinct, suppose that two distinct unordered pairs $\{P,Q\}$ and $\{P',Q'\}$ give the same third point $R$. If the pairs share an endpoint, say $P=P'$, then the two lines $\overline{PQ}$ and $\overline{PQ'}$ both contain $P$ and $R$, so they coincide. This would make the three distinct points $P,Q,Q'\in\mathcal A$ collinear, a contradiction. If the pairs are disjoint, the two lines $\overline{PQ}$ and $\overline{P'Q'}$ meet at $R$ and are therefore contained in a plane. That plane contains the four distinct points $P,Q,P',Q'\in\mathcal A$, again contradicting the arc property. We conclude that
	\[
	|Y(\F_q)|\ge|Y\cap \mathcal A|+\frac{N(N-4)}2\ge \frac{N(N-2)}2.
	\]

	On the other hand, the $q+1$ planes defined over $\F_q$ through a fixed $\F_q$-line in $\PP^3$ cover $\PP^3(\F_q)$. Since $Y$ is nonplanar and has degree $7$, each of these planes contains at most $7$ points of $Y$. It follows that $|Y(\F_q)|\le7(q+1).$
	Combining this with \eqref{Eqn: smooth_arc_points}, we obtain
	\[
	7(q+1)\ge\frac{N(N-2)}2\ge\frac12\cdot\frac q{34}\left(\frac q{34}-2\right),
	\]
	which is impossible since $q\ge2^{15}$. This contradiction excludes $d_Y=7$ and completes the proof.
\end{proof}

\subsection{Classification of the curves of degree three and four}\label{sec:space_classification}

By Proposition~\ref{Prop: space_degree}, we have $d_Y=3$ or $d_Y=4$. The following classification reduces the proof of Proposition~\ref{prop:space} to excluding rational quartics.

\begin{lemma}\label{Lem: space_classification}
	The curve $Y$ is one of the following.
	\begin{enumerate}
		\item a twisted cubic,
		\item a smooth elliptic normal quartic,
		\item a possibly singular rational quartic whose normalization is isomorphic to $\PP^1$ over $\F_q$.
	\end{enumerate}
\end{lemma}
\begin{proof}
	For smooth curves, see \cite[Chapter~IV, Exercises~3.4 and~3.6]{Hartshorne}. If $Y$ is singular, the bound $p_a(Y)\le(d_Y-2)(d_Y-3)/2$ implies that $d_Y=4$ and that the normalization has genus zero. In genus zero the normalization is isomorphic to $\PP^1$ over $\F_q$, since it has a rational point above any point of $\mathcal S$.
\end{proof}

To exclude the third possibility in Lemma~\ref{Lem: space_classification}, we use both characteristic two and the arc property of $\mathcal A$.

We first bound the number of points of a plane arc that can lie on a rational cubic. This will guarantee the existence of two distinct points of $\mathcal A$ outside $Y$ if $Y$ is a rational quartic.

\begin{lemma}\label{Lem: rational_plane_cubic}
	Let $C\subseteq\PP^2$ be a geometrically integral rational cubic defined over $\F_q$. Then $C$ contains at most $q/2+3$ points of any plane arc in $\PP^2(\F_q)$.
\end{lemma}

\begin{proof}
	Let $\mathcal B\subseteq C(\F_q)$ be a plane arc and suppose that $|\mathcal B|\ge q/2+4$. Since $C$ has at most one singular point, its normalization has an $\F_q$-rational point above a smooth point of $\mathcal B$ and is therefore isomorphic to $\PP^1$ over $\F_q$.

	Choose a smooth point $R\in\mathcal B$. Since $\mathcal B$ is an arc and $C$ has at most one singular point, we may choose a smooth point $P\in\mathcal B$ outside the tangent line to $C$ at $R$. Projection from $P$ therefore has nonzero differential at $R$ and induces a separable morphism $\varphi:\PP^1\to\PP^1$ of degree two.

	The corresponding separable quadratic extension of function fields is Galois. Hence there exists a nontrivial involution $\iota$ of $\PP^1$ defined over $\F_q$ satisfying $\varphi\circ\iota=\varphi$. As a nontrivial M\"obius transformation, $\iota$ has at most two fixed points. Since $|\PP^1(\F_q)|=q+1$ is odd and every nontrivial orbit of $\iota$ has size two, $\iota$ has exactly one fixed point in $\PP^1(\F_q)$. Consequently, $|\varphi(\PP^1(\F_q))|\le 1+\frac q2.$

	On the other hand, the smooth points of $\mathcal B\setminus\{P\}$ lift to $\F_q$-rational points of the normalization and have distinct images under projection from $P$, since no three points of $\mathcal B$ are collinear. Thus $|\varphi(\PP^1(\F_q))|\ge|\mathcal B|-2\ge\frac q2+2,$
	a contradiction.
\end{proof}

\begin{proposition}\label{Prop: exclude_rational_quartic}
	The curve $Y$ cannot be a rational quartic.
\end{proposition}

\begin{proof}
	Suppose otherwise. By Lemma~\ref{Lem: space_classification}, the normalization of $Y$ is isomorphic to $\PP^1$ over $\F_q$. Write $\nu:\PP^1\to Y$ for the normalization map.

	We first claim that $|\mathcal A\setminus Y|\ge2$. Otherwise,
	$
	|Y\cap\mathcal A|\ge|\mathcal A|-1=q-k+4\ge\frac q2+5.
	$
	Choose $P\in\mathcal S$. By Lemma~\ref{Lem: projected_degree}, we have $e_Pd_P=3$ and $d_P\in\{2,3\}$. Hence $d_P=3$ and $e_P=1$, so $Y_P$ is a rational plane cubic containing at least $q/2+4$ points of the projected arc, contradicting Lemma~\ref{Lem: rational_plane_cubic}.

	Since $\nu^*\bigl(\OO_Y(1)\bigr)\simeq\OO_{\PP^1}(4)$, the morphism $\nu$ is given by four linearly independent homogeneous quartic forms $f_0,f_1,f_2,f_3\in\F_q[x,y]_4$. Put
	\[
	V:=\spn_{\F_q}\{f_0,f_1,f_2,f_3\},\qquad W:=\{f^2:f\in\F_q[x,y]_2\}=\spn_{\F_q}\{x^4,x^2y^2,y^4\}.
	\]
	We claim that $W\subseteq V$.

	For each $P\in\mathcal A\setminus Y$, put
	\[
	V_P:=\{L(f_0,f_1,f_2,f_3):L\in\F_q[X_0,X_1,X_2,X_3]_1,\ L(P)=0\}\subseteq V.
	\]
	Since $f_0,f_1,f_2,f_3$ are linearly independent, $V_P$ is three-dimensional, and $V_P\ne V_Q$ whenever $P\ne Q$. Projection from $P$ has no base point on $Y$ because $P\notin Y$. Thus the same argument as in Lemma~\ref{Lem: projected_degree} gives $e_Pd_P=4$ and $d_P\in\{2,3\}$, whence $e_P=d_P=2$. The projection therefore induces a morphism of degree two from $\PP^1$ onto a nonsingular conic. Using the standard parametrization of the conic, we obtain $V_P=\spn_{\F_q}\{u_P^2,u_Pv_P,v_P^2\}$
	for some relatively prime $u_P,v_P\in\F_q[x,y]_2$. Choose distinct $P,Q\in\mathcal A\setminus Y$. Since $V_P\ne V_Q$, the pairs $\{u_P,v_P\}$ and $\{u_Q,v_Q\}$ span distinct two-dimensional subspaces of $\F_q[x,y]_2$ and hence together span $\F_q[x,y]_2$. Taking squares in characteristic two gives $W=\spn_{\F_q}\{u_P^2,v_P^2,u_Q^2,v_Q^2\}\subseteq V,$
	as claimed.

	Since $\dim V=4$ and $\dim W=3$, a generator of $V/W$ is represented by $xy(ax+by)^2$. Take $ax+by$ as the new $x$. Under this change of variables the old $xy$ is a nonzero multiple of the new $xy$ modulo squares, since its coefficient is the determinant of the inverse change of variables. Thus
	$
	V=\spn_{\F_q}\{x^4,x^3y,x^2y^2,y^4\}.
	$
	Thus, in the corresponding projective coordinates, the normalization map is given by
	\[
	\nu:[x:y]\longmapsto[x^4:x^3y:x^2y^2:y^4].
	\]

	Let
	$
	S:=\{z\in\F_q:[1:z:z^2:z^4]\in\mathcal S\},
	$
	so that $|S|\ge|\mathcal S|-1$. If four distinct elements $z_1,z_2,z_3,z_4\in S$ satisfy $z_1+z_2+z_3+z_4=0$, then $\prod_{i=1}^4(T-z_i)=T^4+c_2T^2+c_1T+c_0$
	for some $c_0,c_1,c_2\in\F_q$. Hence the corresponding four points of $\mathcal A$ lie on the plane $c_0X_0+c_1X_1+c_2X_2+X_3=0,$
	a contradiction. Therefore, the sums of all unordered pairs of distinct elements of $S$ are distinct and nonzero. By \eqref{Eqn: smooth_arc_points}, we obtain $q-1\ge\binom{|S|}{2}\ge\frac12\left(\frac q{34}-1\right)\left(\frac q{34}-2\right)>q-1,$
	where the last inequality follows from $q\ge2^{15}$. This contradiction completes the proof.
\end{proof}

\begin{proof}[Proof of Proposition~\ref{prop:space}]
	Let $Y$ be the curve constructed in Lemma~\ref{Lem: spatial_curve}. By Lemma~\ref{Lem: space_classification} and Proposition~\ref{Prop: exclude_rational_quartic}, $Y$ is either a twisted cubic or a smooth elliptic normal quartic, as required.
\end{proof}

\section{Excluding geometrically integral plane cubics}\label{sec:cubic}

Throughout this section, we retain the assumptions that $q=2^m$ with $m\ge15$ and $84\le k\le q/2-1$. Recall that Theorem~\ref{thm: plain_quartic} associates with each plane projection a quartic $\Gamma_{I'}$ containing all but at most $21$ points of the projected arc, and that every geometric irreducible component of $\Gamma_{I'}$ has degree at most three. We strengthen the second assertion of that theorem as follows.

\begin{proposition}\label{Prop: exclude_plane_cubic}
	For every set $I'$ of $k-3$ column labels, every geometric irreducible component of $\Gamma_{I'}$ has degree at most two.
\end{proposition}

To see how Proposition~\ref{Prop: exclude_plane_cubic} will be used, consider any spatial projection. By Proposition~\ref{prop:space}, at least $q/33$ points of the projected arc lie on a twisted cubic or a smooth elliptic normal quartic. Projecting a smooth elliptic normal quartic from one of its points gives a smooth plane cubic, whereas projecting a twisted cubic from a point outside it gives a singular plane cubic. In either case, if the center of projection belongs to the spatial arc, then B\'ezout's theorem implies that the resulting plane cubic is a component of the corresponding quartic $\Gamma_{I'}$. Thus Proposition~\ref{Prop: exclude_plane_cubic} will rule out the elliptic normal quartic and show that the entire spatial arc lies on a twisted cubic. Projecting the twisted cubic from any of these points will then give a nonsingular conic containing the entire plane arc.

We argue by contradiction. Suppose that $\Gamma_{I'}$ has a geometrically integral cubic component $\Delta$. We compare different spatial lifts of the same plane arc using the normalization of $\Delta$. If $\Delta$ is singular, this comparison leads to a contradiction by a dimension count. If $\Delta$ is smooth, it allows us to recover the original code as an elliptic algebraic geometry code, contradicting the bound of Han and Ren on the length of MDS elliptic codes \cite[Theorem~1.2(4)]{HR}.

\subsection{Comparing two spatial lifts of a plane projection}\label{sec:spatial_lifts}
We first introduce some notation for the remainder of this section. Fix a set $I'=\{i_4,\ldots,i_k\}$ of $k-3$ column labels, and put $B'=\{1,\ldots,q+1\}\setminus I'$. As in Section~\ref{Sect: Schur_bound_relation}, we may assume that $g_{i_j}=e_j$ for $4\le j\le k$, so that for every $i\in B'$ we have
\[
g_i=(X_i,Y_i,Z_i,W_{4i},\ldots,W_{ki})^{\mathsf T},\qquad a_i=\pi_{I'}(g_i)=(X_i,Y_i,Z_i)^{\mathsf T}.
\]

To compare two spatial lifts of the same plane arc, fix distinct $j,\ell\in\{4,\ldots,k\}$ and put
\[
\begin{aligned}
	I''_h&:=I'\setminus\{i_h\},& B''_h&:=B'\cup\{i_h\},\qquad h\in\{j,\ell\},\\
	I'''_{j\ell}&:=I'\setminus\{i_j,i_\ell\},& B'''_{j\ell}&:=B'\cup\{i_j,i_\ell\}.
\end{aligned}
\]
Consider the corresponding projections
\[
\begin{aligned}
	\widetilde a_i^{(h)}&:=\pi_{I''_h}(g_i)\in\F_q^k/W_{I''_h}\cong\F_q^4,\qquad i\in B''_h,\quad h\in\{j,\ell\},\\
	\widehat a_i^{(j,\ell)}&:=\pi_{I'''_{j\ell}}(g_i)\in\F_q^k/W_{I'''_{j\ell}}\cong\F_q^5,\qquad i\in B'''_{j\ell}.
\end{aligned}
\]
By Lemma~\ref{lem:projection}, the sets
\[
\begin{aligned}
	\mathcal A_h&:=\{[\widetilde a_i^{(h)}]:i\in B''_h\}\subseteq\PP^3(\F_q),\qquad h\in\{j,\ell\},\\
	\mathcal A_{j\ell}&:=\{[\widehat a_i^{(j,\ell)}]:i\in B'''_{j\ell}\}\subseteq\PP^4(\F_q)
\end{aligned}
\]
are arcs of cardinalities $q-k+5$ and $q-k+6$, respectively. For $h\in\{j,\ell\}$, put
\begin{equation}\label{Eqn: proj_center}
	P_h:=[\widetilde a_{i_h}^{(h)}]\in\mathcal A_h,\qquad Q_h:=[\widehat a_{i_h}^{(j,\ell)}]\in\mathcal A_{j\ell}.
\end{equation}
The relationships among these projections, together with their coordinate descriptions for each $i\in B'$, are summarized by the following commutative diagrams.
{\small
	\[
	\begin{tikzcd}[column sep=2pt,row sep=large]
		& \mathcal A_{j\ell}
		\arrow[dl,swap,"\pi_{Q_\ell}"]
		\arrow[dr,"\pi_{Q_j}"]
		& \\
		\mathcal A_j
		\arrow[dr,swap,"\pi_{P_j}"]
		& &
		\mathcal A_\ell
		\arrow[dl,"\pi_{P_\ell}"]\\
		& \{[a_i]:i\in B'\} &
	\end{tikzcd}
	\quad
	\begin{tikzcd}[column sep=tiny,row sep=large]
		& {[X_i:Y_i:Z_i:W_{ji}:W_{\ell i}]}
		\arrow[dl]
		\arrow[dr]
		& \\
		{[X_i:Y_i:Z_i:W_{ji}]}
		\arrow[dr]
		& &
		{[X_i:Y_i:Z_i:W_{\ell i}]}
		\arrow[dl]\\
		& {[X_i:Y_i:Z_i]} &
	\end{tikzcd}
	\]
}
Here $\pi_P$ denotes projection from $P$, with the center omitted from the corresponding arc. We call $\mathcal A_j$ and $\mathcal A_\ell$ \emph{spatial lifts} of the original plane arc $\{[a_i]:i\in B'\}$.

The key observation is that the two spatial lifts arise from a common arc $\mathcal A_{j\ell}$ in $\PP^4$. In particular, any five distinct columns among the $\widehat a_i^{(j,\ell)}$ are linearly independent. We shall use this condition by interpreting the five coordinates $X_i,Y_i,Z_i,W_{ji},W_{\ell i}$ as evaluations of sections on a common curve.

For the rest of this section we assume the following.
\begin{equation}\tag{$\dagger$}\label{ass:integral-cubic}
	\text{\emph{The plane quartic $\Gamma_{I'}$ has a geometrically integral cubic component $\Delta$.}}
\end{equation}
Since $\Delta$ is the unique geometric irreducible component of $\Gamma_{I'}$ of degree three, it is defined over $\F_q$. Moreover, the remaining component of $\Gamma_{I'}$ is a line, which contains at most two points of the plane arc. Hence Theorem~\ref{thm: plain_quartic}(1) gives
\begin{equation}\label{Eqn: plane_cubic_points}
	\bigl|\{i\in B':[a_i]\in\Delta\}\bigr|\ge |B'|-23.
\end{equation}

For each $4\le j\le k$, Proposition~\ref{prop:space} gives a twisted cubic or a smooth elliptic normal quartic $Y_j\subseteq\PP^3$ defined over $\F_q$ such that
\begin{equation}\label{Eqn: spatial_lift_points}
	|Y_j\cap\mathcal A_j|\ge\frac q{33}.
\end{equation}
Recall that projection from the point $P_j$ of \eqref{Eqn: proj_center} recovers the original plane arc $\{[a_i]:i\in B'\}$ from $\mathcal A_j$. Although Proposition~\ref{prop:space} gives no information on whether $P_j$ belongs to $Y_j$, the following lemma shows that both the type of $Y_j$ and the position of $P_j$ relative to $Y_j$ are determined by whether $\Delta$ is singular or smooth.

\begin{lemma}\label{Lem: spatial_lift_cubic}
	For every $4\le j\le k$, the projection $\pi_{P_j}$ induces a birational morphism $\rho_j:Y_j\to\Delta$. More precisely, the following hold.
	\begin{enumerate}
		\item If $\Delta$ is singular, then $Y_j$ is a twisted cubic and $P_j\notin Y_j$.
		\item If $\Delta$ is smooth, then $Y_j$ is a smooth elliptic normal quartic and $P_j\in Y_j$.
	\end{enumerate}
\end{lemma}

\begin{proof}
	Fix $4\le j\le k$, and let $\Delta_j\subseteq\PP^2$ be the closure of the image of $Y_j\setminus\{P_j\}$ under the projection $\pi_{P_j}$. Since $Y_j$ is a smooth geometrically integral nonplanar curve, $\Delta_j$ is a geometrically integral plane curve, and $\pi_{P_j}$ induces a morphism $\rho_j:Y_j\to\Delta_j$. Put $d_{Y_j}:=\deg Y_j,\; d_j:=\deg\Delta_j,\; e_j:=\deg\rho_j.$
	As in the proof of Lemma~\ref{Lem: projected_degree}, the linear system cut out on $Y_j$ by the planes through $P_j$ has fixed divisor $P_j$ if $P_j\in Y_j$ and is base-point-free otherwise. Consequently,
	\begin{equation}\label{Eqn: spatial_lift_degree}
		e_jd_j=
		\begin{cases}
			d_{Y_j}-1,&\text{if }P_j\in Y_j,\\
			d_{Y_j},&\text{if }P_j\notin Y_j.
		\end{cases}
	\end{equation}
	In particular, $d_j\le d_{Y_j}\le4$.

	We first show that $\Delta_j=\Delta$. Recall that $\pi_{P_j}$ maps $\mathcal A_j\setminus\{P_j\}$ bijectively onto the plane arc $\{[a_i]:i\in B'\}$. By \eqref{Eqn: spatial_lift_points}, at least $q/33-1$ points of this plane arc lie on $\Delta_j$, whereas by \eqref{Eqn: plane_cubic_points}, at most $23$ of them lie outside $\Delta$. Hence $|\Delta_j\cap\Delta|\ge\frac q{33}-1-23>12\ge\deg\Delta_j\cdot\deg\Delta.$
	Since both curves are geometrically integral, B\'ezout's theorem gives $\Delta_j=\Delta$.

	It follows that $d_j=3$. Since $d_{Y_j}\in\{3,4\}$, \eqref{Eqn: spatial_lift_degree} implies that $e_j=1$ and that precisely one of the following holds.
	\begin{enumerate}
		\item $Y_j$ is a twisted cubic and $P_j\notin Y_j$.
		\item $Y_j$ is a smooth elliptic normal quartic and $P_j\in Y_j$.
	\end{enumerate}

	In particular, $\rho_j:Y_j\to\Delta$ is a birational morphism. Since $Y_j$ is smooth, $\rho_j$ identifies $Y_j$ with the normalization of $\Delta$. As $\Delta$ has arithmetic genus one, the genus formula gives
	\[
	g(Y_j)=
	\begin{cases}
		0,&\text{if }\Delta\text{ is singular},\\
		1,&\text{if }\Delta\text{ is smooth}.
	\end{cases}
	\]
	The assertions now follow, since a twisted cubic has genus zero and a smooth elliptic normal quartic has genus one.
\end{proof}

By Lemma~\ref{Lem: spatial_lift_cubic}, each $\rho_j:Y_j\to\Delta$ is a normalization of $\Delta$. By uniqueness, we may identify all the $Y_j$ with the same smooth projective curve $\widetilde\Delta$, with normalization map $\nu:\widetilde\Delta\to\Delta$. Put $\mathcal H:=\nu^*(\OO_\Delta(1))$. Since $\nu$ is birational and $\Delta$ is a plane cubic, we have $\deg\mathcal H=\deg\nu\cdot\deg\OO_\Delta(1)=3.$
The description of the fixed divisor in the proof of Lemma~\ref{Lem: spatial_lift_cubic} now gives
\begin{equation}\label{Eqn: spatial_lift_bundle}
	\OO_{Y_j}(1)\simeq
	\begin{cases}
		\mathcal H,&\text{if }\Delta\text{ is singular},\\
		\mathcal H(p_j),&\text{if }\Delta\text{ is smooth},
	\end{cases}
\end{equation}
where in the second case $p_j\in\widetilde\Delta(\F_q)$ denotes the point corresponding to $P_j\in Y_j$.

Now fix distinct $j,\ell\in\{4,\ldots,k\}$. Suppose that $i\in B'$ satisfies
\[
[a_i]\in\Delta_{\mathrm{sm}},\qquad [\widetilde a_i^{(j)}]\in Y_j,\qquad [\widetilde a_i^{(\ell)}]\in Y_\ell.
\]
Since $\nu$ is an isomorphism over $\Delta_{\mathrm{sm}}$, both spatial points correspond to the same point $v_i\in\widetilde\Delta(\F_q)$ above $[a_i]$. Under \eqref{Eqn: spatial_lift_bundle}, the first three coordinate sections on each spatial curve are the images of the same pullbacks $X,Y,Z$ of the plane coordinates. In the smooth case $v_i\notin\{p_j,p_\ell\}$, since neither spatial point is a projection center. The natural inclusions of $\mathcal H$ into $\mathcal H(p_j)$ and $\mathcal H(p_\ell)$ therefore induce isomorphisms on the fibers at $v_i$. In both cases we may normalize the two spatial coordinate vectors using the same nonzero entry among $X_i,Y_i,Z_i$. This gives
\begin{equation}\label{Eqn: common_lift_evaluation}
	[\widehat a_i^{(j,\ell)}]=[X(v_i):Y(v_i):Z(v_i):W_j(v_i):W_\ell(v_i)].
\end{equation}

\subsection{Excluding singular plane cubics}\label{sec:singular_cubic}

Suppose that $\Delta$ is singular. By Lemma~\ref{Lem: spatial_lift_cubic}, each $Y_j$ is a twisted cubic, and hence $\widetilde\Delta\simeq\PP^1$. Recall that for any distinct $j,\ell\in\{4,\ldots,k\}$, the spatial curves $Y_j$ and $Y_\ell$ have homogeneous coordinates $[X:Y:Z:W_j]$ and $[X:Y:Z:W_\ell]$, respectively. By \eqref{Eqn: spatial_lift_bundle}, both hyperplane bundles are identified with $\mathcal H$ on $\widetilde\Delta$. Since the first three coordinate sections of both spatial curves are the pullbacks of the same plane coordinates under $\nu$, we obtain five global sections $X,Y,Z,W_j,W_\ell\in H^0(\widetilde\Delta,\mathcal H).$
Since $\deg\mathcal H=3$, we have $h^0(\widetilde\Delta,\mathcal H)=h^0(\PP^1,\OO_{\PP^1}(3))=4.$
Thus these five sections are linearly dependent. In view of \eqref{Eqn: common_lift_evaluation}, this linear dependence implies that all the points $[\widehat a_i^{(j,\ell)}]$ corresponding to labels $i\in B'$ satisfying
\begin{equation}\label{Eqn: common_labels_singular}
	[a_i]\in\Delta_{\mathrm{sm}},\qquad [\widetilde a_i^{(j)}]\in Y_j,\qquad [\widetilde a_i^{(\ell)}]\in Y_\ell
\end{equation}
lie on a common hyperplane in $\PP^4$. It therefore suffices to find distinct $j,\ell\in\{4,\ldots,k\}$ for which at least five labels satisfy \eqref{Eqn: common_labels_singular}. Indeed, this would give at least five distinct points of $\mathcal A_{j\ell}$ lying on a common hyperplane in $\PP^4$, contradicting the arc property of $\mathcal A_{j\ell}$. The following lemma supplies such a pair by inclusion--exclusion.

\begin{lemma}\label{Lem: common_labels_singular}
	Suppose that $\Delta$ is singular. Then there exist distinct $j,\ell\in\{4,\ldots,k\}$ for which at least five distinct labels $i\in B'$ satisfy \eqref{Eqn: common_labels_singular}.
\end{lemma}

\begin{proof}
	For each $4\le j\le k$, put
	$
	S_j:=\{i\in B':[\widetilde a_i^{(j)}]\in Y_j\}.
	$
	Since $P_j\notin Y_j$ by Lemma~\ref{Lem: spatial_lift_cubic}, it follows from \eqref{Eqn: spatial_lift_points} that
	$
	|S_j|=|\mathcal A_j\cap Y_j|\ge\frac q{33}.
	$
	Choose a subset $J\subseteq\{4,\ldots,k\}$ of cardinality $66$, which is possible since $k\ge84$. Suppose that $|S_j\cap S_\ell|\le5$ for every pair of distinct $j,\ell\in J$. By inclusion--exclusion,
	\[
	\begin{aligned}
		|B'|&\ge\left|\bigcup_{j\in J}S_j\right|
		\ge\sum_{j\in J}|S_j|-\sum_{\substack{j,\ell\in J\\j<\ell}}|S_j\cap S_\ell|\\
		&\ge66\cdot\frac q{33}-5\binom{66}{2}
		=2q-10725>q,
	\end{aligned}
	\]
	where the last inequality follows from $q\ge2^{15}$. This contradicts $|B'|=q-k+4<q$.

	Consequently, there exist distinct $j,\ell\in J$ such that $|S_j\cap S_\ell|\ge6$. By Lemma~\ref{Lem: spatial_lift_cubic}, we have $[a_i]\in\Delta$ for every $i\in S_j\cap S_\ell$. Since $\Delta$ has at most one singular point and the points $[a_i]$, $i\in B'$, are pairwise distinct, at least five labels in $S_j\cap S_\ell$ satisfy \eqref{Eqn: common_labels_singular}.
\end{proof}

\begin{corollary}\label{Cor: exclude_singular_cubic}
	Under the assumption \eqref{ass:integral-cubic}, the plane cubic $\Delta$ is smooth.
\end{corollary}

\begin{proof}
	If $\Delta$ were singular, Lemma~\ref{Lem: common_labels_singular} together with the dimension argument at the beginning of this subsection would yield five distinct points of $\mathcal A_{j\ell}$ lying on a common hyperplane in $\PP^4$ for some distinct $j,\ell\in\{4,\ldots,k\}$, contradicting the arc property of $\mathcal A_{j\ell}$.
\end{proof}

\subsection{Spatial lifts of a smooth plane cubic}\label{sec:elliptic}

It remains to consider the case where $\Delta$ is smooth. We may then identify $\widetilde\Delta$ with $\Delta$. By Lemma~\ref{Lem: spatial_lift_cubic}, $\Delta$ has genus one, and by \eqref{Eqn: plane_cubic_points} it has at least one $\F_q$-rational point. Thus $\Delta$ is an elliptic curve over $\F_q$.

For every $4\le j\le k$, Lemma~\ref{Lem: spatial_lift_cubic} shows that $Y_j$ is a smooth elliptic normal quartic containing $P_j$ and that the projection $\rho_j:Y_j\to\Delta$ is an isomorphism. Recall that $p_j\in\Delta(\F_q)$ denotes the point corresponding to $P_j$ under this isomorphism.

The dimension count of the preceding subsection no longer gives an immediate contradiction. Indeed, by \eqref{Eqn: spatial_lift_bundle}, we have $X,Y,Z\in H^0(\Delta,\mathcal H),\; W_j\in H^0(\Delta,\mathcal H(p_j)).$
Thus, for distinct $j,\ell\in\{4,\ldots,k\}$, all five sections $X,Y,Z,W_j,W_\ell$ belong to $H^0(\Delta,\mathcal H(p_j+p_\ell))$, which has dimension five by Riemann--Roch. Consequently, these five sections may be linearly independent.

In fact, we shall show that these five sections form a basis of $H^0(\Delta,\mathcal H(p_j+p_\ell))$. The associated complete linear system then defines an embedding of $\Delta$ into $\PP^4$ as an elliptic normal curve of degree five. Using \eqref{Eqn: common_lift_evaluation}, we shall show that this curve contains all but at most four points of $\mathcal A_{j\ell}$. We shall then extend the construction to all $k$ rows of the original generator matrix and thereby identify the original code, up to monomial equivalence, with an algebraic geometry code on $\Delta$.

To understand how the additional coordinate $W_j$ contributes to the space of global sections, we first determine its pole divisor as a rational section of $\mathcal H$.

\begin{lemma}\label{Lem: restored_simple_pole}
	For every $4\le j\le k$, the section $W_j$, regarded as a rational section of $\mathcal H$, has a simple pole at $p_j$ and is regular elsewhere.
\end{lemma}

\begin{proof}
	Since $W_j\in H^0(\Delta,\mathcal H(p_j))$, it has at most a simple pole at $p_j$ and is regular elsewhere. It therefore suffices to show that $W_j\notin H^0(\Delta,\mathcal H)$. Under the identification $\OO_{Y_j}(1)\simeq\mathcal H(p_j)$ in \eqref{Eqn: spatial_lift_bundle}, the natural inclusion
	$
	H^0(\Delta,\mathcal H)\hookrightarrow H^0(\Delta,\mathcal H(p_j))
	$
	identifies $H^0(\Delta,\mathcal H)$ with the subspace of sections of $\mathcal H(p_j)$ vanishing at $p_j$. Since $p_j$ corresponds to $P_j=[0:0:0:1]\in Y_j$, the fourth coordinate section $W_j$ does not vanish at $p_j$. The assertion follows.
\end{proof}

To recover the original generator matrix, we shall need to compare all the spatial lifts. We therefore strengthen the lower bound in \eqref{Eqn: spatial_lift_points} by establishing a uniform upper bound on $|\mathcal A_j\setminus Y_j|$. Projection from any point of $\mathcal A_j\setminus Y_j$ maps $Y_j$ onto a conic. We shall bound the number of such centers by the number of geometric $2$-torsion points of $\Delta$.

\begin{lemma}\label{Lem: elliptic_quartic_exceptions}
	For every $4\le j\le k$, we have
	$
	|\mathcal A_j\setminus Y_j|\le2.
	$
\end{lemma}

\begin{proof}
	Fix $4\le j\le k$, and let $P\in\mathcal A_j\setminus Y_j$. Let $\rho_P:Y_j\to\Delta_P$ be the projection from $P$ onto its image $\Delta_P\subseteq\PP^2$. Since $P\notin Y_j$, the linear system cut out on $Y_j$ by the planes through $P$ is base-point-free. Hence
	\begin{equation}\label{Eqn: elliptic_exterior_projection}
		\rho_P^*(\OO_{\Delta_P}(1))\simeq\OO_{Y_j}(1),\qquad \deg\rho_P\cdot\deg\Delta_P=4.
	\end{equation}
	Since $Y_j$ is nonplanar, $\Delta_P$ cannot be a line. Thus $\deg\Delta_P$ is either two or four.

	Projecting $\mathcal A_j$ from $P$ gives a plane projection of the original arc. By Theorem~\ref{thm: plain_quartic}, a plane quartic $\Gamma_P$ contains all but at most $21$ points of this projected arc, and each geometric irreducible component of $\Gamma_P$ has degree at most three. Since $\pi_P$ is injective on $\mathcal A_j\setminus\{P\}$ and $P\notin Y_j$, it follows from \eqref{Eqn: spatial_lift_points} that
	\[
	|\Delta_P\cap\Gamma_P|\ge|Y_j\cap\mathcal A_j|-21\ge\frac q{33}-21>4\deg\Delta_P.
	\]
	By B\'ezout's theorem, $\Delta_P$ is a component of $\Gamma_P$. Consequently, $\deg\Delta_P\le3$, and hence $\deg\Delta_P=2,\;\deg\rho_P=2.$
	In particular, $\Delta_P$ is a nonsingular conic.

	Fix a point $R\in Y_j\cap\mathcal A_j$, which exists by \eqref{Eqn: spatial_lift_points}. Since $\deg\rho_P=2$ for every $P\in\mathcal A_j\setminus Y_j$, we may write $\rho_P^*(\rho_P(R))=R+R_P$
	for some $R_P\in Y_j(\overline{\F}_q)$. Since $\Delta_P$ is a nonsingular conic, its tangent line at $\rho_P(R)$ cuts out the divisor $2\rho_P(R)$. Pulling back this divisor under $\rho_P$ and applying \eqref{Eqn: elliptic_exterior_projection}, we obtain
	$
	\OO_{Y_j}(2R+2R_P)\simeq\rho_P^*(\OO_{\Delta_P}(1))\simeq\OO_{Y_j}(1).
	$
	Consequently, for any $P,P'\in\mathcal A_j\setminus Y_j$, we have $2R_P\sim2R_{P'}.$
	Thus the possible points $R_P$ differ by geometric $2$-torsion points of $Y_j$. In characteristic two the multiplication-by-two map has degree four and zero differential, so its inseparable degree is at least two. Hence $|Y_j[2](\overline{\F}_q)|\le2$, and there are at most two possibilities for $R_P$.

	The assignment $P\mapsto R_P$ is injective. Indeed, if two distinct centers $P,P'\in\mathcal A_j\setminus Y_j$ gave the same point $R_P$, then both $P$ and $P'$ would lie on the line $\overline{RR_P}$ when $R_P\ne R$, or on the tangent line to $Y_j$ at $R$ when $R_P=R$. In either case, that line would contain the three distinct points $R,P,P'\in\mathcal A_j$, contradicting the arc property. Hence $|\mathcal A_j\setminus Y_j|\le2$.
\end{proof}

We can now compare any two spatial lifts. For distinct $j,\ell\in\{4,\ldots,k\}$, put $S_{j\ell}:=\{i\in B':[\widetilde a_i^{(j)}]\in Y_j,\ [\widetilde a_i^{(\ell)}]\in Y_\ell\}.$
By Lemma~\ref{Lem: elliptic_quartic_exceptions}, we have
\begin{equation}\label{Eqn: elliptic_common_labels}
	|S_{j\ell}|\ge|B'|-4=q-k.
\end{equation}
Since $\Delta$ is smooth, \eqref{Eqn: common_lift_evaluation} holds for every $i\in S_{j\ell}$.

\begin{lemma}\label{Lem: elliptic_five_sections}
	For any distinct $j,\ell\in\{4,\ldots,k\}$, the five sections $X,Y,Z,W_j,W_\ell$ form a basis of $H^0(\Delta,\mathcal H(p_j+p_\ell))$. In particular, we have $p_j\ne p_\ell$.
\end{lemma}

\begin{proof}
	Since $\Delta$ is an elliptic curve, Riemann--Roch gives $h^0(\Delta,\mathcal H(p_j+p_\ell))=5$. It suffices to prove that $X,Y,Z,W_j,W_\ell$ are linearly independent. By \eqref{Eqn: elliptic_common_labels}, we have $|S_{j\ell}|\ge q-k>5$. Evaluating at the points $v_i$ for $i\in S_{j\ell}$, we see that any nontrivial linear relation among the five sections would put the corresponding points of $\mathcal A_{j\ell}$ in a common hyperplane, contradicting the arc property. Finally, if $p_j=p_\ell$, all five sections would belong to $H^0(\Delta,\mathcal H(p_j))$, which has dimension four by Riemann--Roch. Hence $p_j\ne p_\ell$.
\end{proof}

Recall that a line bundle of degree at least three on an elliptic curve is very ample. Thus Lemma~\ref{Lem: elliptic_five_sections} gives an embedding
\begin{equation}\label{Eqn: elliptic_quintic_embedding}
	\begin{aligned}
		\varphi_{j\ell}:\Delta&\longrightarrow\PP^4,\\
		v&\longmapsto[X(v):Y(v):Z(v):W_j(v):W_\ell(v)]
	\end{aligned}
\end{equation}
associated with the complete linear system $|\mathcal H(p_j+p_\ell)|$. Its image, which we denote by $\Gamma_{j\ell}$, is an elliptic normal curve of degree five.

\begin{corollary}\label{Cor: elliptic_quintic}
	For any distinct $j,\ell\in\{4,\ldots,k\}$, the elliptic normal quintic $\Gamma_{j\ell}\subseteq\PP^4$ contains the points $Q_j$ and $Q_\ell$ defined in \eqref{Eqn: proj_center}, and
	$
	|\mathcal A_{j\ell}\setminus\Gamma_{j\ell}|\le4.
	$
\end{corollary}

\begin{proof}
	Among the five sections $X,Y,Z,W_j,W_\ell$ of $\mathcal H(p_j+p_\ell)$, only $W_j$ is nonzero at $p_j$ and only $W_\ell$ is nonzero at $p_\ell$, by Lemma~\ref{Lem: restored_simple_pole}. Consequently, $\varphi_{j\ell}(p_j)=[0:0:0:1:0]=Q_j,\; \varphi_{j\ell}(p_\ell)=[0:0:0:0:1]=Q_\ell.$
	Moreover, by \eqref{Eqn: common_lift_evaluation}, for every $i\in S_{j\ell}$ we have
	$
	[\widehat a_i^{(j,\ell)}]=\varphi_{j\ell}(v_i)\in\Gamma_{j\ell}.
	$
	The assertion now follows from \eqref{Eqn: elliptic_common_labels}.
\end{proof}

\subsection{Reconstruction of an elliptic algebraic geometry code}\label{sec:elliptic_reconstruction}

In the smooth cubic case we seek to realize the original code $C$ as an algebraic geometry code on $\Delta$. For any distinct $j,\ell\in\{4,\ldots,k\}$, the preceding subsection gives an embedding $\varphi_{j\ell}:\Delta\hookrightarrow\PP^4$ associated with the complete linear system $|\mathcal H(p_j+p_\ell)|$. Its image $\Gamma_{j\ell}$ contains all but at most four points of $\mathcal A_{j\ell}$. To recover all the columns of the original generator matrix, we first show that these exceptional points cannot occur.

Projecting $\Gamma_{j\ell}$ from a point outside it gives a space curve of degree five. If the center of projection belongs to $\mathcal A_{j\ell}$, then this image shares too many points with the curve given by Proposition~\ref{prop:space}, contradicting B\'ezout's theorem.

\begin{lemma}\label{Lem: elliptic_quintic_complete}
	For any distinct $j,\ell\in\{4,\ldots,k\}$, we have
	$
	\mathcal A_{j\ell}\subseteq\Gamma_{j\ell}(\F_q).
	$
\end{lemma}

\begin{proof}
	Suppose otherwise, and fix a point $P\in\mathcal A_{j\ell}\setminus\Gamma_{j\ell}$. Let $Y_P\subseteq\PP^3$ be the image of $\Gamma_{j\ell}$ under projection from $P$ and let $\rho_P:\Gamma_{j\ell}\to Y_P$ be the induced morphism. Since $P\notin\Gamma_{j\ell}$, the linear system cut out on $\Gamma_{j\ell}$ by the hyperplanes through $P$ is base-point-free. Hence
	$
	\rho_P^*(\OO_{Y_P}(1))\simeq\OO_{\Gamma_{j\ell}}(1),
	$
	and taking degrees gives
	$
	\deg\rho_P\cdot\deg Y_P=\deg\Gamma_{j\ell}=5.
	$
	Since $\Gamma_{j\ell}$ is nondegenerate in $\PP^4$, its image $Y_P$ is nondegenerate in $\PP^3$. Thus
	$
	\deg\rho_P=1$ and $\deg Y_P=5.
	$

	Now write $P=[\widehat a_{i_0}^{(j,\ell)}]$ for some $i_0\in B'''_{j\ell}$. Projecting $\mathcal A_{j\ell}$ from $P$ gives a spatial projection of the original arc, which we denote by $\mathcal A_P$. Since $\pi_P$ is injective on $\mathcal A_{j\ell}\setminus\{P\}$ and $P\notin\Gamma_{j\ell}$, Corollary~\ref{Cor: elliptic_quintic} gives
	\[
	|\mathcal A_P\setminus Y_P|\le|\mathcal A_{j\ell}\setminus\Gamma_{j\ell}|-1\le3.
	\]
	On the other hand, by Proposition~\ref{prop:space}, there exists a twisted cubic or a smooth elliptic normal quartic $Y\subseteq\PP^3$ such that
	$
	|Y\cap\mathcal A_P|\ge\frac q{33}.
	$
	Consequently,
	\[
	|Y\cap Y_P|\ge|Y\cap\mathcal A_P|-|\mathcal A_P\setminus Y_P|\ge\frac q{33}-3>20\ge\deg Y\cdot\deg Y_P.
	\]
	Since $Y$ and $Y_P$ are geometrically integral curves of distinct degrees, this contradicts B\'ezout's theorem.
\end{proof}

We now use Lemma~\ref{Lem: elliptic_quintic_complete} to recover the original generator matrix. Recall that the points $p_4,\ldots,p_k\in\Delta(\F_q)$ are pairwise distinct by Lemma~\ref{Lem: elliptic_five_sections}. Put
\begin{equation}\label{Eqn: elliptic_code_bundle}
	\mathscr L:=\mathcal H\left(\sum_{j=4}^k p_j\right).
\end{equation}
Since $\deg\mathcal H=3$, we have $\deg\mathscr L=k$. Moreover, the natural inclusions
\[
H^0(\Delta,\mathcal H)\subseteq H^0(\Delta,\mathcal H(p_j))\subseteq H^0(\Delta,\mathscr L)
\]
allow us to regard all $k$ coordinate sections $X,Y,Z,W_4,\ldots,W_k$ as global sections of $\mathscr L$.

Recall that for a line bundle $\mathscr L$ on $\Delta$ and a finite subset $S\subseteq\Delta(\F_q)$, the associated evaluation code is the image of the evaluation map
\[
\operatorname{ev}_S:H^0(\Delta,\mathscr L)\longrightarrow\bigoplus_{v\in S}\mathscr L|_v\cong\F_q^{|S|},\qquad s\longmapsto(s(v))_{v\in S}.
\]
Different choices of bases in the fibers and of the ordering of $S$ give monomially equivalent codes.

\begin{proposition}\label{Prop: elliptic_reconstruction}
	Let $\mathscr L$ be the line bundle defined in \eqref{Eqn: elliptic_code_bundle}. Then there exists a subset $S\subseteq\Delta(\F_q)$ of cardinality $q+1$ such that $C$ is monomially equivalent to the evaluation code of $H^0(\Delta,\mathscr L)$ at $S$.
\end{proposition}

\begin{proof}
	By Lemma~\ref{Lem: restored_simple_pole}, each $W_j$, viewed as a rational section of $\mathcal H$, has a simple pole at $p_j$, where all the other coordinate sections are regular. Thus any linear relation among $X,Y,Z,W_4,\ldots,W_k$ reduces to one among $X,Y,Z$, which are linearly independent. Since $h^0(\Delta,\mathscr L)=k$ by Riemann--Roch, these sections form a basis of $H^0(\Delta,\mathscr L)$.

	Consider the embedding associated with this basis,
	\[
	\begin{aligned}
		\varphi:\Delta&\longrightarrow\PP^{k-1},\\
		v&\longmapsto[X(v):Y(v):Z(v):W_4(v):\cdots:W_k(v)].
	\end{aligned}
	\]
	Recall from Section~\ref{Sect: Schur_bound_relation} that we have chosen a generator matrix $M$ of $C$ whose columns are given by
	\[
	g_i=(X_i,Y_i,Z_i,W_{4i},\ldots,W_{ki})^{\mathsf T}\quad\text{for }i\in B',\qquad g_{i_j}=e_j\quad\text{for }4\le j\le k.
	\]
	We shall show that every point $[g_i]$, $1\le i\le q+1$, lies on $\varphi(\Delta)$.

	First consider the columns indexed by $I'$. For every $4\le j\le k$, the section $W_j$ has a simple pole at $p_j$ as a rational section of $\mathcal H$, whereas all the other coordinate sections are regular at $p_j$. Thus, of the corresponding global sections of $\mathscr L$, only $W_j$ is nonzero at $p_j$. Hence
	\begin{equation}\label{Eqn: elliptic_unit_columns}
		\varphi(p_j)=[e_j]=[g_{i_j}],\qquad 4\le j\le k.
	\end{equation}

	Next, fix $i\in B'$. For any distinct $j,\ell\in\{4,\ldots,k\}$, Lemma~\ref{Lem: elliptic_quintic_complete} gives $[\widehat a_i^{(j,\ell)}]\in\Gamma_{j\ell}(\F_q)$. Since $\varphi_{j\ell}:\Delta\to\Gamma_{j\ell}$ is an isomorphism, there exists a unique point $v_i^{(j,\ell)}\in\Delta(\F_q)$ such that
	\begin{equation}\label{Eqn: elliptic_pair_evaluation}
		\varphi_{j\ell}(v_i^{(j,\ell)})=[\widehat a_i^{(j,\ell)}]=[X_i:Y_i:Z_i:W_{ji}:W_{\ell i}].
	\end{equation}
	As $(X_i,Y_i,Z_i)\ne(0,0,0)$, we have $v_i^{(j,\ell)}\notin\{p_j,p_\ell\}$. Taking the first three coordinates in \eqref{Eqn: elliptic_pair_evaluation}, we obtain $[X(v_i^{(j,\ell)}):Y(v_i^{(j,\ell)}):Z(v_i^{(j,\ell)})]=[X_i:Y_i:Z_i]=[a_i].$
	Since $X,Y,Z$ define the original plane embedding of $\Delta$, it follows that $v_i^{(j,\ell)}$ is independent of the choice of $j,\ell$. Denote this common point by $v_i$. Varying $j,\ell$, we see that $v_i\notin\{p_4,\ldots,p_k\}$.

	Consequently, the natural inclusions $\mathcal H\hookrightarrow\mathcal H(p_j+p_\ell)\hookrightarrow\mathscr L$ induce isomorphisms on the fibers at $v_i$. Thus \eqref{Eqn: elliptic_pair_evaluation} gives
	\[
	[X(v_i):Y(v_i):Z(v_i):W_j(v_i):W_\ell(v_i)]=[X_i:Y_i:Z_i:W_{ji}:W_{\ell i}]
	\]
	for all distinct $j,\ell\in\{4,\ldots,k\}$. Since the first three coordinates are the same in all these equalities and are not all zero, we conclude that
	\begin{equation}\label{Eqn: elliptic_remaining_columns}
		\varphi(v_i)=[X_i:Y_i:Z_i:W_{4i}:\cdots:W_{ki}]=[g_i].
	\end{equation}

	Finally, put
	$
	S:=\{v_i:i\in B'\}\cup\{p_j:4\le j\le k\}\subseteq\Delta(\F_q).
	$
	The points $v_i$ are pairwise distinct since the $[a_i]$ form a plane arc. Moreover, the points $p_4,\ldots,p_k$ are pairwise distinct and none of them coincides with any $v_i$. Hence
	$
	|S|=|B'|+k-3=q+1.
	$
	By \eqref{Eqn: elliptic_unit_columns} and \eqref{Eqn: elliptic_remaining_columns}, the generator matrix $M$ is obtained, up to column permutations and nonzero column scalings, by evaluating the basis $X,Y,Z,W_4,\ldots,W_k$ of $H^0(\Delta,\mathscr L)$ at the points of $S$. This proves the proposition.
\end{proof}

It remains to exclude a smooth plane cubic component of $\Gamma_{I'}$.

\begin{proof}[Proof of Proposition~\ref{Prop: exclude_plane_cubic}]
	Suppose that $\Gamma_{I'}$ has a geometrically integral cubic component $\Delta$. By Corollary~\ref{Cor: exclude_singular_cubic}, $\Delta$ must be smooth. Let $S$ and $\mathscr L$ be as in Proposition~\ref{Prop: elliptic_reconstruction}. By weak approximation, as in Section~\ref{sec:grs}, we may write $\mathscr L\simeq\OO_\Delta(D)$ for an $\F_q$-divisor $D$ whose support is disjoint from $S$. Thus $C$ is monomially equivalent to the elliptic evaluation code $C(\Delta,S,D)$, which is therefore MDS.

	Since $|S|=q+1$ and $3<\deg D=k<|S|-3$, the bound of Han and Ren on the length of MDS elliptic codes \cite[Theorem~1.2(4)]{HR}, together with Hasse's bound \cite{bomb}, gives
	\[
	q+1\le\frac{|\Delta(\F_q)|+5}{2}\le\frac{q+6+2\sqrt q}{2}<q+1,
	\]
	a contradiction. Thus $\Gamma_{I'}$ has no geometrically integral cubic component. The assertion now follows from Theorem~\ref{thm: plain_quartic}(2).
\end{proof}

\section{The proof of the main theorem}\label{sec:central}

We first complete the proof of Theorem~\ref{thm:main} in the range $84\le k\le q/2-1$ by combining the classification of spatial curves in Section~\ref{sec:space} with the exclusion of geometrically integral plane cubics in Section~\ref{sec:cubic}. We then treat the central dimension $k=q/2$ by exploiting the explicit description of the dual code obtained in Section~\ref{sec:checks}. In both cases, our goal is to show that every plane projection of the original arc is contained in a nonsingular conic, so that Proposition~\ref{Prop: reconstruct} applies.

\begin{proposition}\label{Prop: noncentral_conic}
	Let $q=2^m$ with $m\ge15$, and let $C$ be an $[q+1,k]_q$ MDS code with $84\le k\le q/2-1$. Then every spatial projection of the arc associated with $C$ is contained in a twisted cubic defined over $\F_q$. Consequently, every plane projection is contained in a nonsingular conic defined over $\F_q$.
\end{proposition}

\begin{proof}
	Fix a set $I''$ of $k-4$ column labels, and put $B''=\{1,\ldots,q+1\}\setminus I''$. As in Section~\ref{sec:space}, consider the spatial arc $\mathcal A:=\{[\widetilde a_i]:i\in B''\}\subseteq\PP^3(\F_q),\; \widetilde a_i:=\pi_{I''}(g_i).$
	By Proposition~\ref{prop:space}, there exists a twisted cubic or a smooth elliptic normal quartic $Y\subseteq\PP^3$ defined over $\F_q$ such that
	$
	|Y\cap\mathcal A|\ge\frac q{33}.
	$

	We claim that $Y$ is a twisted cubic and that $\mathcal A\subseteq Y(\F_q)$. Suppose first that $Y$ is a smooth elliptic normal quartic, and choose $P\in Y\cap\mathcal A$. Since $\deg Y=4$, Lemma~\ref{Lem: projected_degree} gives $e_Pd_P=3$ and $d_P\in\{2,3\}$. Hence $d_P=3$, so projection from $P$ maps $Y$ onto a geometrically integral plane cubic.

	Similarly, suppose that $Y$ is a twisted cubic and that there exists a point $P\in\mathcal A\setminus Y$. Since the linear system cut out on $Y$ by the planes through $P$ is base-point-free, we also have
	$
	e_Pd_P=\deg Y=3.
	$
	Again, the nonplanarity of $Y$ implies that $d_P=3$.

	In either case, denote the resulting geometrically integral plane cubic by $\Delta_P$, and write $P=[\widetilde a_\alpha]$ for some $\alpha\in B''$. Projecting $\mathcal A$ from $P$ amounts to projecting the original arc from the span of the $k-3$ columns indexed by $I'=I''\cup\{\alpha\}$. Theorem~\ref{thm: plain_quartic} gives a plane quartic $\Gamma_{I'}$ containing all but at most $21$ points of the projected arc. Moreover, by Proposition~\ref{Prop: exclude_plane_cubic}, every geometric irreducible component of $\Gamma_{I'}$ has degree at most two. On the other hand, since projection from $P$ is injective on $\mathcal A\setminus\{P\}$, we have
	\[
	|\Delta_P\cap\Gamma_{I'}|\ge|Y\cap\mathcal A|-1-21\ge\frac q{33}-22>12.
	\]
	By B\'ezout's theorem, $\Delta_P$ is a component of $\Gamma_{I'}$, a contradiction. This proves the first assertion.

	Finally, every plane projection of the arc factors through a spatial projection. It is therefore obtained by projecting a subset of a twisted cubic $Y$ from a point $P\in Y$. By Lemma~\ref{Lem: projected_degree}, $e_Pd_P=3-1=2$ and $d_P\ge2$. Thus $d_P=2$, and the projected arc lies on the nonsingular conic $Y_P$.
\end{proof}

Combining Proposition~\ref{Prop: noncentral_conic} with Proposition~\ref{Prop: reconstruct}, we obtain Theorem~\ref{thm:main} for $84\le k\le q/2-1$. Since the case $5\le r\le83$ follows from the classification of $(q+1)$-arcs due to Storme and Thas \cite[Theorem~D]{ST}, as explained in Section~\ref{Sect: intro}, it remains, by duality, to consider the central dimension $k=q/2$.

We now consider $k=q/2$. Fix a set $I'$ of $k-3$ column labels, put $B'=\{1,\ldots,q+1\}\setminus I'$, and write $a_i=\pi_{I'}(g_i)$ for $i\in B'$. As in Section~\ref{sec:checks}, let $C|_{B'}$ denote the puncturing of $C$ to $B'$ and put
$
T:=((C|_{B'})^\perp)^{[q/2]},
$
where ${}^{[q/2]}$ denotes the coordinatewise square-root map on $\F_q^{B'}$. The code $T$ is MDS of dimension $2t=q-2k+4$. Thus $t=2$ and $\dim T=4$.

We can therefore no longer choose six independent words as in Section~\ref{Sect: Schur_bound_relation}. The description of $T$ in \eqref{eq:checkspace} takes a particularly simple form, since the binary forms defining the vectors $\boldsymbol\eta_i(f)$ now have degree $t-1=1$. We use the symmetry of the weights $\Phi_i(p_{ij})$ to construct a $4\times4$ alternating matrix of linear forms whose Pfaffian defines a nonsingular conic containing the entire plane arc.

Put $V:=\F_q^3$ and $W:=\F_q^4$, and let $z_i\in W$, $i\in B'$, be the columns of a generator matrix of $T$. As in \eqref{Eqn: pij}, for distinct $i,j\in B'$ let $p_{ij}:=a_i\times a_j\in V^\vee$ be the covector representing the line through $[a_i]$ and $[a_j]$. For every $i,j\in B'$, put
\begin{equation}\label{Eqn: central_covectors}
	s_{ij}:=
	\begin{cases}
		\Phi_i(p_{ij})p_{ij},&\text{if }i\ne j,\\
		0,&\text{if }i=j.
	\end{cases}
\end{equation}
By \eqref{eq:phi-eval} and the equality $p_{ij}=p_{ji}$, we have $s_{ij}=s_{ji}$. Moreover, for every $x\in V$, the linear form $f_x:p\mapsto p(x)$ restricts to a linear form on $H_i$, and \eqref{Eqn: eta_i} gives
\begin{equation}\label{Eqn: central_checks}
	\boldsymbol\eta_i(f_x)=(s_{ij}(x))_{j\in B'}.
\end{equation}
Since every linear form on $H_i$ arises in this way, it follows from \eqref{eq:checkspace} that
\begin{equation}\label{Eqn: central_spanning}
	T=\spn_{\F_q}\{(s_{ij}(x))_{j\in B'}:i\in B',\ x\in V\}.
\end{equation}

The following lemma translates the symmetry of the covectors $s_{ij}$ into an alternating bilinear map on $W$.

\begin{lemma}\label{Lem: central_alternating}
	There exists a unique alternating bilinear map $S:W\times W\longrightarrow V^\vee$
	such that $S(z_i,z_j)=s_{ij}$ for all $i,j\in B'$. Moreover, for each $x\in V$, let $B_x$ be the alternating bilinear form on $W$ defined by $B_x(u,v):=S(u,v)(x).$
	Then the following hold:
	\begin{enumerate}
		\item $z_i\in\operatorname{rad}(B_{a_i})$ for every $i\in B'$.
		\item $\displaystyle\bigcap_{x\in V}\operatorname{rad}(B_x)=\{0\}$.
	\end{enumerate}
\end{lemma}

\begin{proof}
	Since the $z_j$, $j\in B'$, are the columns of a generator matrix of $T$, the map $W^\vee\longrightarrow T,\; \lambda\longmapsto(\lambda(z_j))_{j\in B'}$
	is an isomorphism. By \eqref{Eqn: central_checks}, for every fixed $i\in B'$ and $x\in V$, there exists a unique $\lambda_{i,x}\in W^\vee$ such that $\lambda_{i,x}(z_j)=s_{ij}(x),\; j\in B'.$
	Since $\lambda_{i,x}$ depends linearly on $x$, we obtain a linear map $A_i:W\to V^\vee$ defined by $A_i(u)(x):=\lambda_{i,x}(u).$
	In particular, $A_i(z_j)=s_{ij}$ for every $j\in B'$.

	We claim that the assignment $z_i\mapsto A_i$ extends to a linear map from $W$ to $\operatorname{Hom}_{\F_q}(W,V^\vee)$. Indeed, suppose that $\sum_{i\in B'}c_i z_i=0$ for some $c_i\in\F_q$. By the symmetry of the covectors $s_{ij}$, for every $j\in B'$ we have
	\[
	\left(\sum_{i\in B'}c_iA_i\right)(z_j)=\sum_{i\in B'}c_i s_{ij}=\sum_{i\in B'}c_i s_{ji}=A_j\left(\sum_{i\in B'}c_i z_i\right)=0.
	\]
	Since the $z_j$ span $W$, we obtain $\sum_{i\in B'}c_iA_i=0$, proving the claim.

	Consequently, there exists a unique bilinear map $S:W\times W\to V^\vee$ satisfying $S(z_i,z_j)=s_{ij}$ for all $i,j\in B'$. Since $s_{ij}=s_{ji}$ and $s_{ii}=0$, the characteristic-two assumption implies that $S$ is alternating.

	For every $i,j\in B'$, we have $B_{a_i}(z_i,z_j)=s_{ij}(a_i)=0,$
	where the last equality follows from \eqref{Eqn: central_covectors} and $p_{ij}(a_i)=0$ for $i\ne j$. Since the $z_j$ span $W$, this proves (1).

	Finally, by \eqref{Eqn: central_spanning}, the linear functionals $B_x(z_i,-)=\lambda_{i,x},\; i\in B',\; x\in V,$
	span $W^\vee$. Thus any vector belonging to $\operatorname{rad}(B_x)$ for every $x\in V$ is annihilated by every element of $W^\vee$, proving (2).
\end{proof}

The preceding lemma associates with each $x\in V$ an alternating bilinear form $B_x$ on a four-dimensional vector space, depending linearly on $x$. By Lemma~\ref{Lem: central_alternating}(1), every $B_{a_i}$ is singular. Since the determinant of a $4\times4$ alternating matrix is the square of its Pfaffian, we obtain a quadratic form vanishing at every point of the plane arc. The main issue is to show that this quadratic form is not identically zero.

\begin{proposition}\label{Prop: central_conic}
	Let $q=2^m$ with $m\ge15$, and let $C$ be an $[q+1,q/2]_q$ MDS code. Then every plane projection of the arc associated with $C$ is contained in a nonsingular conic defined over $\F_q$.
\end{proposition}

\begin{proof}
	Choose a basis of $W$ and write the matrix representing $B_x$ in this basis as
	\[
	B_x=
	\begin{pmatrix}
		0&b_{12}&b_{13}&b_{14}\\
		b_{12}&0&b_{23}&b_{24}\\
		b_{13}&b_{23}&0&b_{34}\\
		b_{14}&b_{24}&b_{34}&0
	\end{pmatrix},
	\]
	where each $b_{ij}$ is a linear form in $x=(X,Y,Z)^{\mathsf T}$. Since the characteristic is two, we have
	\[
	\det B_x=(b_{12}b_{34}+b_{13}b_{24}+b_{14}b_{23})^2.
	\]
	Put
	\[
	Q(X,Y,Z):=b_{12}b_{34}+b_{13}b_{24}+b_{14}b_{23}\in\F_q[X,Y,Z]_2.
	\]
	By Lemma~\ref{Lem: central_alternating}(1), the nonzero vector $z_i$ belongs to $\operatorname{rad}(B_{a_i})$ for every $i\in B'$. Hence $Q(a_i)=0,\; i\in B'.$

	We claim that $Q$ is not identically zero. Suppose otherwise. Then every $B_x$ is singular. Since the rank of an alternating bilinear form is even, every nonzero $B_x$ has rank two. For each $x\in V$ with $B_x\ne0$, put $R_x:=\operatorname{rad}(B_x),$
	so that $\dim R_x=2$.

	We first show that any two such radicals have nontrivial intersection. Suppose, to the contrary, that $R_x\cap R_y=\{0\}$ for some $x,y\in V$. Then $W=R_x\oplus R_y$, and the restrictions of $B_x$ to $R_y$ and of $B_y$ to $R_x$ are both nondegenerate. Moreover, $R_x$ and $R_y$ are orthogonal with respect to both forms. It follows that $B_{x+y}=B_x+B_y$ is nondegenerate, a contradiction.

	We next show that the linear map $V\longrightarrow\bigwedge^2W^\vee,\; x\longmapsto B_x$
	is injective. Otherwise, its image would have dimension at most two. Since the radicals of any two nonzero forms in this image have nontrivial intersection, there would exist a nonzero vector belonging to the radical of every form in the image, contradicting Lemma~\ref{Lem: central_alternating}(2).

	Choose a basis $x_1,x_2,x_3$ of $V$, and write $R_h:=R_{x_h}$ for $h=1,2,3$. Since every $B_x$ is a linear combination of $B_{x_1},B_{x_2},B_{x_3}$, Lemma~\ref{Lem: central_alternating}(2) gives
	\[
	R_1\cap R_2\cap R_3=\bigcap_{x\in V}\operatorname{rad}(B_x)=\{0\}.
	\]
	On the other hand, the pairwise intersections of these three two-dimensional subspaces are nontrivial. It follows that $R_1,R_2,R_3$ are pairwise distinct and that $\dim(R_h\cap R_{h'})=1\;\text{for }h\ne h'.$
	Put $U:=R_1+R_2$, so that $\dim U=3$. Since $R_3\cap R_1$ and $R_3\cap R_2$ are distinct one-dimensional subspaces of $R_3$, we have $R_3=(R_3\cap R_1)+(R_3\cap R_2)\subseteq U.$

	We claim that $R_x\subseteq U$ for every nonzero $x\in V$. Indeed, if $R_x\not\subseteq U$, then $\dim(R_x\cap U)=1$. Since $R_x$ has nontrivial intersection with each of $R_1,R_2,R_3$, all of which are contained in $U$, we must have $R_x\cap R_1=R_x\cap R_2=R_x\cap R_3=R_x\cap U.$
	This contradicts $R_1\cap R_2\cap R_3=\{0\}$, proving the claim.

	By Lemma~\ref{Lem: central_alternating}(1), we now obtain $z_i\in R_{a_i}\subseteq U,\; i\in B',$
	contradicting the fact that the $z_i$ span the four-dimensional space $W$. Therefore, $Q$ is not identically zero.

	Finally, if the plane conic defined by $Q$ were singular, it would be a union of at most two lines over $\overline{\F}_q$. Since the projected points form an arc, each of these lines could contain at most two of them. This contradicts $|B'|=q/2+4>4$. Hence $Q$ defines a nonsingular conic containing the entire projected arc. Since $I'$ was arbitrary, the proposition follows.
\end{proof}

\begin{proof}[Proof of Theorem~\ref{thm:main}]
	We use the equivalent formulation in Section~\ref{sec:grs}. Let $C$ be an $[q+1,k]_q$ MDS code with $5\le k\le q-4$, and put $r=\min\{k,q+1-k\}$. By Proposition~\ref{Lem: dual_MDS} and Lemma~\ref{Lem: dual_GRS}, duality preserves both the MDS property and the class of projective GRS codes. We may therefore replace $C$ by $C^\perp$ if necessary and assume that $k=r\le q/2$.

	If $5\le r\le83$, the assertion follows from the result of Storme and Thas \cite[Theorem~D]{ST}, as explained in Section~\ref{Sect: intro}. If $84\le r\le q/2-1$, Proposition~\ref{Prop: noncentral_conic} shows that every plane projection of the associated arc is contained in a nonsingular conic. The same conclusion holds for $r=q/2$ by Proposition~\ref{Prop: central_conic}. In either case, Proposition~\ref{Prop: reconstruct} implies that the code is monomially equivalent to a projective generalized Reed--Solomon code.
\end{proof}

	\subsection*{AI declaration} ChatGPT was used in the preparation of this manuscript, including
	exploration of proof strategies, proof checking and revision of the exposition.

\Needspace{12\baselineskip}

\end{document}